\documentclass[11pt]{article}

\usepackage[T1]{fontenc}
\usepackage[utf8]{inputenc}

\usepackage{lmodern}        
\usepackage{fix-cm}         
\usepackage{textcomp}       

\usepackage[english]{babel}

\usepackage{amsmath,amsthm,amsfonts,amssymb}
\usepackage[noabbrev]{mathtools}  
\usepackage{bm}
\usepackage{mathrsfs}

\usepackage{array}
\usepackage{xcolor}
\usepackage{csquotes}

\usepackage{graphicx}
\usepackage{tikz}
\usetikzlibrary{arrows.meta,positioning,fit,patterns}

\usepackage{fancyhdr}

\usepackage[numbers,sort&compress]{natbib}

\usepackage[colorlinks=true,linkcolor=blue,citecolor=blue,urlcolor=blue,
  pdftitle={Critical Concentration Wedges and Conditional Energy Closure in Axisymmetric Navier--Stokes Estimates},
  pdfauthor={Wieslaw J. Grygierzec}]{hyperref}

\theoremstyle{plain}
\newtheorem{theorem}{Theorem}[section]
\newtheorem{lemma}[theorem]{Lemma}
\newtheorem{proposition}[theorem]{Proposition}
\newtheorem{corollary}[theorem]{Corollary}

\theoremstyle{definition}
\newtheorem{definition}[theorem]{Definition}

\newtheorem{remark}[theorem]{Remark}

\newtheorem{example}[theorem]{Example}

\numberwithin{equation}{section}

\makeatletter
\newcount\@buildhour
\newcount\@buildmin
\@buildhour=\time \divide\@buildhour by 60
\@buildmin=\@buildhour \multiply\@buildmin by 60
\advance\@buildmin by -\time \@buildmin=-\@buildmin
\newcommand{\buildtimestamp}{%
  \the\year-\two@digits{\month}-\two@digits{\day} - %
  \two@digits{\@buildhour}:\two@digits{\@buildmin}%
}
\makeatother

\fancypagestyle{axiBCWfooter}{%
  \fancyhf{}%
  \fancyfoot[L]{\footnotesize\color{gray}axiBCW - \buildtimestamp}%
  \fancyfoot[C]{\thepage}%
}
\fancypagestyle{plain}{%
  \fancyhf{}%
  \fancyfoot[L]{\footnotesize\color{gray}axiBCW - \buildtimestamp}%
  \fancyfoot[C]{\thepage}%
}
\newcommand{\data}{\mathrm{data}}

\let\le\leqslant
\let\ge\geqslant

\makeatletter
\providecommand{\subjclass}[2][2020]{\let\@oldtitle\@title\gdef\@title{\@oldtitle\footnotetext{\emph{Mathematics Subject Classification (#1):} #2}}}
\providecommand{\keywords}[1]{\let\@@oldtitle\@title\gdef\@title{\@@oldtitle\footnotetext{\emph{Keywords:} #1}}}
\makeatother

\newif\ifjde
\jdefalse

\begin{document}

\title{Critical Concentration Wedges and Conditional Energy Closure
    in Axisymmetric Navier--Stokes Estimates}

\author{Wies\l aw J.\ Grygierzec \\
  \small Department of Statistics and Social Policy, \\
  \small University of Agriculture in Krak\'ow, Al.\ Mickiewicza 21, \\
  \small 31-120 Krak\'ow, Poland. \\
  \small \texttt{wieslaw.grygierzec@urk.edu.pl}
  \quad \texttt{wieslaw@grygierzec.org}}

\date{}
\maketitle
\vspace{-2em}

\begin{abstract}
    We investigate how spatial concentration of the azimuthal velocity affects
a priori energy estimates for the three-dimensional axisymmetric
Navier--Stokes equations with swirl. We study a concentration regime,
called the \emph{critical wedge}, determined at each time by the
inequalities
\[
 \|v_\varphi\|_{L^s}>A,\qquad \|v_\varphi\|_{L^s}<c_0\|v_\varphi\|_{L^\infty},
\]
where $A,c_0>0$ are prescribed parameters (with $v_\varphi$ localized
near the symmetry axis in the whole space).

Our main objective is to quantify the obstruction to closing the energy
estimates in this regime. For $s>3$, we establish a quantitative
conditional energy bound in a bounded cylinder and in the whole space
with a localized interaction:
\[
 X(t)\le C\sqrt{(1+P(t))\log(e+P(t))},
\]
where $X(t)$ denotes the combined global energy norm of the rescaled
radial and azimuthal vorticities, $P(t)\ge0$ measures the maximal
cumulative signed excess of the nonlinear interaction over an explicit
closable level, and $C$ is independent of the unknown vorticity energy.

Using only the basic velocity energy and the swirl maximum principle,
we estimate the occupation time of a data-dependent time set in which
an excess may occur. In particular, for nonvanishing basic energy
($E_0>0$),
\[
 \tau_H(t)\le C_s c_0^s,\qquad 3<s\le4,
\]
with $C_s$ determined by the basic energy and swirl data (independent
of the wedge parameters and the unknown vorticity energy), while
$\tau_H(t)=0$ when $E_0=0$; this rate is sharp under fixed energy and
swirl bounds, with an analogous power bound for $4<s\le6$.

Explicit examples distinguish geometric wedge occupation from actual
interaction excess, including unforced entry into the wedge.
Independently of the closure proof, complementary results characterize
concentration through effective spatial scales, high-frequency Besov
tails and occupation-time estimates. The resulting framework provides a
quantitative description of the obstruction to energy closure, rather
than an independent regularity criterion.

\end{abstract}



\section{Introduction}
\label{sec:introduction}

We consider the three-dimensional incompressible Navier--Stokes system
\begin{equation}
\label{eq:NS-intro}
\partial_t v+v\cdot\nabla v-\nu\Delta v+\nabla p=f,
\qquad
\nabla\cdot v=0,
\end{equation}
under the assumption of axial symmetry. Here
\(v=v(x,t)\in\mathbb R^3\) is the velocity field,
\(p=p(x,t)\) is the pressure, \(f=f(x,t)\) is the external force,
and \(\nu>0\) is the viscosity.

The axisymmetric class occupies an intermediate position between
two-dimensional and fully three-dimensional fluid dynamics. In the
absence of swirl, global regularity of sufficiently regular
axisymmetric solutions is classical and goes back to the works of
Ukhovskii and Yudovich and of Ladyzhenskaya
\cite{UkhovskiiYudovich1968,Ladyzhenskaya1968}. In contrast, the
general large-data regularity problem for axisymmetric flows with
nonzero azimuthal velocity remains open.

A substantial part of the subsequent literature has therefore been
devoted to conditional regularity results. These include criteria
formulated in terms of the azimuthal velocity component, weighted
vorticity quantities, scale-invariant or slightly supercritical
conditions, and local behaviour near the symmetry axis; see, among
others,
\cite{Pokorny2002,KochNadirashviliSereginSverak2009,
LeiZhang2017,Pan2016,Seregin2022,ChenTsaiZhang2022}.
In particular, the lower bounds for possible blow-up established by
Chen, Strain, Tsai and Yau \cite{CSTY2008,CSTY2009} use pointwise
velocity bounds near the axis and a potential singular time.
Wei \cite{Wei2016} derives regularity from smallness conditions for
the swirl $rv_\varphi$, including conditions localized near the axis.
He, Wei and Zhu \cite{HeWeiZhu2016} obtain continuation under
a localized azimuthal-velocity condition
$v_\varphi\mathbf1_{\{r\le\varsigma\}}\in
L^\alpha_tL^\beta_x$, with $2/\alpha+3/\beta=1$ and
$4\le\beta\le6$, for a fixed positive radius $\varsigma$
under their hypotheses. These criteria concern continuation under
specific spatial or space--time hypotheses; our instantaneous wedge
and integrated interaction excess instead describe a conditional
energy estimate.
The pair of rescaled vorticity components
\[
\Phi=\frac{\omega_r}{r},
\qquad
\Gamma=\frac{\omega_\varphi}{r},
\]
plays a particularly important role in this context. Energy estimates
for this pair were used by Chen, Fang and Zhang to derive
Prodi--Serrin-type criteria involving the azimuthal velocity component
\cite{ChenFangZhang2015}; related multiscale conditions were studied
in \cite{FangChenZhang2018}. More recent quantitative results control
axisymmetric solutions through critical quantities such as the weak
\(L^3\) norm \cite{OzanskiPalasek2023}.
Weighted meridional quantities are also central in the axisymmetric
Boussinesq analysis of Miao and Zheng \cite{MiaoZheng2013}; that work
concerns horizontal dissipation and swirl-free data, and is relevant
here as an analytical precedent, not as a regularity result for
the present system with swirl.

Two closely related geometric settings motivate the present analysis.
The first is a finite cylinder
\[
\Omega
=
\left\{
x\in\mathbb R^3:
x_1^2+x_2^2<R^2,\ |x_3|<a
\right\},
\]
where the boundary is decomposed as
\[
\partial\Omega=S_1\cup S_2
\]
into the lateral part \(S_1\) and the top and bottom parts \(S_2\).
The second is the Cauchy problem in the whole space
\[
\mathcal O=\mathbb R^3.
\]

Using cylindrical coordinates
\[
x_1=r\cos\varphi,
\qquad
x_2=r\sin\varphi,
\qquad
x_3=z,
\]
an axially symmetric velocity field has the form
\[
v
=
v_r(r,z,t)e_r
+
v_\varphi(r,z,t)e_\varphi
+
v_z(r,z,t)e_z.
\]
In the bounded-cylinder setting we impose the boundary conditions
\[
v_r=v_\varphi=\omega_\varphi=0
\quad\text{on }S_1\times(0,T),
\]
and
\[
v_z=\omega_\varphi=\partial_zv_\varphi=0
\quad\text{on }S_2\times(0,T),
\]
where \(\omega=\operatorname{curl}v\).

The whole-space problem has no physical boundary conditions. Instead,
the singular part of the axisymmetric estimate is localized to a
neighborhood of the symmetry axis, while the complementary region is
treated separately.

In both settings, the principal nonlinear interaction in the
$(\Phi,\Gamma)$ energy balance is
\[
\int_0^t\int_{\mathcal O}
\frac{v_\varphi}{r}\Phi\Gamma\,dx\,d\tau.
\]

In bounded cylindrical domains with slip-type boundary conditions,
global and conditional estimates for axisymmetric flows with swirl
have been developed by Zaj\k{a}czkowski and collaborators; see, for
example, \cite{Zajaczkowski2007} and the references therein. Criteria
based directly on the angular component of velocity provide another
closely related approach \cite{GZAngularLq}.

A closely related precursor of the concentration mechanism appears
in the author's joint work with Zaj\k{a}czkowski on the
axisymmetric Navier--Stokes equations coupled with heat conduction \cite{GrygierzecZajaczkowskiHeat2025}.
In that setting, the global a priori estimate involves a positive
lower bound for the ratio
\[
\frac{\|v_\varphi\|_{L^p}}
     {\|v_\varphi\|_{L^\infty}}.
\]
Such a condition prevents the azimuthal velocity amplitude from becoming
disproportionately large relative to its integral size. Although the
coupled system and the resulting closure argument differ from those
considered here, this lower-ratio condition anticipates one of the two
basic mechanisms underlying the present critical-wedge decomposition.

A complementary precursor appears in the bounded-cylinder
criterion developed in \cite{GZAngularLinfty}. There the interaction
is controlled under the assumption
\[
v_\varphi\in L^\infty(0,T;L^s(\Omega)),
\qquad s>3,
\]
or, equivalently, under a uniform bound on \(\|v_\varphi(t)\|_{L^s(\Omega)}\).
This provides the bounded-\(L^s\) closure mechanism which later
forms one of the two controlled regimes in the critical-wedge
decomposition.

The bounded-cylinder investigation initially sought an unconditional
estimate. The difficulty of completing the two-regime argument
motivated an explicit description of the remaining concentration
regime and a conditional formulation. The concept of the critical concentration wedge was conceived by
the present author during the bounded-cylinder study that led to the
joint preprint with Zaj\k{a}czkowski \cite{GZCylinderWedge}.
In that joint work, the two previously used mechanisms were combined
and their complement identified as a distinct concentration regime.
The subsequent joint localized whole-space preprint
\cite{GZCauchyWedge} uses the same geometric decomposition.
The present paper is motivated by this observation.
It is intended as a foundation for a broader programme on the
size, duration and dynamics of critical concentration: the present
results isolate measurable geometric and energetic diagnostics,
while their independent control and the underlying frequency-transfer
mechanisms remain subjects for subsequent work. The original
joint conditional estimates and the wedge definition are credited
to the companion preprints; the new results concern quantitative
closure, sign compensation, occupation and explicit trajectories.
A particularly relevant predecessor is the bounded-cylinder regularity
theory of O\.{z}a{\'n}ski and Zaj\k{a}czkowski \cite{OZ}, which uses a
lower bound on the ratio of \emph{time-supremum} norms. In contrast,
the wedge here is defined at individual times, and the conditional
energy estimate is expressed in terms of an integrated, sign-sensitive
excess. Section~\ref{subsec:comparison-OZ} explains the connection
between these formulations and the differences in the energy reductions.

\paragraph{Contributions relative to \cite{GZCylinderWedge,GZCauchyWedge}.}
While the companion preprints formulate the critical-wedge residual
within specific axisymmetric energy estimates, the present paper
develops both a unified functional theory of the wedge and a sharper,
quantitative PDE closure. On the functional side (Sections~\ref{sec:functional-framework}--\ref{sec:occupation-time}), we
couple concentration volume with a size threshold, establish effective
scales and sharp profile thresholds, prove a whole-space
Littlewood--Paley high-frequency and Besov-tail lower bound, and
introduce a two-parameter occupation surface reconstructing time
moments exactly.

On the PDE side (Section~\ref{sec:application}), the weighted pointwise
interaction estimate builds on
\cite{GZAngularLinfty,GZCylinderWedge,GZCauchyWedge} and has a direct
whole-space precedent in \cite{ChenFangZhang2015} within the cylindrical
Hardy--Sobolev framework \cite{BadialeTarantello2002,ManciniSandeep2004};
Section~\ref{sec:wedge-residual-comparison} records the exact exponent
correspondence and boundary-sensitive proof. In contrast to the
interpolation ranges in \cite{GZCylinderWedge,GZCauchyWedge}, we also
include the endpoint $d=0$, which maximizes the power deficit for
fixed $s>3$ and yields a norm-majorized excess linear in the positive
threshold exceedance $[\mathcal L_s-H_s]_+$. Our main PDE contributions
are a systematic four-residual hierarchy exploiting the intrinsic
localization of excess residuals
(Section~\ref{sec:wedge-residual-comparison}), a direct quantitative
energy closure (Section~\ref{subsec:quantitative-wedge-closure}), and
data-controlled occupation estimates with explicit separating flows
(Section~\ref{subsec:pde-occupation}). Specifically, direct space--time
order reductions for both $\Phi$ and $\Gamma$, combined with a direct
elliptic estimate for $v_r/r$ and separate vorticity energy balances,
avoid an amplitude factor in the closable level and yield a square-root
bound for $\Gamma$, a square-root logarithmic bound for the combined
global energy $X$ with signed prefix compensation, and an a priori
equivalence on regular prefixes
(Theorem~\ref{thm:intro-residual-application}). Independently, the
velocity energy and swirl maximum principle control the occupation time
of the excess-support set at rate $O(c_0^{\gamma_s})$ for $3<s\le6$
(explicitly $O(c_0^4)$ at $s=4$, sharp for $3<s\le4$ under fixed energy
and swirl bounds), while explicit smooth trajectories separate geometric
wedge entry from active excess
(Proposition~\ref{prop:intro-occupation-control} and
Section~\ref{subsec:pde-occupation}).

\paragraph{Comparison of the three conditional energy formulations.}
The comparison in Table~\ref{tab:companion-comparison} refers to the
public versions arXiv:2511.05098v3 and arXiv:2602.04377v2.
\begin{table}[htbp]
\centering
\small
\setlength{\tabcolsep}{3pt}
\renewcommand{\arraystretch}{1.25}
\begin{tabular}{@{}>{\raggedright\arraybackslash}p{.17\textwidth}>{\raggedright\arraybackslash}p{.26\textwidth}>{\raggedright\arraybackslash}p{.26\textwidth}>{\raggedright\arraybackslash}p{.25\textwidth}@{}}
\hline
Feature & Cylinder \cite{GZCylinderWedge} & Cauchy \cite{GZCauchyWedge} & Present paper\\
\hline
Geometry, exponent & Cylinder, $s>3$ (Thm.~1.2) & Whole space, $s>6$ (Thm.~1.1); Lem.~4.5 uses $s>3$ & Both, $s>3$ (Thm.~\ref{thm:intro-residual-application})\\
Class/data & Regular solutions, Notation~1.1; stream-function and swirl estimates & Regular solutions, Notation~2.2, axis expansions; global and cutoff estimates & Smooth regular prefixes; finite energy, swirl, initial and force norms in \eqref{eq:closure-data}--\eqref{eq:closure-forcing-data}\\
Threshold & $D_{s,A,c_0}$, Eq.~(3.7) & $A_\sharp$, Eq.~(1.38) and preceding pointwise bound & $H_s=\max\{A,E_0c_0^{-(s-2)/2}\}$\\
Residual & Norm-majorized excess (3.8)--(3.9) (implicit indicator redundancy) & Full localized interaction (1.29)--(1.30) & Four-residual hierarchy (full, majorized, exact, signed); explicit global representations and activity sets\\
Closure & Conditional $X_s$; Eq.~(1.32) has amplitude factor & Global $X$; cutoff energies and (1.38) with amplitude factor & Global $X$; direct amplitude-free reduction, separate energy powers\\
Occupation & Time partition & Time partition & Quantitative use of intrinsic localization ($S_H,\tau_H$), Besov tails, and separating examples\\
\hline
\end{tabular}
\caption{Scope and analytic differences from the companion preprints.}
\label{tab:companion-comparison}
\end{table}
In particular, the safe threshold $H_s$ plays the role of the
data-dependent threshold $D_{s,A,c_0}$ in
\cite[Eq.~(3.7)]{GZCylinderWedge} (and is the analogue of $A_\sharp$ in
\cite{GZCauchyWedge}), while the norm-majorized residual $\overline R_s$
matches the structure of $E_{W,s}=\chi_{W_{A,c_0}}R_s^I$ in
\cite[Eqs.~(3.8)--(3.9)]{GZCylinderWedge}; consequently, both the
existence of a safe band inside the critical wedge and the redundancy
of the wedge indicator for the norm-majorized residual
($E_{W,s}=R_s^I$ a.e.) are already implicit in the cylindrical
construction of \cite{GZCylinderWedge} (see the detailed comparison in
Section~\ref{sec:wedge-residual-comparison}).
Relative specifically to \cite{GZCylinderWedge,GZCauchyWedge} (rather
than claiming priority across the broader literature), the advance here
lies in the unified two-geometry framework together with the systematic
four-residual hierarchy (isolating exact and sign-sensitive excesses),
explicit global pointwise representations for all three excess
residuals and their nested activity sets, quantitative exploitation of
this intrinsic localization in occupation-time and Besov-tail bounds,
direct amplitude-free order reductions, separate vorticity energy
balances (including the parameter-free logarithmic closure with signed
prefix compensation), and explicit separating trajectories.

The frequency-space analysis builds on the standard homogeneous
Littlewood--Paley decomposition and Bernstein inequalities \cite{BCD}.
A close concentration-theoretic antecedent is the volumetric
intermittency theory of Cheskidov and Shvydkoy
\cite{CSIntermittency2014,CSVolumetric2023}: on a domain of finite
measure, our effective $L^s$-volume coincides with the
$(s,\infty)$-volume factor of \cite{CSVolumetric2023} multiplied by the
domain volume (Section~\ref{subsec:effective-volume}). Our contribution
lies in coupling this volume to the $L^s$-norm threshold, developing the
resulting occupation surface, and connecting these diagnostics to the
conditional energy estimates. We also distinguish the geometric dyadic
threshold $J_*(c_0)$ from the viscosity-dependent dissipation wavenumber
of \cite{CSRange2014} (Section~\ref{subsec:dyadic-CS-comparison}).
Unlike Besov regularity criteria or the partial regularity theory of
Caffarelli--Kohn--Nirenberg \cite{CKN}, wedge membership marks the
failure of a specific closure test rather than a singularity: we prove
a one-sided necessary consequence showing that concentration in the norm
plane forces a quantitatively nontrivial high-frequency remainder and
Besov tail.

\subsection{Statement of the main results}\label{subsec:main-results}

The principal notation is collected below. In the abstract statements
$\mathcal D$ denotes the measurable domain, whereas in the PDE
formulation $D\in\{\Omega,\mathrm{loc}\}$ labels the geometry and
localization, with $\mathcal O$ denoting the physical domain
($\Omega$ or $\mathbb R^3$).
\begin{center}
\small
\begin{tabular}{@{}p{.29\textwidth}p{.66\textwidth}@{}}
\hline
$L_s,M,A,c_0$ & abstract norm functionals, size threshold, concentration parameter\\
$\mathcal L_s,\mathcal M$ & time-dependent norm maps (with superscript $D$ when distinguishing geometries)\\
$M_g,M_*$ & instantaneous and space--time global amplitudes of $w$\\
$\mathcal D,\mathcal O,D$ & abstract domain, physical domain, geometry/localization label\\
$\mathcal I_{\alpha,s},i_g,i_D$ & effective-scale indicator, global and geometry-selected interactions\\
$U_{\mathrm{occ}},V_{\mathrm{occ}}$ & occupation-coordinate norm variables\\
$U,E_0,E_1$ & swirl and velocity energy data bounds\\
$X,Y,Z$ & combined and separate rescaled-vorticity energies\\
$H_s,\mathcal B_s,Q_-,P$ & safe threshold, closable level, cumulative and compensated signed excesses\\
\hline
\end{tabular}
\end{center}
Let \(\mathcal D\subset\mathbb R^3\) be measurable with \(|\mathcal D|>0\) and let
\[
f\in L^s(\mathcal D)\cap L^\infty(\mathcal D).
\]
We set
\[
L_s(f):=\|f\|_{L^s(\mathcal D)},
\qquad
M(f):=\|f\|_{L^\infty(\mathcal D)},
\]
and
\[
\mathcal W_{A,c_0}^{(s)}(\mathcal D)
:=
\left\{
f:\ L_s(f)>A,\quad L_s(f)<c_0M(f)
\right\}.
\]
For nonzero $f$, furthermore,
\[
\ell_{\mathrm{eff},s}(f)
:=
\left(\frac{L_s(f)}{M(f)}\right)^{s/3},
\qquad
\mathcal I_{\alpha,s}(f)
:=
L_s(f)\ell_{\mathrm{eff},s}(f)^{-\alpha}.
\]

We set $\mathcal I_{\alpha,s}(0)=0$ for every $\alpha\ge0$; the effective scale and logarithmic coordinates are only defined for nonzero fields.

When \(\mathcal D=\mathbb R^3\), we fix the homogeneous Littlewood--Paley
decomposition \((\dot\Delta_j)_{j\in\mathbb Z}\) and write
\[
\dot S_J f:=\sum_{j<J}\dot\Delta_j f,
\qquad
\dot R_J f:=f-\dot S_J f
=\sum_{j\ge J}\dot\Delta_j f.
\]
Fix a single constant \(C_s\) large enough for both the low-frequency and individual-block Bernstein estimates
\[
\|\dot S_J f\|_{L^\infty}
\le C_s 2^{3J/s}\|f\|_{L^s},\qquad
\|\dot\Delta_j f\|_\infty\le C_s2^{3j/s}\|\dot\Delta_j f\|_s.
\]

Write the high-frequency tail as
\[
\mathfrak B_{s,J}(f):=\sum_{j\ge J}2^{3j/s}\|\dot\Delta_j f\|_{L^s(\mathbb R^3)}.
\]
\begin{theorem}[Geometric consequences of wedge entry and whole-space frequency-space consequences]
\label{thm:intro-geometric-frequency}
Let \(\mathcal D\subset\mathbb R^3\) be measurable with \(|\mathcal D|>0\), let
\(1<s<\infty\), \(A>0\), \(c_0>0\), and let
\[
0\neq f\in L^s(\mathcal D)\cap L^\infty(\mathcal D).
\]
Assume that
\[
f\in\mathcal W^{(s)}_{A,c_0}(\mathcal D),
\]
that is,
\[
\|f\|_{L^s(\mathcal D)}>A,
\qquad
\frac{\|f\|_{L^s(\mathcal D)}}{\|f\|_{L^\infty(\mathcal D)}}<c_0.
\]
Then
\begin{equation}
\ell_{\mathrm{eff},s}(f)<c_0^{s/3},
\label{eq:intro-geometric-eff}
\end{equation}
and, for every \(\alpha\geq 0\),
\begin{equation}
\mathcal I_{\alpha,s}(f)
>
A\,c_0^{-\alpha s/3}.
\label{eq:intro-geometric-indicator}
\end{equation}
If, in addition, \(c_0^s\leq |\mathcal D|\), with this condition understood
automatically when \(|\mathcal D|=\infty\), then the lower threshold
\[
A\,c_0^{-\alpha s/3}
\]
is sharp for every \(\alpha\geq0\).

If, in addition, \(\mathcal D=\mathbb R^3\), let \(J_*=J_*(c_0)\) be the
dyadic threshold determined by
\[
C_s2^{3J_*/s}c_0\leq \frac12
<
C_s2^{3(J_*+1)/s}c_0.
\]
Then
\[
\|\dot R_{J_*}f\|_{L^\infty(\mathbb R^3)}
>
\frac12\|f\|_{L^\infty(\mathbb R^3)}
>
\frac{A}{2c_0},
\]
and
\begin{equation}
\sum_{j\geq J_*}
2^{3j/s}\|\dot\Delta_j f\|_{L^s(\mathbb R^3)}
>
\frac{A}{2C_sc_0}.
\label{eq:intro-freq-besov}
\end{equation}
\end{theorem}

The geometric part of Theorem~\ref{thm:intro-geometric-frequency}
is proved in Sections~\ref{sec:effective-scale}--\ref{sec:effective-scale-threshold} and applies, in particular, both to the
bounded cylinder and to localized whole-space fields. The sharpness
statement follows from
Theorem~\ref{thm:sharpness-effective-threshold}. The additional whole-space
frequency-space conclusions are proved in Section~\ref{sec:dyadic-realization}, specifically in
Theorem~\ref{thm:high-frequency-realization} and Corollary~\ref{cor:Ls-besov-tail}.

\begin{theorem}[Occupation-time bounds and occupation-surface reconstruction]
\label{thm:intro-occupation-time}
Let \(\mathcal D\subset\mathbb R^3\) be measurable with \(|\mathcal D|>0\), let \(1<s<\infty\), \(A>0\), \(c_0>0\), and let
\[
f:(0,T)\to L^s(\mathcal D)\cap L^\infty(\mathcal D)
\]
be a trajectory with measurable norm maps $L_s,M$ (and measurable Besov tail when used). Zero fields are allowed. Let
\[
\tau_{A,c_0}^{(s)}(f;T)
:=
\left|
\left\{
t\in(0,T):
L_s(f(t))>A,\quad L_s(f(t))<c_0M(f(t))
\right\}
\right|
\]
be the Lebesgue measure of the corresponding occupation time.
Then, for every \(q\in(0,\infty)\),
\[
\tau_{A,c_0}^{(s)}(f;T)
\le
\left(\frac{c_0}{A}\right)^q
\|M(f(\cdot))\|_{L^q(0,T)}^q.
\]
More generally, for every \(\alpha\ge0\),
\begin{equation}
\tau_{A,c_0}^{(s)}(f;T)
\le
A^{-q}c_0^{\alpha sq/3}
\|\mathcal I_{\alpha,s}(f(\cdot))\|_{L^q(0,T)}^q.
\label{eq:intro-occupation-bound}
\end{equation}
If \(\mathcal D=\mathbb R^3\), then
\[
\tau_{A,c_0}^{(s)}(f;T)
\le
\left(\frac{2C_sc_0}{A}\right)^q
\|\mathfrak B_{s,J_*(c_0)}(f(\cdot))\|_{L^q(0,T)}^q.
\]
In particular, the amplitude estimate is the critical member (\(\alpha=3/s\)) of the effective-scale family.

For \(\alpha>0\), set
\[
\theta:=\frac{\alpha s}{3},
\qquad
U_{\mathrm{occ}}(t):=L_s(f(t)),
\qquad
V_{\mathrm{occ}}(t):=\begin{cases}M(f(t))/L_s(f(t)),& U_{\mathrm{occ}}(t)>0,\\1,&U_{\mathrm{occ}}(t)=0,\end{cases}
\]
and define the extended occupation surface by
\[
\tau_{\mathrm{ext}}^{(s)}(f;T;a,b)
:=
\left|
\left\{
t\in(0,T):
U_{\mathrm{occ}}(t)>e^a,\quad V_{\mathrm{occ}}(t)>e^b
\right\}
\right|,
\qquad (a,b)\in\mathbb R^2.
\]
Then the complete occupation surface reconstructs the corresponding
time moment exactly:
\begin{equation}
\int_0^T \mathcal I_{\alpha,s}(f(t))^q\,dt
=
q^2\theta
\int_{\mathbb R}\int_{\mathbb R}
e^{q(a+\theta b)}
\tau_{\mathrm{ext}}^{(s)}(f;T;a,b)\,da\,db.
\label{eq:intro-layer-cake}
\end{equation}
The identity is understood in \([0,\infty]\).
\end{theorem}

Theorem~\ref{thm:intro-occupation-time} gathers the amplitude,
effective-scale, and Besov-tail bounds on the occupation time and also
records the exact reconstruction of effective moments from the complete
extended occupation surface. These conclusions are proved in Section~\ref{sec:occupation-time}
(see Theorem~\ref{thm:amplitude-occupation},
Proposition~\ref{prop:effective-scale-occupation},
Theorem~\ref{thm:two-parameter-layer-cake}, and
Theorem~\ref{thm:besov-tail-occupation}).

\paragraph{PDE setting, notation and data bounds.}
We now apply the functional description to the axisymmetric Navier--Stokes
equations. Fix $0<T<\infty$, $3<s<\infty$, $0\le d<1$, and $A,c_0>0$.
Let $D\in\{\Omega,\mathrm{loc}\}$ label the two geometries:
\begin{itemize}
\item for $D=\Omega$, we work in the bounded cylinder $\mathcal O=\Omega$
with the slip-type boundary conditions stated above, and take
$(w_\Omega,\Phi_\Omega,\Gamma_\Omega):=(w,\Phi,\Gamma)$, where
$w:=v_\varphi$, $u:=rv_\varphi$, $\Phi:=\omega_r/r$, and
$\Gamma:=\omega_\varphi/r$;
\item for $D=\mathrm{loc}$, we work in the whole space
$\mathcal O=\mathbb R^3$, fix smooth radial cutoffs
$0\le\zeta,\zeta_1\le1$ of bounded radial support with $\zeta=1$ on
$r\le r_0$ (for a fixed $r_0>0$) and $\zeta_1=1$ on
$\operatorname{supp}\zeta$, and set
$(w_{\mathrm{loc}},\Phi_{\mathrm{loc}},\Gamma_{\mathrm{loc}})
:=(\zeta_1 w,\zeta\Phi,\zeta\Gamma)$.
\end{itemize}
We consider sufficiently smooth axisymmetric Navier--Stokes solutions on
every compact subinterval of $[0,T)$: smooth in Cartesian coordinates
across the symmetry axis (with regular axis parity), compatible with the
cylindrical boundary conditions when $D=\Omega$, and with sufficient
spatial decay and integrability when $D=\mathrm{loc}$ (in particular
$v\in L^\infty_tL^2_x\cap L^2_tH^1_x$, $v,w$ bounded,
$v_r/r\in L^2_tH^2_x$,
$\Phi,\Gamma\in L^\infty_tL^2_x\cap L^2_tH^1_x$, and spatial decay or
integrability of the pressure justifying
$\int_{\mathbb R^3}\nabla p\cdot v\,dx=0$ on each compact prefix;
see Section~\ref{sec:wedge-residual-comparison} for the detailed
integration-by-parts hypotheses).

Throughout the PDE part, unless both geometries are compared explicitly,
we fix a geometry label \(D\in\{\Omega,\mathrm{loc}\}\) and omit the
index~\(D\) from derived time-dependent and residual quantities
(\(\mathcal L_s,\mathcal M,\mathcal G_s,\mathcal B_s\),
\(R_{s,\mathrm{full}},R_{s,\mathrm{ex}},R_{s,-},\overline R_s,\mathfrak R\),
\(P,S_H,\tau_H\)), restoring a superscript or subscript~\(D\) (or
\(\Omega,\mathrm{loc}\)) whenever an explicit distinction between the two
geometries is needed. By contrast, we always distinguish between global
fields and interactions (\(w,\Phi,\Gamma,i_g\)) and their
geometry-selected counterparts (\(w_D,\Phi_D,\Gamma_D,i_D\)), as well as
between the global amplitudes
\[
M_g(\tau):=\|w(\tau)\|_{L^\infty(\mathcal O)},
\qquad
M_*(t):=\|w\|_{L^\infty(Q_t)},
\]
and the time-dependent norm maps
\[
\mathcal L_s(\sigma):=L_s(w_D(\sigma))=\|w_D(\sigma)\|_{L^s(\mathcal O)},
\qquad
\mathcal M(\sigma):=M(w_D(\sigma))=\|w_D(\sigma)\|_{L^\infty(\mathcal O)}.
\]
All spatial norms refer to the physical domain \(\mathcal O\) with the
three-dimensional measure, and we write
\(\|g\|_p:=\|g\|_{L^p(\mathcal O)}\),
\(Q_t:=\mathcal O\times(0,t)\), and \(F:=\operatorname{curl}f\).
We collect the basic velocity and swirl data bounds on \((0,T)\):
\begin{equation}\label{eq:closure-data}
\begin{aligned}
E_0
&:=\|v(0)\|_2+\|f\|_{L^1(0,T;L^2)},\\
E_1^2
&:=\nu^{-1}\left(
\frac12\|v(0)\|_2^2
+E_0\|f\|_{L^1(0,T;L^2)}
\right),\\
U
&:=\|u(0)\|_\infty
+\|rf_\varphi\|_{L^1(0,T;L^\infty)}.
\end{aligned}
\end{equation}
We assume these quantities are finite, together with the initial and
forcing norms
\begin{equation}\label{eq:closure-forcing-data}
\begin{gathered}
\Phi(0),\,\Gamma(0)\in L^2(\mathcal O),
\qquad v_\varphi(0)\in L^\infty(\mathcal O),\\
F_r/r,\,F_\varphi/r\in L^2(0,T;L^{6/5}(\mathcal O)),
\qquad
f_\varphi/r\in L^1(0,T;L^\infty(\mathcal O)).
\end{gathered}
\end{equation}
The basic velocity energy estimate and the swirl maximum principle,
proved in Section~\ref{sec:wedge-residual-comparison}, give for every
regular prefix \(0<t<T\),
\[
\sup_{0<\sigma<t}\|v(\sigma)\|_2\le E_0,
\qquad
\|\nabla v\|_{L^2(Q_t)}\le E_1,
\qquad
\|u\|_{L^\infty(Q_t)}\le U ,
\]
where \(\nabla v\) is the Cartesian vector gradient.
The notation \(C(\mathrm{data})\) denotes a generic positive constant
depending on the initial and forcing norms in
\eqref{eq:closure-data}--\eqref{eq:closure-forcing-data},
the viscosity \(\nu\), the observation horizon \(T\), the fixed
reference units, the physical geometry (including the cylinder
dimensions \(R,a\) when \(D=\Omega\)) and, in the whole-space setting,
the fixed cutoffs.
Generic constants may change from line to line. Dependence on
additional analytical and wedge parameters is indicated where relevant,
in particular by \(C(\mathrm{data},s,d,\delta,A,c_0)\) and
\(C(\mathrm{data},s,d,A,c_0)\) in the closure estimates.
These constants are independent of the unknown vorticity energy
and the unknown velocity amplitude.

\paragraph{Global vorticity energy, interaction, and residuals.}
For any scalar field $g$ on $Q_t=\mathcal O\times(0,t)$, define the
energy norm and the global rescaled-vorticity energy by
\[
 \|g\|_{V(Q_t)}
 :=\|g\|_{L^\infty(0,t;L^2(\mathcal O))}+\|\nabla g\|_{L^2(Q_t)},
 \qquad
 X(t):=\bigl(\|\Phi\|_{V(Q_t)}^2+\|\Gamma\|_{V(Q_t)}^2\bigr)^{1/2}.
\]
Even in the whole-space case $D=\mathrm{loc}$, where only the nonlinear
interaction is localized near the symmetry axis, $X(t)$ is the
\emph{global} energy of the full rescaled vorticities $(\Phi,\Gamma)$ on
$\mathcal O=\mathbb R^3$. We distinguish between the global interaction
and its geometry-selected counterpart:
\[
 i_g(t):=\int_{\mathcal O}\frac{w(t)}{r}\Phi(t)\Gamma(t)\,dx,
 \qquad
 i_D(t):=\int_{\mathcal O}\frac{w_D(t)}{r}\Phi_D(t)\Gamma_D(t)\,dx .
\]
Thus $i_\Omega=i_g$ in the cylinder, while in the whole space
$i_{\mathrm{loc}}$ isolates the singular near-axis interaction.

Define the wedge-time set and its occupation (associated with $w_D$) by
\begin{align}
 \mathcal T_{A,c_0}^{(s)}(w_D;t)
 &:=\{\sigma\in(0,t):\mathcal L_s(\sigma)>A,\ \mathcal L_s(\sigma)<c_0\mathcal M(\sigma)\},
 \label{eq:main-wedge-times}\\
 \tau_{A,c_0}^{(s)}(w_D;t)
 &:=|\mathcal T_{A,c_0}^{(s)}(w_D;t)|,
 \label{eq:main-occupation-time}
\end{align}
and let $\chi_W:=\mathbf1_{\mathcal T_{A,c_0}^{(s)}(w_D;T)}$.
We associate with the wedge parameters the data-dependent safe
threshold, excess-support set, and reduced occupation
\[
 H_s:=\max\bigl\{A,\,E_0c_0^{-(s-2)/2}\bigr\},
 \quad
 S_H(t):=\{\sigma\in(0,t):\mathcal L_s(\sigma)>H_s\},
 \quad
 \tau_H(t):=|S_H(t)|.
\]
Setting
\[
 \alpha_0:=\frac{(s-3)(1-d)}{2s}>0,
 \qquad
 \mathcal G_s(t):=
 \|\Phi_D(t)\|_2^{\alpha_0}\|\Gamma_D(t)\|_2^{\alpha_0}
 \|\nabla\Phi_D(t)\|_2^{1-\alpha_0}\|\nabla\Gamma_D(t)\|_2^{1-\alpha_0},
\]
we define the explicit pointwise closable interaction level
\[
 \mathcal B_s(t):=C_{s,d,\mathcal O}U^d H_s^{1-d}\mathcal G_s(t),
\]
where $C_{s,d,\mathcal O}$ is fixed once throughout the paper as an
admissible constant (independent of the solution and time) in the
weighted interaction estimate~\eqref{eq:closure-pointwise-interaction}
proved in Lemma~\ref{lem:wedge-pointwise-interaction}, with the
convention $U^0:=1$ when $d=0$ (corresponding to the direct splitting
without the swirl factor in that lemma). Note that
$\mathcal B_s(t)$ is not controlled by the data alone: it depends on
the unknown vorticity norms through $\mathcal G_s(t)$, and serves as
the interaction level absorbed by the PDE energy estimates of
Section~\ref{subsec:quantitative-wedge-closure}.

With $[x]_+:=\max\{x,0\}$ and the same fixed constant
$C_{s,d,\mathcal O}$, we define the four instantaneous residuals
(the full residual, exact excess residual, sign-sensitive excess
residual, and explicit excess majorant):
\begin{equation}\label{eq:main-exact-residual}
\begin{aligned}
 R_{s,\mathrm{full}}(t)&:=\chi_W(t)|i_D(t)|,\\
 R_{s,\mathrm{ex}}(t)&:=\chi_W(t)[|i_D(t)|-\mathcal B_s(t)]_+,\\
 R_{s,-}(t)&:=\chi_W(t)[-i_D(t)-\mathcal B_s(t)]_+,\\
 \overline R_s(t)&:=\chi_W(t)C_{s,d,\mathcal O}U^d
   \bigl[(\mathcal L_s(t))^{1-d}-H_s^{1-d}\bigr]_+\mathcal G_s(t).
\end{aligned}
\end{equation}
Finally, we define the cumulative positive signed excess and the
compensated cumulative interaction excess by
\[
 Q_-(t):=\int_0^t R_{s,-}(\sigma)\,d\sigma,
 \qquad
 P(t):=\sup_{0\le b\le t}\int_0^b
  \chi_W(\sigma)\bigl[-i_D(\sigma)-\mathcal B_s(\sigma)\bigr]\,d\sigma .
\]
Thus $Q_-$ accumulates only the positive interaction excess above the
closable level, whereas $P$ retains temporal sign compensation and
measures the maximal signed cumulative excess over initial time
intervals; in particular $0\le P(t)\le Q_-(t)$.
The dependence of $\alpha_0$, $\mathcal G_s$, $\mathcal B_s$, the three
excess residuals $R_{s,\mathrm{ex}},R_{s,-},\overline R_s$, and their
accumulated or compensated counterparts $Q_-,P$ on the fixed
interpolation parameter $d\in[0,1)$ is suppressed in the notation; by
contrast, $R_{s,\mathrm{full}}$, the critical-wedge geometry, the safe
threshold $H_s$, the superlevel set $S_H(t)$, and the associated
occupation times are independent of $d$.

\begin{theorem}[Quantitative conditional energy closure]
\label{thm:intro-residual-application}
Under the assumptions and definitions above, the pointwise closability
inequality
\begin{equation}\label{eq:main-automatic-closability}
 |i_D(\sigma)|\le\mathcal B_s(\sigma)
 \quad\text{for a.e. }\sigma\notin\mathcal T_{A,c_0}^{(s)}(w_D;T)
\end{equation}
is automatically satisfied (as a consequence of the weighted interaction
and safe-threshold estimates, rather than an additional hypothesis), and
for a.e.\ $\sigma\in(0,T)$ the excess residuals satisfy
$0\le R_{s,-}\le R_{s,\mathrm{ex}}$ together with
\begin{equation}\label{eq:main-residual-decomposition}
 |i_D|\le\mathcal B_s+R_{s,\mathrm{ex}},\qquad
 (-i_D)_+\le\mathcal B_s+R_{s,-}.
\end{equation}
Moreover, with the compensated cumulative excess $P(t)$ defined above,
the following conditional energy bounds hold for every $t\in(0,T)$:

For every auxiliary parameter $\delta$ satisfying
\[
 0<\delta<\min\left\{1,\frac{4\alpha_0}{3(1-\alpha_0/2)}\right\},
 \qquad \beta_\delta=\frac12+\frac{3\delta}{8},
\]
there exists a constant $C_\delta=C(\data,s,d,\delta,A,c_0)$,
depending on the fixed geometry and cutoffs but not on the unknown
solution energy, such that
\begin{align}
 \|\Gamma\|_{V(Q_t)}&\le C_\delta(1+P(t))^{1/2},
 \notag\\
 \|\Phi\|_{V(Q_t)}&\le C_\delta(1+P(t))^{\beta_\delta},
 \notag\\
 X(t)&\le C_\delta(1+P(t))^{\beta_\delta}.
 \label{eq:intro-quantitative-energy}
\end{align}

Without any auxiliary parameter $\delta$, there exists a constant
$C=C(\data,s,d,A,c_0)$, depending on the fixed geometry and cutoffs
but not on $\delta$ or the unknown solution energy, such that
\[
 \|\Gamma\|_{V(Q_t)}\le C\sqrt{1+P(t)},\qquad
 X(t)\le C\sqrt{(1+P(t))\log(e+P(t))}.
\]

Since $0\le P(t)\le Q_-(t)$, both the power and logarithmic estimates
hold a fortiori with $P(t)$ replaced by $Q_-(t)$, or by the time
integral of the exact excess $R_{s,\mathrm{ex}}$, the full residual
$R_{s,\mathrm{full}}$, or the explicit excess majorant $\overline R_s$.
Finally, for any of these four residual densities $\mathfrak R$, at
fixed parameters and finite data one has the a priori equivalence
\[
 \sup_{0<t<T}X(t)<\infty
 \quad\Longleftrightarrow\quad
 \int_0^T\mathfrak R(\sigma)\,d\sigma<\infty
 \quad\Longleftrightarrow\quad
 \sup_{0<t<T}P(t)<\infty .
\]
\end{theorem}

\paragraph{Occupation-time parameters.}
For the data-controlled occupation bounds of
Proposition~\ref{prop:intro-occupation-control} (and
Section~\ref{subsec:pde-occupation}), we record for $2<s\le6$ the
exponents and data constants
\[
q_E:=\frac{4s}{3(s-2)},
\qquad
B_E:=K_s E_0^{q_E-2}E_1^2,
\]
and
\[
q_{\mathrm{sw}}:=
\begin{cases}
\dfrac{2s}{s-2},&2<s\le 4,\\[6pt]
\dfrac{s}{s-3},&4<s\le 6,
\end{cases}
\qquad
B_{\mathrm{sw}}:=
\begin{cases}
E_0^{q_{\mathrm{sw}}-4}U^2E_1^2,&2<s\le 4,\\[4pt]
K_s' U^{(6-s)/(s-3)}E_1^2,&4<s\le 6 ,
\end{cases}
\]
where \(K_s,K_s'\) are admissible constants depending only on \(s\) and
the physical domain (chosen as in Section~\ref{subsec:pde-occupation}),
and zero powers are interpreted as~\(1\). For \(3<s\le 6\), set
\[
\gamma_s:=\frac{s-2}{2}q_{\mathrm{sw}}
=
\begin{cases}
s,&3<s\le 4,\\[6pt]
\dfrac{s(s-2)}{2(s-3)},&4<s\le 6,
\end{cases}
\qquad
\mathcal Q_s(K,t):=
\min\{t,\,B_EK^{-q_E},\,B_{\mathrm{sw}}K^{-q_{\mathrm{sw}}}\}
\]
for $K>0$. In particular, $B_E$ and $B_{\mathrm{sw}}$ are independent
of $A,c_0$ and of the unknown vorticity energy.

\begin{proposition}[Occupation-time reduction and data-controlled support bounds]
\label{prop:intro-occupation-control}
Under the assumptions of Theorem~\ref{thm:intro-residual-application},
the following hold for every $t\in(0,T)$:
\begin{enumerate}
\item[(i)] $S_H(t)\subseteq\mathcal T_{A,c_0}^{(s)}(w_D;t)$,
and on $(0,t)$ the three excess densities
$R_{s,-},R_{s,\mathrm{ex}},\overline R_s$ vanish
almost everywhere off $S_H(t)$.
\item[(ii)] If $\mathfrak R$ denotes any of the four residual densities
and $\mathfrak R\in L^p(0,T)$ for $1<p\le\infty$, set $\theta_p=1-1/p$
(with $\theta_\infty=1$). Then
\begin{equation}\label{eq:main-residual-occupation}
 \int_0^t\mathfrak R(\sigma)\,d\sigma\le
 \|\mathfrak R\|_{L^p(0,t)}(\tau_{A,c_0}^{(s)}(w_D;t))^{\theta_p}.
\end{equation}
For each of the three excess densities, $\tau_{A,c_0}^{(s)}(w_D;t)$
may be replaced by $\tau_H(t)$. Substituting
\eqref{eq:main-residual-occupation} into
Theorem~\ref{thm:intro-residual-application} bounds $X(t)$ and
$\|\Gamma\|_{V(Q_t)}$ in terms of $\|\mathfrak R\|_{L^p(0,t)}\tau^{\theta_p}$
(with $\tau=\tau_H(t)$ for the three excesses). If, in addition,
$\mathcal M\in L^q(0,T)$ for $q>0$, then
\begin{equation}\label{eq:main-residual-amplitude}
 \int_0^t\mathfrak R(\sigma)\,d\sigma\le
 \|\mathfrak R\|_{L^p(0,t)}\left(\frac{c_0}{A}\right)^{q\theta_p}
 \|\mathcal M\|_{L^q(0,t)}^{q\theta_p}.
\end{equation}
\item[(iii)] For $3<s\le6$, with $q_E,q_{\mathrm{sw}},\gamma_s,
B_E,B_{\mathrm{sw}}$ and $\mathcal Q_s$ as defined above, one has
\begin{align}
 \tau_{A,c_0}^{(s)}(w_D;t)&\le \mathcal Q_s(A,t),\\
 \tau_H(t)&\le\mathcal Q_s(H_s,t).
\end{align}
If $E_0>0$, then also
\begin{equation}\label{eq:intro-excess-c0-occupation}
 \tau_H(t)\le
 \min\left\{t,K_s(E_1/E_0)^2 c_0^{2s/3},
 B_{\mathrm{sw}}E_0^{-q_{\mathrm{sw}}}c_0^{\gamma_s}\right\}.
\end{equation}
In particular $\tau_H(t)=O(c_0^{\gamma_s})$ as $c_0\downarrow0$ at
fixed data and $s$, uniformly for $t<T$, with $\gamma_s>2s/3$ for
$3<s<6$; at $s=4$ one has the explicit bound
$\tau_H(t)\le U^2E_1^2 E_0^{-4}c_0^4$. If $E_0=0$ or $U=0$, both
occupations vanish. Moreover, the exponent $\gamma_s=s$ is sharp for
$3<s\le4$ in the cylinder class with only $(E_0,E_1,U)$ fixed
(Proposition~\ref{prop:sharp-three-data}).
\end{enumerate}
\end{proposition}

\begin{remark}[Scope of the conditional closure and safe band]
\label{rem:intro-closure-scope}
Pointwise closability~\eqref{eq:main-automatic-closability} is deduced
from the velocity, swirl and weighted interaction estimates, not imposed
as an extra assumption. Theorem~\ref{thm:intro-residual-application}
controls the \emph{global} rescaled-vorticity energy even in the
whole-space setting where only the interaction is localized near the
axis; its equivalence is an a priori characterization in the
regular-prefix class, not an independent velocity-only regularity
criterion. When $H_s=A$ the sets $S_H(t)$ and
$\mathcal T_{A,c_0}^{(s)}(w_D;t)$ coincide; when $H_s>A$, wedge
times in the safe band $A<\mathcal L_s\le H_s$ generate no excess over
$\mathcal B_s$. In Proposition~\ref{prop:intro-occupation-control},
the data-controlled occupation bounds do not bound the residual norm
$\|\mathfrak R\|_{L^p(0,t)}$ itself, and the closure constant in
Theorem~\ref{thm:intro-residual-application} need not be uniform as
$c_0\downarrow0$. Finally, if the signed or exact excess vanishes almost
everywhere, then $X$ is bounded by the data: wedge avoidance is
sufficient, but vanishing excess does not require wedge avoidance.
\end{remark}

Theorem~\ref{thm:intro-residual-application} is proved in
Section~\ref{subsec:quantitative-wedge-closure}
(Theorem~\ref{thm:excess-residual-bound}, built on the direct
space--time order reductions~\eqref{eq:closure-direct-reduction} for
$\Phi_D$ and $\Gamma_D$), while
Proposition~\ref{prop:intro-occupation-control} follows from
Proposition~\ref{prop:occupation-control-residual} and
Section~\ref{subsec:pde-occupation}
(Proposition~\ref{prop:swirl-energy-occupation}). To distinguish
geometric wedge entry from an actual interaction excess,
Section~\ref{subsec:pde-occupation} further constructs explicit smooth
trajectories: pure-swirl flows with positive occupation of $S_H^\Omega$
and zero residual in the unforced cylinder
(Proposition~\ref{prop:pure-swirl-wedge}), unforced cylinder flows
entering the wedge from outside (Proposition~\ref{prop:unforced-entry}),
forced stationary interacting flows with positive full residual but zero
excesses in the safe band (Proposition~\ref{prop:interacting-wedge}),
forced localized impulses above $H_s$ separating signed from exact
excess and showing noncomparison of full and majorized residuals
(Proposition~\ref{prop:active-excess}), and the unforced cylinder family
establishing sharpness of $\gamma_s=s$ for $3<s\le4$
(Proposition~\ref{prop:sharp-three-data}). No unconditional global
regularity claim is made.

\paragraph{Scope and broader research perspective.}
The present paper is conceived as a first step in a broader research
programme on concentration and scale-dependent dynamics in axisymmetric
flows. To this end, Sections~\ref{sec:functional-framework}--\ref{sec:occupation-time} establish a unified functional
framework for describing the spatial, spectral, and temporal aspects of
critical-wedge concentration. Its formulation is independent of the
underlying evolution equation and is intended to provide a common
analytical foundation for subsequent investigations of interscale
dynamics, occupation asymptotics, and coupled fluid systems. Section~\ref{sec:application}
establishes the connection between this framework and the axisymmetric
Navier--Stokes energy estimates: while the conditional energy closure
itself is proved independently of the functional diagnostics, the scale,
spectral, and occupation-time tools of Sections~\ref{sec:functional-framework}--\ref{sec:occupation-time} directly govern the
geometric and temporal interpretation of wedge entry and residual
support, and their mathematical role extends beyond the present closure
argument.

\paragraph{Guide to the reader.}
Readers primarily interested in the axisymmetric Navier--Stokes energy
estimates may follow the PDE path directly:
Section~\ref{subsec:origin-common} recalls the origin of the critical
wedge, Sections~\ref{sec:wedge-residual-comparison}
and~\ref{subsec:quantitative-wedge-closure} establish the residual
decomposition and quantitative energy closure,
and Section~\ref{subsec:pde-occupation} derives the data-controlled
occupation bounds together with explicit separating trajectories.
Readers interested in the complementary concentration theory may instead
start with Sections~\ref{sec:functional-framework}--\ref{sec:occupation-time},
which develop the equation-independent geometric, effective-scale,
frequency-space, and occupation-time descriptions of the critical wedge.
The conceptual distinction between geometric wedge entry, an actual
excess over the chosen closable level, and possible loss of regularity
is summarized in Section~\ref{subsec:warning-vs-obstruction}.

The paper is organized as follows. Section~\ref{sec:origin} recalls the
origin of the critical wedge. Section~\ref{sec:functional-framework}
introduces its abstract functional geometry and logarithmic
parametrization. Sections~\ref{sec:effective-scale} and~\ref{sec:effective-scale-threshold} develop the effective-volume and
scale description and sharp thresholds. Section~\ref{sec:dyadic-realization}
gives the Littlewood--Paley realization and Besov-tail bounds.
Section~\ref{sec:occupation-time} develops the occupation-time framework.
Section~\ref{sec:application} applies it to axisymmetric Navier--Stokes
trajectories, compares the residuals, proves the quantitative energy
closure, and derives data-controlled occupation bounds and explicit
examples. Section~\ref{sec:discussion} formulates open problems.

\section{Origin of the critical wedge}
\label{sec:origin}

We now recall the axisymmetric Navier--Stokes structure from which the
critical wedge originates.

In cylindrical coordinates, the velocity equations read
\begin{align}
v_{r,t}
+v'\cdot\nabla v_r
-\frac{v_\varphi^2}{r}
-\nu\left(\Delta-\frac1{r^2}\right)v_r
&=
-p_{,r}+f_r,
\\
v_{\varphi,t}
+v'\cdot\nabla v_\varphi
+\frac{v_r}{r}v_\varphi
-\nu\left(\Delta-\frac1{r^2}\right)v_\varphi
&=
f_\varphi,
\\
v_{z,t}
+v'\cdot\nabla v_z
-\nu\Delta v_z
&=
-p_{,z}+f_z,
\\
(r v_r)_{,r}+(r v_z)_{,z}
&=0,
\end{align}
where
\[
v'=v_re_r+v_ze_z,
\qquad
v'\cdot\nabla=v_r\partial_r+v_z\partial_z.
\]

Introducing the swirl
\[
u=rv_\varphi
\]
and the rescaled vorticity variables
\[
\Phi=\frac{\omega_r}{r},
\qquad
\Gamma=\frac{\omega_\varphi}{r},
\]
one obtains the coupled system
\begin{align}
\Phi_{,t}
+v'\cdot\nabla\Phi
-\nu\left(\Delta+\frac2r\partial_r\right)\Phi
-\left(\omega_r\partial_r+\omega_z\partial_z\right)
\frac{v_r}{r}
&=
\frac{F_r}{r},
\\
\Gamma_{,t}
+v'\cdot\nabla\Gamma
-\nu\left(\Delta+\frac2r\partial_r\right)\Gamma
+
2\frac{v_\varphi}{r}\Phi
&=
\frac{F_\varphi}{r},
\end{align}
where
\[
F:=\operatorname{curl}f.
\]

The swirl \(u=rv_\varphi\) satisfies
\[
u_{,t}
+
v'\cdot\nabla u
-
\nu\Delta u
+
\frac{2\nu}{r}u_{,r}
=
rf_\varphi.
\]

Multiplication by \(\Phi\) and \(\Gamma\), respectively, produces the
nonlinear interaction.

For either physical domain \(\mathcal O\in\{\Omega,\mathbb R^3\}\), we set
\[
X(t)
:=
\left(
\|\Phi\|_{V(Q_t)}^2
+
\|\Gamma\|_{V(Q_t)}^2
\right)^{1/2},
\]
where \(Q_t:=\mathcal O\times(0,t)\) and
\[
\|g\|_{V(Q_t)}
:=
\|g\|_{L^\infty(0,t;L^2(\mathcal O))}
+
\|\nabla g\|_{L^2(Q_t)}.
\]
We also write
\[
i_g(t)
:=
\int_{\mathcal O}
\frac{v_\varphi}{r}\Phi\Gamma\,dx,
\qquad
I(t)
:=
\int_0^t |i_g(\tau)|\,d\tau.
\]
For the accumulated energy estimate we use the global amplitudes
\[
M_g(\tau)
:=
\|v_\varphi(\tau)\|_{L^\infty(\mathcal O)},
\qquad
M_*(t)
:=
\|v_\varphi\|_{L^\infty(Q_t)}
=
\operatorname*{ess\,sup}_{0<\tau<t}
M_g(\tau).
\]
The quantity \(M_*(t)\) appears in the time-integrated energy estimate,
whereas the critical wedge is defined pointwise in time through the
time-dependent norm maps
\[
\mathcal L_s(t)=\|v_\varphi(t)\|_{L^s(\mathcal O)},
\qquad
\mathcal M(t)=\|v_\varphi(t)\|_{L^\infty(\mathcal O)}
\]
(or their localized counterparts below in the whole space).
The pointwise regime decomposition is applied for almost every time
and the resulting estimates are then integrated over \((0,t)\).

\subsection{The bounded-cylinder setting}
\label{subsec:origin-cylinder}

The boundary conditions from Section~\ref{sec:introduction} imply
\[
\Phi=\Gamma=0
\qquad\text{on }\partial\Omega\times(0,T).
\]
In a bounded cylinder, multiplication of the equations for \(\Phi\) and
\(\Gamma\) by \(\Phi\) and \(\Gamma\), respectively, gives, for each fixed
\(0<\delta<1\), the estimate
\begin{equation}
\label{eq:basic-energy-origin}
X(t)^2
\le
C_\delta(\mathrm{data})
\bigl(1+M_*(t)^{2\delta}\bigr)
\bigl(1+I(t)\bigr).
\end{equation}
The estimate~\eqref{eq:basic-energy-origin} follows directly from
\eqref{eq:ns-energy-inequality} of Lemma~\ref{lem:closure-base-energy},
since in the cylinder \(i_D=i_g\) and
\(\int_0^t(-i_D(\tau))_+\,d\tau\le I(t)\). The interaction
\[
\int_{\Omega}
\frac{v_\varphi}{r}\Phi\Gamma\,dx
\]
is the only term whose treatment depends essentially on the distribution
of \(v_\varphi\).

For nonzero fields the first mechanism applies when the ratio \(\lambda_s\) is bounded from
below:
\begin{equation}
\label{eq:origin-cylinder-ratio}
\lambda_s(t)
=
\frac{\mathcal L_s^\Omega(t)}{\mathcal M^\Omega(t)}
\ge c_0.
\end{equation}
In this regime the \(L^\infty\) amplitude cannot be arbitrarily large
relative to the \(L^s\)-size. Equivalently,
\[
\mathcal M^\Omega(t)\le \frac{1}{c_0}\mathcal L_s^\Omega(t).
\]
The lower-ratio condition alone is not an $L^s$-bound. In combination
with the basic $L^2$ velocity bound $E_0$, however,
$(\mathcal L_s^\Omega)^s\le (\mathcal M^\Omega)^{s-2}E_0^2$ implies
$\mathcal L_s^\Omega\le c_0^{-(s-2)/2}E_0$ in this regime. This pointwise argument is
proved in Lemma~\ref{lem:wedge-pointwise-interaction}.
This relation prevents excessive concentration and allows the
\(L^s\)-estimate for \(v_\varphi\) to be combined with the weighted
Hardy inequality, interpolation, and the order-reduction estimate for
\(\Phi\). The resulting nonlinear contribution has the schematic form
\begin{equation}
\label{eq:origin-good-ratio}
|i_g(t)|
\le
C\!\left(\mathrm{data},\frac{1}{c_0}\right)
\mathcal E(t)^{\alpha}
\mathcal D_{\mathrm{diss}}(t)^{2-\alpha},
\qquad
\alpha>0,
\end{equation}
where \(\mathcal E\) denotes a lower-order energy factor and
\(\mathcal D_{\mathrm{diss}}\) denotes the dissipative part of \(X\). After Young's
inequality, the exponent deficit \(\alpha>0\) makes the interaction
subquadratic after the time-integrated order reduction; the actual
absorption, including the amplitude factor, is established in
Section~\ref{subsec:quantitative-wedge-closure}.

A second mechanism is available when the \(L^s\)-norm itself is bounded:
\begin{equation}
\label{eq:origin-cylinder-small-Ls}
\mathcal L_s^\Omega(t)\le A.
\end{equation}
In this case one estimates the interaction directly in terms of \(A\).
Without reproducing the complete interpolation argument, one obtains a bound of the form
\begin{equation}
\label{eq:origin-bounded-Ls-interaction}
|i_g(t)|
\le
C(\mathrm{data})\,A^{1-d}
\|\Phi(t)\|_{L^2}^{\alpha_0}
\|\Gamma(t)\|_{L^2}^{\alpha_0}
\|\nabla\Phi(t)\|_{L^2}^{1-\alpha_0}
\|\nabla\Gamma(t)\|_{L^2}^{1-\alpha_0},
\end{equation}
where \(0\le d<1\) and
\[
\alpha_0
=
\frac{(s-3)(1-d)}{2s}>0.
\]
Again, the positivity of \(\alpha_0\), together with the order-reduction
estimate for \(\Phi\), lowers the effective order of the nonlinearity
below two.

The important point is that the conditions
\[
\lambda_s(t)<c_0
\qquad\text{and}\qquad
\mathcal L_s^\Omega(t)\le A
\]
are not equivalent. The first one is a concentration condition, whereas
the second one is a size condition. The bounded-\(L^s\) estimate controls
only the part of the small-ratio regime for which the integral size remains
below the threshold \(A\).

Consequently, the bounded-cylinder argument naturally separates the
norm plane into the following three regions:
\begin{align}
\mathcal R_1
&=
\{\mathcal L_s^\Omega\le A\},
\label{eq:origin-R1}
\\
\mathcal R_2
&=
\left\{
\mathcal L_s^\Omega>A,\quad
\mathcal L_s^\Omega\ge c_0\mathcal M^\Omega
\right\},
\label{eq:origin-R2}
\\
\mathcal R_3
&=
\left\{
\mathcal L_s^\Omega>A,\quad
\mathcal L_s^\Omega<c_0\mathcal M^\Omega
\right\}.
\label{eq:origin-R3}
\end{align}
The first region is controlled by the bounded-\(L^s\) mechanism, and
the second by the lower-ratio mechanism. The third region is not covered
by either of the two tests as stated. This is not a failure of the actual energy closure: Section~\ref{sec:wedge-residual-comparison} identifies a safe band within this region when $H_s>A$.

\subsection{The whole-space Cauchy problem}
\label{subsec:origin-whole-space}
\label{subsec:origin-cauchy}

In the whole-space problem the analysis is separated into a near-axis
part and a far-axis part by means of a radial partition of unity.
Let \(\zeta\) be equal to one near the axis and vanish outside a small
cylindrical neighborhood, and let \(\vartheta\) be the complementary
cutoff. The contribution supported away from the axis is controlled by
standard estimates, while the singular interaction is contained in the
localized variables
\[
\widetilde{\Phi}=\Phi\zeta,
\qquad
\widetilde{\Gamma}=\Gamma\zeta.
\]

We define the localized interaction by
\[
\widetilde{i}(t)
:=
\int_{\mathbb R^3}
\frac{v_\varphi}{r}\,
\widetilde{\Phi}\widetilde{\Gamma}\,dx,
\qquad
\widetilde{I}(t)
:=
\int_0^t |\widetilde{i}(\tau)|\,d\tau.
\]

The localized energy quantity
\[
\widetilde{X}(t)
=
\left(
\|\widetilde{\Phi}\|_{V(\mathbb R^3_t)}^2
+
\|\widetilde{\Gamma}\|_{V(\mathbb R^3_t)}^2
\right)^{1/2}
\]
satisfies, for each fixed \(0<\delta<1\),
\[
\widetilde X(t)^2
\le
C_\delta(\mathrm{data},r_0)
\bigl(1+M_*(t)^{2\delta}\bigr)
\bigl(1+\widetilde I(t)\bigr),
\]
where
\[
M_*(t)
=
\|v_\varphi\|_{L^\infty(\mathbb R^3_t)}
=
\operatorname*{ess\,sup}_{0<\tau<t}
\|v_\varphi(\tau)\|_{L^\infty(\mathbb R^3)}.
\]

This bound follows directly from the global-energy estimate
\eqref{eq:ns-energy-inequality} of Lemma~\ref{lem:closure-base-energy}
in Section~\ref{subsec:quantitative-wedge-closure}, together with
\(\widetilde X(t)\le C(\zeta,T)X(t)\) and the identity
\(\widetilde i=i_{\mathrm{loc}}\) (whence
\(\int_0^t(-i_{\mathrm{loc}}(\tau))_+\,d\tau\le\widetilde I(t)\)),
without assuming a separate energy balance for the cutoff vorticity
equations.
The accumulated amplitude \(M_*(t)\) appearing in the energy
estimate is distinct from the instantaneous localized amplitude
\[
\mathcal M^{\mathrm{loc}}(t)
=
\|v_\varphi(t)\zeta_1\|_{L^\infty(\mathbb R^3)}
\]
used below to define the localized critical wedge.
Here \(\zeta_1\) is equal to one on a slightly larger neighborhood of
the support of \(\zeta\). The relevant localized \(L^s\)-size is then
\[
\mathcal L_s^{\mathrm{loc}}(t)
=
\|v_\varphi(t)\zeta_1\|_{L^s(\mathbb R^3)}.
\]

The whole-space formulation separates the localized norm plane into
the following three regimes:
\[
\mathcal L_s^{\mathrm{loc}}\le A,
\]
\[
\mathcal L_s^{\mathrm{loc}}>A,
\qquad
\mathcal L_s^{\mathrm{loc}}\ge c_0\mathcal M^{\mathrm{loc}},
\]
and
\[
\mathcal L_s^{\mathrm{loc}}>A,
\qquad
\mathcal L_s^{\mathrm{loc}}<c_0\mathcal M^{\mathrm{loc}}.
\]

The first regime is controlled by the bounded localized \(L^s\)-norm.
In the second regime, the lower bound on the ratio prevents the
localized \(L^\infty\)-amplitude from becoming too large relative to
the localized \(L^s\)-size. In both cases the closable interaction, integrated in time, is controlled
by a subquadratic power of the full energy $X$, as shown in
Section~\ref{subsec:quantitative-wedge-closure}.

The remaining regime consists of the times for which
\[
\mathcal L_s^{\mathrm{loc}}(t)>A,
\qquad
\frac{\mathcal L_s^{\mathrm{loc}}(t)}
     {\mathcal M^{\mathrm{loc}}(t)}
<c_0.
\]
This is the localized critical wedge regime.
Thus localization changes the norm variables, but not the geometry of
the geometric remainder.

\subsection{The common three-regime decomposition}
\label{subsec:origin-common}

The two settings lead to the same three-regime decomposition.
Let
\[
\mathcal L_s=\mathcal L_s(t),
\qquad
\mathcal M=\mathcal M(t),
\]
where the time-dependent norm maps may be cylinder ($\mathcal L_s^\Omega,\mathcal M^\Omega$) or localized near the symmetry axis ($\mathcal L_s^{\mathrm{loc}},\mathcal M^{\mathrm{loc}}$).

For fixed thresholds \(A>0\) and \(c_0>0\), exactly one of the following
three alternatives holds:
\begin{enumerate}
\item
\[
\mathcal L_s\le A;
\]
\item
\[
\mathcal L_s>A,
\qquad
\mathcal L_s\ge c_0\mathcal M;
\]
\item
\[
\mathcal L_s>A,
\qquad
\mathcal L_s<c_0\mathcal M.
\]
\end{enumerate}
Indeed,
\[
\{\mathcal L_s\le A\}
\cup
\left\{
\mathcal L_s>A,\ \mathcal L_s\ge c_0\mathcal M
\right\}
\cup
\left\{
\mathcal L_s>A,\ \mathcal L_s<c_0\mathcal M
\right\}
\]
is a disjoint partition of the admissible norm plane, including $(0,0)$ in the first region.

The first regime is controlled by the bounded-\(L^s\) mechanism,
whereas the second is controlled by the lower-ratio mechanism.
In both cases the nonlinear term can
be reduced to a power strictly below the quadratic energy level.

The third regime combines the failure of both mechanisms:
\[
\mathcal L_s>A
\]
excludes the bounded-\(L^s\) estimate, while
\[
\mathcal L_s<c_0\mathcal M
\]
excludes the lower-ratio estimate. It is therefore the only one of the
three regions not covered by the two sufficient tests described above.

The third region,
\begin{equation}
\label{eq:norm-plane-wedge}
\left\{
(L,M)\in(0,\infty)^2:
L>A,\quad \frac{L}{M}<c_0
\right\},
\end{equation}
will be called the critical wedge region in the norm plane.
Equivalently, it is given by
\[
L>A,
\qquad
M>\frac{L}{c_0}.
\]

Thus the critical wedge region describes the simultaneous occurrence
of large integral size and disproportionately large amplitude.

In the next section, the same condition will be imposed on the norm
pair
\[
\bigl(L_s(f),M(f)\bigr)
\]
associated with a function \(f\). This leads to the corresponding
functional critical wedge.

The word \emph{critical} refers here to the role of this regime in the
estimate, rather than to a scaling-critical function space. The wedge
is the exact remainder left after the two sufficient tests
have been separated, not a set of necessarily active interactions. The subsequent sections study this remainder as a
functional concentration region, relate it to an effective spatial scale
and to high-frequency tails, and quantify the amount of time for which a
trajectory occupies it.

The abstract wedge geometry is meaningful for every \(1\le s<\infty\).
In the Navier--Stokes estimates motivating this construction, the
admissible range of \(s\) is determined by the corresponding interaction
estimate and may be more restrictive.

\subsection{Comparison with O\.{z}a{\'n}ski and Zaj\k{a}czkowski}
\label{subsec:comparison-OZ}

The work \cite{OZ} is an important antecedent of the lower-ratio
mechanism. Its cylinder geometry, velocity boundary conditions, swirl
maximum principle, and use of the rescaled vorticities $\Phi,\Gamma$
are closely related to the present setting. We distinguish its
time-integrated criterion from our pointwise concentration sets.
In the following comparison the theorem and equation numbers of
\cite{OZ} refer to the arXiv version~2 of that paper.

\paragraph{Time-supremum versus instantaneous ratios.}
For a regular prefix $(0,t)$ in the cylinder, write
\[
 \widehat L_s(t)=\|v_\varphi\|_{L^\infty(0,t;L^s(\Omega))},
 \qquad
 \widehat M(t)=\|v_\varphi\|_{L^\infty(\Omega\times(0,t))}.
\]
The condition in \cite[Theorem~1.1, Eq.~(1.21)]{OZ} concerns
$\widehat L_s(t)\ge c_0\widehat M(t)$, with $s>3$, and finite norms
on the regular prefix. It is not a pointwise lower bound on
$\mathcal L_s^\Omega(\sigma)/\mathcal M^\Omega(\sigma)$. The two time suprema need not be achieved at
the same time; in particular this condition need not exclude
instantaneous small ratios.

There is, however, a precise connection at the level of the basic energy.
With the data bound $E_0$ of \eqref{eq:closure-data}, interpolation on
each time slice and taking essential suprema give
\[
 \widehat L_s(t)^s\le E_0^2\widehat M(t)^{s-2}.
\]
Under the time-supremum ratio condition and $\widehat M(t)>0$,
\[
 \widehat M(t)\le E_0 c_0^{-s/2},
 \qquad
 \widehat L_s(t)\le E_0 c_0^{-(s-2)/2}.
\]
The zero-amplitude case is immediate. Therefore $\mathcal L_s^\Omega(\sigma)\le H_s$
for almost every $\sigma\in(0,t)$ and the excess-support set
$S_H^\Omega(t)$ of Proposition~\ref{prop:intro-occupation-control} is null.
The exact, signed and norm-majorized excesses consequently vanish on
that prefix. This conclusion requires neither pointwise ratio avoidance
nor a comparison of the times attaining the two suprema. Conversely,
absence of excess, or even $\mathcal L_s^\Omega\le H_s$ almost everywhere, need not
imply the time-supremum ratio condition. This comparison is made on
finite-norm regular prefixes, not by dividing infinite norms.

\paragraph{The bounded-size condition in the earlier joint work.}
The cylinder preprint \cite{GZAngularLinfty} (arXiv:2507.14964, v3)
studies the distinct hypothesis $\widehat L_s(T)\le A$ with $s>3$.
Here $A$ is a prescribed norm bound, not an estimate of that norm
deduced from the initial data and forcing. On every regular prefix
this hypothesis implies $\mathcal L_s^\Omega(\sigma)\le A$ a.e.; consequently the
geometric wedge itself is unoccupied and all the wedge residuals
vanish. By contrast, the time-supremum lower-ratio condition of
\cite{OZ} implies absence of excess by the preceding calculation,
but not necessarily absence of geometric occupation. The two
uniform hypotheses are neither mutually exclusive nor exhaustive:
the upper bound on the size controls a different aspect of the
trajectory from a lower bound on the ratio. Their failure on a
time interval is not equivalent to instantaneous wedge membership.
The pointwise partition \eqref{eq:origin-R1}--\eqref{eq:origin-R3}
uses the two tests at the same time and identifies precisely their
common complement. This is the mechanism first isolated in
\cite{GZCylinderWedge,GZCauchyWedge}. Our estimates are conditional
a priori estimates on regular prefixes; in particular a bound
involving the prescribed $A$ is not represented as an unconditional
estimate in terms of just the initial datum and forcing.

\paragraph{Energy reduction and conditional conclusions.}
For clarity, let $X_{\mathrm{OZ}}$ denote the rescaled-vorticity
energy in the notation of \cite{OZ}, and let $\varepsilon\in(0,1)$
denote their order-reduction parameter. Their Theorem~1.1,
Eqs.~(1.19)--(1.20), gives bounds of the form
\[
 \|\Phi\|_{L^2(Q_t)}
 \le C_\varepsilon(1+\widehat M^\varepsilon)
              X_{\mathrm{OZ}}^{1/2}+C_\varepsilon,
 \qquad
 \widehat M\le C(1+X_{\mathrm{OZ}}^{3/4}).
\]
Under their ratio hypothesis, Eq.~(1.22) further gives
\[
 \widehat L_s\le C_{s,\varepsilon}
 c_0^{1-s/(2-\varepsilon)}
 \bigl(1+X_{\mathrm{OZ}}^{1/(4-2\varepsilon)}\bigr).
\]
Constants here carry the data dependence of the cited estimates.
Their proof uses the unscaled vorticity energy and the angular
amplitude estimates (Lemmas~6.1--6.2).
Here we exploit
\[
 \Phi=-\partial_z(v_\varphi/r),
 \qquad
 \|\Phi_D\|_{L^2(Q_t)}^2\le E_1 X(t)
\]
by integration in $z$ (the precise norms and boundary conditions are
given in \eqref{eq:closure-direct-reduction}). This removes the
amplitude factor from that particular reduction. Combined with the
meridional elliptic estimate, the weighted interaction bound and the
separate vorticity energy identities, it gives explicit dependence
on the integrated adverse interaction in
Theorem~\ref{thm:excess-residual-bound}. We do not claim the angular
amplitude exponent $3/4$ itself as a new estimate. The weighted
stream-function estimates of \cite{OZ} and the related elliptic
control are part of the background of this argument.

Theorem~1.2 of \cite{OZ} uses the time-supremum ratio for $s>6$
to control the rescaled-vorticity energy by the data. Their
Theorem~1.3, under further hypotheses, also obtains higher-order
space--time regularity. Our conclusion for $s>3$ is instead a
quantitative conditional energy estimate in both the cylinder and
the localized whole-space setting, with the full rescaled-vorticity
energy controlled in both. The condition is expressed through the
time integral of a residual; the ratio hypothesis is not imposed
on the whole trajectory. Neither the finite-prefix implication above
nor the wider exponent range should be read as a claim to subsume
the higher-order regularity or continuation theorem of \cite{OZ}.

\paragraph{Concentration and occupation.}
The earlier companion preprints \cite{GZCylinderWedge,GZCauchyWedge}
identify the residual wedge in the corresponding estimates.
The present paper develops its effective-scale and frequency
description and its two-parameter occupation surface, and separates
the geometric wedge from the support of the actual excess. In
particular, the basic energy and maximum-principle inputs also appear
in \cite[Eq.~(2.7), Lemma~2.4]{OZ}. Their use here to obtain a mixed-norm
moment and a quantitative occupation exponent is the subject of
Proposition~\ref{prop:swirl-energy-occupation}, not a claim that those
inputs are new. The estimate in
Proposition~\ref{prop:swirl-energy-occupation} quantifies the
occupation of $S_H(t)$ without assuming a lower ratio.
These conclusions address a different question from the
time-supremum criterion: they quantify the size of the possible
excess-support set even when lower-ratio control fails.
The pure-swirl examples in Section~\ref{subsec:pde-occupation}
show why positive occupation cannot by itself be equated with an
obstruction to regularity. A data-bound for the integral of the
excess on general trajectories remains an open problem.

\section{Abstract functional framework}
\label{sec:functional-framework}

Throughout the abstract framework, let $\mathcal D\subset\mathbb R^3$
be measurable with $|\mathcal D|>0$ (possibly infinite), and let
$1\le s<\infty$. For every function
\[
f\in L^s(\mathcal D)\cap L^\infty(\mathcal D),
\]
we set
\[
L_s(f):=\|f\|_{L^s(\mathcal D)},
\qquad
M(f):=\|f\|_{L^\infty(\mathcal D)}.
\]

Throughout the paper, $A>0$ denotes an $L^s$-size threshold,
whereas $c_0>0$ denotes a concentration parameter. The regime of primary
interest is $0<c_0<1$.

\subsection{Norm variables and the critical wedge}

We define the functional counterpart of the norm-plane region in
Section~\ref{subsec:origin-common}.

\begin{definition}
The functional critical wedge associated with the parameters
\(A\), \(c_0\), and \(s\) is
\begin{equation}
\label{eq:functional-wedge}
\mathcal W_{A,c_0}^{(s)}(\mathcal D)
:=
\left\{
f\in L^s(\mathcal D)\cap L^\infty(\mathcal D):
L_s(f)>A,\quad
L_s(f)<c_0M(f)
\right\}.
\end{equation}

We also define the corresponding closed wedge by
\[
\mathcal W_{A,c_0}^{(s),\mathrm{cl}}(\mathcal D)
:=
\left\{
f\in L^s(\mathcal D)\cap L^\infty(\mathcal D):
L_s(f)\ge A,\quad
L_s(f)\le c_0M(f)
\right\}.
\]
\end{definition}

In particular, wedge membership implies $M(f)>A/c_0$.

\subsection{Logarithmic parametrization}

For logarithmic coordinates we use fixed dimensionless units: a
reference length $\ell_0>0$ and reference amplitude $m_0>0$, so that
the numerical norms are $M/m_0$ and $L_s/(m_0\ell_0^{3/s})$,
and thresholds are rescaled accordingly. Equivalently all formulas
use these units with $\ell_0=m_0=1$.
For every nonzero
\[
f\in L^s(\mathcal D)\cap L^\infty(\mathcal D),
\]
we introduce the logarithmic norm coordinates
\begin{equation}
\label{eq:logarithmic-coordinates}
x_s(f):=\log L_s(f),
\qquad
y_s(f):=\log\frac{M(f)}{L_s(f)}.
\end{equation}

\begin{remark}
The reference units are fixed throughout the logarithmic and
occupation-surface formulas; dimensional PDE estimates can equivalently
be written in the original physical units.
\end{remark}

We also set
\[
a:=\log A,
\qquad
b:=\log\frac{1}{c_0}.
\]

With this notation, the wedge conditions
\[
L_s(f)>A,
\qquad
L_s(f)<c_0M(f)
\]
are equivalent to
\[
x_s(f)>a,
\qquad
y_s(f)>b.
\]

Hence the functional wedge is mapped by
\[
\mathcal N_s(f):=
\bigl(x_s(f),y_s(f)\bigr)
\]
into the rectangular logarithmic region
\[
W_{a,b}
:=
\left\{
(x,y)\in\mathbb R^2:
x>a,\quad y>b
\right\}.
\]

Under the logarithmic norm map, the closed functional wedge
$\mathcal W_{A,c_0}^{(s),\mathrm{cl}}(\mathcal D)$ is mapped into the closed
logarithmic region
\[
\overline{W}_{a,b}
=
\left\{
(x,y)\in\mathbb R^2:
x\ge a,\quad y\ge b
\right\}.
\]

The first coordinate measures the size of the $L^s$ norm, whereas
the second coordinate measures the concentration gap between the
$L^\infty$ amplitude and the $L^s$ norm. Thus increasing $x$ moves
the function toward larger integral size, while increasing $y$
corresponds to stronger concentration.

Since
\[
\log M(f)
=
x_s(f)+y_s(f),
\]
the level sets of the amplitude are straight lines
\[
x+y=\log M
\]
in logarithmic coordinates.

\subsection{Monotonicity of the wedge family}

The family of critical wedges is monotone with respect to both
threshold parameters.

\begin{lemma}[Monotonicity of the wedge family]
Let
\[
A_2\ge A_1>0,
\qquad
0<c_{0,2}\le c_{0,1}.
\]
Then
\[
\mathcal W^{(s)}_{A_2,c_{0,2}}(\mathcal D)
\subseteq
\mathcal W^{(s)}_{A_1,c_{0,1}}(\mathcal D).
\]
The same inclusion holds for the corresponding closed wedges.
\end{lemma}

\begin{proof}
Let
\[
f\in\mathcal W^{(s)}_{A_2,c_{0,2}}(\mathcal D).
\]
Then
\[
L_s(f)>A_2\ge A_1
\]
and
\[
\frac{L_s(f)}{M(f)}
<c_{0,2}\le c_{0,1}.
\]
Therefore
\[
f\in\mathcal W^{(s)}_{A_1,c_{0,1}}(\mathcal D).
\]
The proof for the closed wedges is identical.
\end{proof}

Equivalently, $W_{a_2,b_2}\subseteq W_{a_1,b_1}$ for
$a_2\ge a_1$, $b_2\ge b_1$.

\subsection{Wedge membership along trajectories}

Let
\[
f:(0,T)\longrightarrow L^s(\mathcal D)\cap L^\infty(\mathcal D)
\]
be a trajectory with measurable norm maps; zero times are allowed. We define the set of wedge times by
\[
\mathcal T_{A,c_0}^{(s)}(f;T)
:=
\left\{
t\in(0,T):
f(t)\in\mathcal W_{A,c_0}^{(s)}(\mathcal D)
\right\}.
\]

Equivalently,
\[
\mathcal T_{A,c_0}^{(s)}(f;T)
=
\left\{
t\in(0,T):
L_s(f(t))>A,\quad
L_s(f(t))<c_0M(f(t))
\right\}.
\]

By the monotonicity of the wedge family,
\[
A_2\ge A_1,
\qquad
c_{0,2}\le c_{0,1}
\]
imply
\[
\mathcal T_{A_2,c_{0,2}}^{(s)}(f;T)
\subseteq
\mathcal T_{A_1,c_{0,1}}^{(s)}(f;T).
\]

The measure of this set will be studied in Section~\ref{sec:occupation-time}.

\subsection{Logarithmic and multiplicative wedge depth}

For every $\alpha\ge0$, set $\theta=\alpha s/3$. In the natural interpolation range $0\le\alpha\le 3/s$, one has $\theta\in[0,1]$. The logarithmic and multiplicative wedge depths are defined respectively by
\begin{equation}
\label{eq:wedge-depths}
 K_{\alpha,s}(a,b) := a + \theta b, \qquad \kappa_{\alpha,s}(A,c_0) := e^{K_{\alpha,s}(a,b)} = A c_0^{-\theta}.
\end{equation}
These parameters explicitly quantify the depth of the concentration wedge.

\section{Effective scale}
\label{sec:effective-scale}

In this section we associate with every nonzero function
\[
f\in L^s(\mathcal D)\cap L^\infty(\mathcal D)
\]
two quantities describing the effective spatial extent of the region
on which the amplitude of $f$ is concentrated.

\subsection{Effective volume}\label{subsec:effective-volume}

\begin{definition}
Let $1\le s<\infty$. For every nonzero
\[
f\in L^s(\mathcal D)\cap L^\infty(\mathcal D),
\]
we define its effective $L^s$-volume by
\begin{equation}
\label{eq:effective-volume}
V_{\mathrm{eff},s}(f)
:=
\left(
\frac{L_s(f)}{M(f)}
\right)^s.
\end{equation}
\end{definition}

By the definitions of $L_s(f)$ and $M(f)$,
\[
V_{\mathrm{eff},s}(f)
=
\frac{\|f\|_{L^s(\mathcal D)}^s}
     {\|f\|_{L^\infty(\mathcal D)}^s}
=
\int_{\mathcal D}
\left(
\frac{|f(x)|}{M(f)}
\right)^s
\,dx.
\]

Thus $V_{\mathrm{eff},s}(f)$ is an exact functional quantity.
It measures the volume of a set on which a function of amplitude
$M(f)$ would have the same $L^s$ mass as $f$.

If $|\mathcal D|<\infty$, then $0<V_{\mathrm{eff},s}(f)\le
|\mathcal D|$, since the integrand is bounded by $1$.

\begin{example}
Let
\[
f(x)=m\,\mathbf 1_E(x),
\]
where $m>0$ and $E\subset\mathcal D$ is measurable with
$0<|E|<\infty$. Then
\[
M(f)=m,
\qquad
L_s(f)=m|E|^{1/s},
\]
and therefore
\[
V_{\mathrm{eff},s}(f)=|E|.
\]
For a constant-amplitude profile, the effective volume is exactly the
volume of its support.
\end{example}

\paragraph{Exact connection with volumetric intermittency.}
The effective volume \eqref{eq:effective-volume} is closely related
to the volume factors developed by Cheskidov and Shvydkoy in
\cite[Section~3.1, Eq.~(55)]{CSVolumetric2023} (equation numbering
as in arXiv:2203.11060). To distinguish their normalized factors
from physical volumes, write $\mathsf V_{q,p}^{\mathrm{CS}}$ for
their functional. In the case $0<|\mathcal D|<\infty$ put
$d\mu=dx/|\mathcal D|$ and
$\langle h\rangle_\mu=\int_{\mathcal D}h\,d\mu$.
For $p>s>0$ the definition can be written as
\[
 \mathsf V_{s,p}^{\mathrm{CS}}(f;\mu)
 =\frac{\langle |f|^s\rangle_\mu^{p/(p-s)}}
        {\langle |f|^p\rangle_\mu^{s/(p-s)}}
 =\left(\frac{\|f\|_{L^s(\mu)}}{\|f\|_{L^p(\mu)}}\right)^{sp/(p-s)}.
\]
For nonzero $f\in L^s(\mathcal D)\cap L^\infty(\mathcal D)$ with
$s\ge1$, the normalized $L^p(\mu)$ norms converge to
$M(f)$ as $p\to\infty$. Since $sp/(p-s)\to s$, the endpoint
factor satisfies
\[
 \mathsf V_{s,\infty}^{\mathrm{CS}}(f;\mu)
 =\frac{\langle |f|^s\rangle_\mu}{M(f)^s}.
\]
It follows that
\begin{equation}\label{eq:volume-CS-endpoint}
 V_{\mathrm{eff},s}(f)
 =|\mathcal D|\,\mathsf V_{s,\infty}^{\mathrm{CS}}(f;\mu).
\end{equation}
This equality includes the distinction between the dimensionless
quantity on the probability space and the volume in physical
coordinates. On an infinite-measure domain we use the unnormalized
definition \eqref{eq:effective-volume}, rather than a probability
normalization of the entire domain. If $\mathcal D_n$ increases
to $\mathcal D$, each $\mathcal D_n$ has positive finite measure,
and $f$ is nonzero, the restricted fields are nonzero for all
sufficiently large $n$. Then monotone convergence of the integrals
and of the essential suprema gives
\[
 \lim_{n\to\infty}|\mathcal D_n|\,
 \mathsf V_{s,\infty}^{\mathrm{CS}}
 (f|_{\mathcal D_n};dx/|\mathcal D_n|)
 =V_{\mathrm{eff},s}(f).
\]
In particular the unnormalized version is well defined without
introducing a distinguished bounded observation region.

An earlier formulation in \cite{CSIntermittency2014} uses active
volumes of dyadic velocity blocks $v_j$ on a periodic domain of side
length $L$. In their space--time averaging convention the volume
at block $j$ is
\[
 V_j^{\mathrm{CS}}=
 L^3\,\frac{\langle |v_j|^2\rangle^3}{\langle |v_j|^3\rangle^2}
 =L^3\,\mathsf V_{2,3}^{\mathrm{CS}}(v_j;\mu_{x,t}),
\]
where the factor on the right is formed with the probability
measure $\mu_{x,t}$ on the space--time region. The equality is
an application of the later two-exponent definition. Such blockwise
volumes and their variation over scales describe intermittency.
In the present construction the endpoint factor is evaluated
on the entire selected spatial profile at an individual time;
no increment, dyadic projection or time average is implicit in
\eqref{eq:effective-volume}. These are different observables,
even though they use the same moment-ratio principle.

On a finite-measure domain the wedge itself is exactly characterized
by the two requirements
\[
 L_s(f)>A,\qquad
 \mathsf V_{s,\infty}^{\mathrm{CS}}(f;\mu)<\frac{c_0^s}{|\mathcal D|}.
\]
The volume factor alone is invariant under multiplication of
$f$ by a nonzero constant, whereas at a fixed $A$ the size test
is not. Therefore the concentration condition alone cannot
characterize the wedge. The contribution of the present framework
is this coupling of integral size and concentration, with the
subsequent threshold, occupation and residual estimates, rather
than the introduction of the moment-ratio volume itself.
Neither the endpoint volume nor its cubic root is a statement
about the shape, exact support, or fractal dimension of a flow.

\subsection{Effective spatial scale}

Since the ambient spatial dimension is three, we define the effective
linear scale as the cubic root of the effective volume.

\begin{definition}
For every nonzero
\[
f\in L^s(\mathcal D)\cap L^\infty(\mathcal D),
\]
the effective spatial scale is defined by
\[
\ell_{\mathrm{eff},s}(f)
:=
V_{\mathrm{eff},s}(f)^{1/3}.
\]
Equivalently,
\begin{equation}
\label{eq:effective-scale}
\ell_{\mathrm{eff},s}(f)
=
\left(
\frac{L_s(f)}{M(f)}
\right)^{s/3}.
\end{equation}
\end{definition}

The quantity $\ell_{\mathrm{eff},s}(f)$ should be understood as an
effective one-scale description of concentration. It is not asserted
that $f$ is supported in a ball of radius
$\ell_{\mathrm{eff},s}(f)$, nor that all spatial oscillations occur at
this single scale.

For the profile
\[
f(x)=m\,\mathbf 1_{B_r}(x),
\]
one has
\[
V_{\mathrm{eff},s}(f)=|B_r|
\]
and therefore
\[
\ell_{\mathrm{eff},s}(f)
=
|B_1|^{1/3}r.
\]
Hence the effective scale agrees with the geometric radius up to the
dimensional constant $|B_1|^{1/3}$.

\subsection{Elementary consequences of wedge membership}

The wedge condition immediately imposes an upper bound on both the
effective volume and the effective spatial scale.

\begin{proposition}
\label{prop:elementary-wedge-consequences}
Let $A>0$, $c_0>0$, and let
\[
f\in\mathcal W_{A,c_0}^{(s)}(\mathcal D).
\]
Then
\begin{equation}
\label{eq:wedge-effective-consequences}
V_{\mathrm{eff},s}(f)<c_0^s,
\quad
\ell_{\mathrm{eff},s}(f)<c_0^{s/3},
\quad\text{and}\quad
M(f)>\frac{A}{c_0}.
\end{equation}
\end{proposition}

\begin{proof}
Since
\[
\frac{L_s(f)}{M(f)}<c_0,
\]
raising both sides to the power $s$ gives
\[
V_{\mathrm{eff},s}(f)
=
\left(
\frac{L_s(f)}{M(f)}
\right)^s
<c_0^s.
\]
Taking cubic roots yields
\[
\ell_{\mathrm{eff},s}(f)
<c_0^{s/3}.
\]
Finally, from $L_s(f)>A$ and
\[
\frac{L_s(f)}{M(f)}<c_0
\]
we obtain
\[
M(f)>\frac{L_s(f)}{c_0}>\frac{A}{c_0}.
\]
\end{proof}

In logarithmic coordinates,
\[
V_{\mathrm{eff},s}(f)=e^{-s y_s(f)},\qquad
\ell_{\mathrm{eff},s}(f)=e^{-s y_s(f)/3}.
\]
For $f$ in $W_{a,b}$, these quantities are respectively less
than $e^{-sb}$ and $e^{-sb/3}$.

\section{Effective-scale threshold}
\label{sec:effective-scale-threshold}

In this section we combine the $L^s$ size of a function with its
effective spatial scale. This leads to a one-parameter family of
concentration indicators and to a sharp lower threshold imposed by
wedge membership.

\subsection{The effective-scale indicator}

\begin{definition}
For the purposes of the present wedge analysis, we introduce a
nonnegative parameter $\alpha\ge 0$ and the associated auxiliary
effective-scale quantity
\begin{equation}
\label{eq:effective-indicator}
\mathcal I_{\alpha,s}(f)
:=
L_s(f)\ell_{\mathrm{eff},s}(f)^{-\alpha}\quad(f\ne0).
\end{equation}
We define $\mathcal I_{\alpha,s}(0)=0$ (a convention, not a claim of continuity at zero).
\end{definition}

The parameter $\alpha$ controls the sensitivity of this quantity to
small effective spatial scales.

The auxiliary functional $\mathcal I_{\alpha,s}$ does not measure
regularity in the usual differentiability sense. Rather, it combines
the $L^s$ size of a function with its effective spatial concentration.
In the Navier--Stokes application, the quantity
$\mathcal I_{\alpha,s}$ provides a compact description of the
size--concentration balance imposed by wedge membership. The same
wedge condition will be related to high-frequency activity in
Section~\ref{sec:dyadic-realization}.

For nonzero $f$, using
\[
\ell_{\mathrm{eff},s}(f)
=
\left(
\frac{L_s(f)}{M(f)}
\right)^{s/3},
\]
we obtain
\[
\mathcal I_{\alpha,s}(f)
=
L_s(f)
\left(
\frac{M(f)}{L_s(f)}
\right)^{\alpha s/3}.
\]
Consequently,
\begin{equation}
\label{eq:indicator-interpolation-form}
\boxed{
\mathcal I_{\alpha,s}(f)
=
L_s(f)^{\,1-\alpha s/3}
M(f)^{\,\alpha s/3}.
}
\end{equation}

For the natural range
\[
0\le \alpha\le \frac{3}{s},
\]
we set
\[
\theta:=\frac{\alpha s}{3}\in[0,1].
\]
Then
\[
\mathcal I_{\alpha,s}(f)
=
L_s(f)^{1-\theta}M(f)^\theta.
\]

Thus, in the range $0\le \alpha\le 3/s$,
the quantity $\mathcal I_{\alpha,s}$ is the weighted geometric mean
of $L_s(f)$ and $M(f)$. In particular,
\[
\mathcal I_{0,s}(f)=L_s(f),
\qquad
\mathcal I_{3/s,s}(f)=M(f).
\]
Hence:
\begin{itemize}
    \item for $\alpha=0$, only the $L^s$ size is measured;
    \item for $0<\alpha<3/s$, the $L^s$ size is measured with
    increasing sensitivity to concentration;
    \item for $\alpha=3/s$, the quantity reduces to the amplitude
    $M(f)$.
\end{itemize}

Equivalently, in the logarithmic coordinates introduced in
Section~\ref{sec:functional-framework},
\[
x_s(f)=\log L_s(f),
\qquad
y_s(f)=\log\frac{M(f)}{L_s(f)},
\]
one has
\[
\log \mathcal I_{\alpha,s}(f)
=
x_s(f)+\frac{\alpha s}{3}y_s(f).
\]

Thus the level sets of $\mathcal I_{\alpha,s}$ are straight lines in
the logarithmic norm plane.

\subsection{Sharp threshold theorem}

The first main consequence of the wedge condition is a quantitative
lower bound for the effective-scale indicator.

\begin{theorem}[Effective-scale threshold]
\label{thm:effective-scale-threshold}
Let $A>0$, $c_0>0$, $\alpha\ge 0$. Then
\begin{equation}
\label{eq:sharp-indicator-threshold}
f\in\mathcal W_{A,c_0}^{(s)}(\mathcal D)
\quad\Longrightarrow\quad
\mathcal I_{\alpha,s}(f)
>
A\,c_0^{-\alpha s/3}
=
\kappa_{\alpha,s}(A,c_0).
\end{equation}
For the corresponding closed wedge,
\[
f\in
\mathcal W_{A,c_0}^{(s),\mathrm{cl}}(\mathcal D)
\]
implies
\[
\mathcal I_{\alpha,s}(f)
\ge
A\,c_0^{-\alpha s/3}.
\]
\end{theorem}

\begin{proof}
For a function in the open wedge we have
\[
L_s(f)>A
\]
and
\[
\frac{L_s(f)}{M(f)}<c_0.
\]
Since $\alpha\ge0$,
\[
\left(
\frac{L_s(f)}{M(f)}
\right)^{-\alpha s/3}
\ge
c_0^{-\alpha s/3},
\]
with strict inequality when $\alpha>0$. Therefore
\[
\begin{aligned}
\mathcal I_{\alpha,s}(f)
&=
L_s(f)
\left(
\frac{L_s(f)}{M(f)}
\right)^{-\alpha s/3}
\\
&>
A\,c_0^{-\alpha s/3}.
\end{aligned}
\]
For $\alpha=0$, the conclusion reduces to
\[
\mathcal I_{0,s}(f)=L_s(f)>A.
\]

The proof for the closed wedge is identical, with the strict
inequalities replaced by non-strict ones.
\end{proof}

In logarithmic variables, Theorem~\ref{thm:effective-scale-threshold}
takes the form
\[
x_s(f)>a,
\qquad
y_s(f)>b
\]
and hence
\[
\log\mathcal I_{\alpha,s}(f)
>
a+\frac{\alpha s}{3}b.
\]

The threshold is therefore the value of the affine functional
\[
(x,y)\longmapsto x+\frac{\alpha s}{3}y
\]
at the corner $(a,b)$ of the logarithmic wedge.

\begin{remark}
The restriction $\alpha\ge0$ is essential for the above direction of
the estimate. For $\alpha<0$, the inequality
\[
\ell_{\mathrm{eff},s}(f)<c_0^{s/3}
\]
produces an upper, rather than a lower, bound for
$\ell_{\mathrm{eff},s}(f)^{-\alpha}$.
\end{remark}

\begin{remark}[Multiplicative depth as a threshold]
In terms of the wedge depth parameters introduced in Section~\ref{sec:functional-framework}, the lower bound in Theorem~\ref{thm:effective-scale-threshold} states exactly that
\[
 \mathcal I_{\alpha,s}(f) > \kappa_{\alpha,s}(A,c_0).
\]
Thus the multiplicative depth $\kappa_{\alpha,s}(A,c_0)$ is precisely the effective-scale threshold assigned to the wedge.
\end{remark}

We next show that the threshold is sharp whenever the boundary scale
$c_0^s$ can be realized inside the domain.

\begin{theorem}[Sharpness of the threshold]
\label{thm:sharpness-effective-threshold}
Assume that $\mathcal D\subset\mathbb R^3$ has positive Lebesgue
measure (possibly infinite). Let
$\rho_* =\min\{c_0,|\mathcal D|^{1/s}\}$. Then, for every
\[
\alpha\ge0,
\]
one has
\[
\inf_{f\in\mathcal W_{A,c_0}^{(s)}(\mathcal D)}
\mathcal I_{\alpha,s}(f)
=
A\,\rho_*^{-\alpha s/3}.
\]
\end{theorem}

\begin{remark}
Although the sharpness holds for all $\alpha\ge0$, the weighted-geometric-mean interpretation of $\mathcal I_{\alpha,s}$ requires the restriction $\alpha\le 3/s$.
\end{remark}

\begin{proof}
The lower bound follows from $L_s>A$,
$L_s/M<c_0$ and $L_s/M\le |\mathcal D|^{1/s}$ (the latter
is automatic if $|\mathcal D|=\infty$). It remains to construct
a sequence approaching the threshold.

Choose a sequence
\[
0<\rho_n<\rho_*,
\qquad
\rho_n\uparrow\rho_*,
\]
and set
\[
L_n:=A+\frac1n.
\]
Since Lebesgue measure is non-atomic and
\[
\rho_n^s<\rho_*^s\le|\mathcal D|,
\]
there exists a measurable set
\[
E_n\subset\mathcal D
\]
such that
\[
|E_n|=\rho_n^s.
\]

Define
\[
m_n:=\frac{L_n}{\rho_n}
\]
and
\[
f_n:=m_n\mathbf 1_{E_n}.
\]
Then
\[
M(f_n)=m_n
\]
and
\[
L_s(f_n)
=
m_n|E_n|^{1/s}
=
m_n\rho_n
=
L_n.
\]
Moreover,
\[
\frac{L_s(f_n)}{M(f_n)}
=
\rho_n<c_0.
\]
Thus
\[
f_n\in\mathcal W_{A,c_0}^{(s)}(\mathcal D).
\]

Finally,
\[
\mathcal I_{\alpha,s}(f_n)
=
L_n\rho_n^{-\alpha s/3}.
\]
Passing to the limit gives
\[
\lim_{n\to\infty}
\mathcal I_{\alpha,s}(f_n)
=
A\,\rho_*^{-\alpha s/3}.
\]
This proves the claimed equality.
\end{proof}

The sequence used in the proof satisfies
\[
L_s(f_n)\downarrow A,
\qquad
\frac{L_s(f_n)}{M(f_n)}\uparrow \rho_*.
\]
Thus it approaches both wedge boundaries when $\rho_*=c_0$,
and otherwise the size boundary and the maximal ratio permitted by
the domain.

\paragraph{Order structure of the wedge family.}
The threshold $\kappa_{\alpha,s}(A,c_0)=Ac_0^{-\alpha s/3}$
of Theorem~\ref{thm:effective-scale-threshold} provides a
one-dimensional scalar indicator of the two-parameter wedge family,
distinct from the function indicator $\mathcal I_{\alpha,s}(f)$
(whose exceedance of $\kappa_{\alpha,s}$ does not in general imply
wedge membership). Writing
$\mathcal W_i=\mathcal W_{A_i,c_{0,i}}^{(s)}(\mathcal D)$, the natural
parameter partial order $A_1\le A_2$, $c_{0,1}\ge c_{0,2}$ implies
$\mathcal W_2\subseteq\mathcal W_1$, yet not all wedge pairs are
comparable by inclusion. For fixed $s$ and $\alpha>0$, defining
$\mathcal W_1\preceq_{\alpha,s}\mathcal W_2$ by
$\kappa_{\alpha,s}(A_1,c_{0,1})\le\kappa_{\alpha,s}(A_2,c_{0,2})$
yields a total preorder on the parameterized family---not a partial or
linear order, as distinct wedges can share the same threshold---which
also compares inclusion-incomparable wedges. Its equivalence classes
$\mathcal W_1\sim_{\alpha,s}\mathcal W_2$
($\kappa_{\alpha,s}(A_1,c_{0,1})=\kappa_{\alpha,s}(A_2,c_{0,2})$)
collect wedges of equal multiplicative depth along the logarithmic
level lines $a+\theta b=\mathrm{const}$ ($\theta=\alpha s/3$,
$a=\log A$, $b=\log(1/c_0)$), and the quotient is linearly ordered.

By Theorem~\ref{thm:sharpness-effective-threshold}, whenever
$c_0^s\le|\mathcal D|$ this scalarization is not arbitrary:
$\kappa_{\alpha,s}(A,c_0)=
\inf_{f\in\mathcal W_{A,c_0}^{(s)}(\mathcal D)}\mathcal I_{\alpha,s}(f)$,
so $\preceq_{\alpha,s}$ orders wedges by their optimal lower
concentration thresholds. On a general domain, the exact subset
threshold is $\kappa_{\alpha,s}^{\mathcal D}(A,c_0):=A\rho_*^{-\alpha s/3}$
with $\rho_*=\min\{c_0,|\mathcal D|^{1/s}\}$; when
$c_0^s>|\mathcal D|$ the concentration condition is automatic,
distinguishing the formal parameter preorder from the order on actual
subsets of $L^s(\mathcal D)\cap L^\infty(\mathcal D)$. Finally, the
full family $\{\kappa_{\alpha,s}\}_{\alpha\ge0}$ recovers the formal
parameter partial order:
$\kappa_{\alpha,s}(A_1,c_{0,1})\le\kappa_{\alpha,s}(A_2,c_{0,2})$ for
all $\alpha\ge0$ is equivalent to $A_1\le A_2$ and
$c_{0,1}\ge c_{0,2}$ (via $\alpha=0$ and $\alpha\to\infty$ after taking
logarithms), which requires all $\alpha\ge0$ rather than only the
interpolation range $0\le\alpha\le 3/s$.

\begin{corollary}
\label{cor:minimum-closed-wedge}
Under the assumptions of
Theorem~\ref{thm:sharpness-effective-threshold}, and additionally
$c_0^s\le|\mathcal D|$, the closed wedge
contains a function satisfying
\[
\mathcal I_{\alpha,s}(f)
=
A\,c_0^{-\alpha s/3}.
\]
In particular,
\[
\min_{f\in
\mathcal W_{A,c_0}^{(s),\mathrm{cl}}(\mathcal D)}
\mathcal I_{\alpha,s}(f)
=
A\,c_0^{-\alpha s/3}.
\]
\end{corollary}

\begin{proof}
Choose a measurable set $E\subset\mathcal D$ such that
\[
|E|=c_0^s
\]
and define
\[
f:=\frac{A}{c_0}\mathbf 1_E.
\]
Then
\[
L_s(f)=A,
\qquad
M(f)=\frac{A}{c_0},
\qquad
\frac{L_s(f)}{M(f)}=c_0.
\]
Therefore
\[
f\in
\mathcal W_{A,c_0}^{(s),\mathrm{cl}}(\mathcal D)
\]
and
\[
\mathcal I_{\alpha,s}(f)
=
A\,c_0^{-\alpha s/3}.
\]
\end{proof}

\begin{remark}
In a cylinder or in $\mathbb R^3$, with $c_0^s\le|\mathcal D|$,
choose rotational annular cylinders compactly contained away from the
axis and physical boundary, of volumes increasing to $c_0^s$ from below.
Such cylinders are obtained by varying the radial and axial intervals.
Smooth rotational profiles $0\le g_n\le1$ of supremum $1$, supported
inside these sets, can be chosen by interior exhaustion so that
$\|g_n\|_s\to c_0$ and $\|g_n\|_s<c_0$. Then
$f_n=(A+1/n)g_n/\|g_n\|_s$ lies in the wedge and approaches the
threshold. The vector field $f_ne_\varphi$ is smooth, divergence free
and compatible with the kinematic axis and cylinder boundary conditions.
This proves sharpness within this smooth spatial class, not necessarily
among trajectories with prescribed PDE data or fixed energy.

If $0<|\mathcal D|<c_0^s$, the ratio test is automatic for nonzero
fields. The exact infimum $A|\mathcal D|^{-\alpha/3}$ from
Theorem~\ref{thm:sharpness-effective-threshold} then describes a size
threshold rather than a concentration test.
\end{remark}

\subsection{Characterization of the critical exponent
\texorpdfstring{$\alpha_c=3/s$}{alpha c = 3/s}}

The algebraic representation
\[
\mathcal I_{\alpha,s}(f)
=
L_s(f)^{\,1-\alpha s/3}
M(f)^{\,\alpha s/3}
\]
distinguishes a unique exponent.

\begin{theorem}[Characterization of the critical scale exponent]
\label{thm:boundary-exponent}
Assume $|\mathcal D|>0$. Let
\[
\alpha_c:=\frac3s.
\]
Then
\begin{equation}
\label{eq:critical-indicator-amplitude}
\mathcal I_{\alpha_c,s}(f)=M(f)
\end{equation}
for every nonzero
\[
f\in L^s(\mathcal D)\cap L^\infty(\mathcal D).
\]

Moreover, $\alpha_c=3/s$ is the unique exponent for which the
identity
\[
\mathcal I_{\alpha,s}(f)=M(f)
\]
holds for every admissible function $f$.
\end{theorem}

\begin{proof}
For $\alpha=3/s$,
\[
1-\frac{\alpha s}{3}=0
\]
and
\[
\frac{\alpha s}{3}=1.
\]
Therefore
\[
\mathcal I_{3/s,s}(f)
=
L_s(f)^0M(f)
=
M(f).
\]

Conversely, suppose that
\[
\mathcal I_{\alpha,s}(f)=M(f)
\]
for every admissible function $f$. Then
\[
1
=
\frac{\mathcal I_{\alpha,s}(f)}{M(f)}
=
\left(
\frac{L_s(f)}{M(f)}
\right)^{1-\alpha s/3}.
\]
Since $|\mathcal D|>0$, there is a measurable subset
$E\subset\mathcal D$ with $0<|E|<1$.
Choosing $f=\mathbf1_E$ gives $L_s(f)/M(f)=|E|^{1/s}\ne1$. Hence
\[
1-\frac{\alpha s}{3}=0.
\]
Therefore
\[
\alpha=\frac3s.
\]
\end{proof}

At $\alpha_c=3/s$ the threshold of
Theorem~\ref{thm:effective-scale-threshold} reduces to $M(f)>A/c_0$.
This is the endpoint of the interpolation range $0\le\alpha\le3/s$.
For $\alpha>3/s$, the formula remains algebraically meaningful,
but it no longer represents a weighted geometric interpolation
between $L_s(f)$ and $M(f)$.

\section{Dyadic realization of wedge concentration}
\label{sec:dyadic-realization}

In this section we show that membership in the critical wedge forces
a nontrivial contribution from frequencies above a scale determined
by the concentration parameter $c_0$.

The analysis is carried out in $\mathbb R^3$ using a homogeneous
Littlewood--Paley decomposition. The bounded-domain case requires an
extension operator or a domain-adapted spectral decomposition and
will be discussed separately in Section~\ref{sec:application}.

Throughout this section, let
\[
1<s<\infty
\]
and let
\[
f\in L^s(\mathbb R^3)\cap L^\infty(\mathbb R^3),
\qquad f\not\equiv0.
\]

\subsection{Littlewood--Paley decomposition}

We recall the standard construction of the homogeneous Littlewood--Paley
decomposition in $\mathbb R^3$; for a comprehensive treatment, see
e.g., \cite{BCD}. Throughout this section, $\widehat f = \mathcal F f$ denotes the Fourier
transform of $f$, and $\mathcal F^{-1}$ denotes the inverse Fourier
transform. Let $\mathcal B$ and $\mathcal C$ be the
ball and the annulus defined respectively by
\[
\mathcal B
:=
\left\{
\xi\in\mathbb R^3:|\xi|\le \frac43
\right\},
\qquad
\mathcal C
:=
\left\{
\xi\in\mathbb R^3:
\frac34\le|\xi|\le\frac83
\right\}.
\]
We choose two smooth radial cutoff functions $\chi,\varphi\in C_c^\infty(\mathbb R^3)$
taking values in $[0,1]$ such that
\[
\operatorname{supp}\chi\subset\mathcal B,
\qquad
\operatorname{supp}\varphi\subset\mathcal C,
\]
and satisfying the inhomogeneous partition of unity
\[
\chi(\xi)+\sum_{j=0}^\infty\varphi(2^{-j}\xi)=1
\]
for all $\xi\in\mathbb R^3$. It immediately follows that the homogeneous partition of unity
\[
\sum_{j\in\mathbb Z}\varphi(2^{-j}\xi)=1
\]
holds for all $\xi\in\mathbb R^3\setminus\{0\}$.

For every $j\in\mathbb Z$, we define the homogeneous dyadic block
by
\[
\dot\Delta_j f
:=
\mathcal F^{-1}
\left[
\varphi(2^{-j}\xi)\widehat f(\xi)
\right].
\]

The homogeneous low-frequency cutoff is defined by
\[
\dot S_J f
:=
\mathcal F^{-1}
\left[
\chi(2^{-J}\xi)\widehat f(\xi)
\right].
\]
The partition of unity implies
$\varphi(\xi)=\chi(\xi/2)-\chi(\xi)$. In particular, for $\xi\ne0$,
\[
\chi(\xi)
=
\sum_{j<0}\varphi(2^{-j}\xi),
\]
and hence, after rescaling,
\[
\chi(2^{-J}\xi)
=
\sum_{j<J}\varphi(2^{-j}\xi),\qquad \xi\ne0.
\]
The identities of infinite multiplier sums are not asserted at $\xi=0$.
For the fields under consideration, telescoping finite sums and taking
the $L^s$ limit (as explained below) give
\[
\dot S_Jf
=
\sum_{j<J}\dot\Delta_jf.
\]

The corresponding high-frequency remainder is
\[
\dot R_J f
:=
f-\dot S_Jf
=
\sum_{j\ge J}\dot\Delta_jf.
\]
Thus, the decomposition $f = \dot S_J f + \dot R_J f$ splits the function into a part
$\dot S_J f$ containing frequencies of magnitude at most comparable to $2^J$, and a part
$\dot R_J f$ containing frequencies above that geometric level.

\begin{remark}
Since $1<s<\infty$ and $f\in L^s(\mathbb R^3)$, the homogeneous
Littlewood--Paley reconstruction converges to $f$ in
$L^s(\mathbb R^3)$ in the sense that
\[
\sum_{-N\le j<M}\dot\Delta_jf\longrightarrow f
\quad\text{in }L^s(\mathbb R^3)
\]
as $N,M\to\infty$.
Moreover,
\[
\dot S_Jf\longrightarrow0
\quad\text{in }L^s(\mathbb R^3)
\]
as $J\to-\infty$.
Thus no polynomial ambiguity occurs for the functions considered
here.
\end{remark}

\subsection{Low-frequency estimate}

The essential estimate is the Bernstein bound for the low-frequency
part.

\begin{lemma}[Low-frequency Bernstein estimate]
\label{lem:low-frequency-bernstein}
There exists a constant $C_s>0$, depending only on $s$ and on the
chosen Littlewood--Paley decomposition, such that for every
$J\in\mathbb Z$,
\[
\|\dot S_J f\|_{L^\infty(\mathbb R^3)}
\le
C_s\,2^{3J/s}\|f\|_{L^s(\mathbb R^3)}.
\]
\end{lemma}

\begin{proof}
The Fourier transform of $\dot S_Jf$ is supported in a ball of radius
comparable to $2^J$. By Bernstein's inequality,
\[
\|\dot S_J f\|_{L^\infty}
\le
C_{B,s}\,2^{3J/s}\|\dot S_Jf\|_{L^s}.
\]
Moreover, since $\dot S_J$ is uniformly bounded on $L^s$,
\[
\|\dot S_J f\|_{L^s}
\le
C_{S,s}\|f\|_{L^s}.
\]
Hence
\[
\|\dot S_J f\|_{L^\infty}
\le
C_s\,2^{3J/s}\|f\|_{L^s},
\qquad
C_s\ge C_{B,s}C_{S,s}.
\]
We fix $C_s$ once and for all large enough also for the individual
block estimate $\|\dot\Delta_j f\|_\infty\le C_s2^{3j/s}\|\dot\Delta_j f\|_s$,
uniformly in $j$, by the same Bernstein inequality.
\end{proof}

\subsection{Choice of the dyadic threshold}
\label{subsec:dyadic-threshold}

Let $c_0>0$. We choose the largest integer $J_*(c_0)$ satisfying
\[
C_s\,2^{3J_*(c_0)/s}c_0
\le
\frac12.
\]

Equivalently,
\begin{equation}
\label{eq:dyadic-threshold}
J_*(c_0)
:=
\max
\left\{
J\in\mathbb Z:
C_s\,2^{3J/s}c_0\le\frac12
\right\}.
\end{equation}

By maximality,
\[
C_s\,2^{3J_*/s}c_0\le\frac12
<
C_s\,2^{3(J_*+1)/s}c_0.
\]

Consequently,
\[
\frac12(2C_s)^{-s/3}c_0^{-s/3}
<
2^{J_*(c_0)}
\le
(2C_s)^{-s/3}c_0^{-s/3}.
\]
Equivalently,
\begin{equation}
\label{eq:dyadic-threshold-scale}
(2C_s)^{s/3}c_0^{s/3}
\le
2^{-J_*(c_0)}
<
2(2C_s)^{s/3}c_0^{s/3}.
\end{equation}
Thus $2^{-J_*}$ is comparable to the upper bound $c_0^{s/3}$
for the effective scale in
Proposition~\ref{prop:elementary-wedge-consequences}.

\subsection{High-frequency realization theorem}
\label{sec:high-frequency-realization}

We now show that the large amplitude required by wedge membership
cannot be produced entirely by frequencies below $2^{J_*}$.

\begin{theorem}[High-frequency realization of wedge membership]
\label{thm:high-frequency-realization}
Let $A>0$, $c_0>0$, and let
\[
f\in\mathcal W_{A,c_0}^{(s)}(\mathbb R^3).
\]
Then
\begin{equation}
\label{eq:high-frequency-remainder-lower}
\|\dot R_{J_*}f\|_{L^\infty}
>
\frac12 M(f)
>
\frac{A}{2c_0}.
\end{equation}
\end{theorem}

\begin{proof}
Since
\[
f\in\mathcal W_{A,c_0}^{(s)}(\mathbb R^3),
\]
we have
\[
L_s(f)>A
\]
and
\[
\frac{L_s(f)}{M(f)}<c_0.
\]
In particular,
\[
L_s(f)<c_0M(f).
\]

By Lemma~\ref{lem:low-frequency-bernstein} and the definition of
$J_*$,
\[
\begin{aligned}
\|\dot S_{J_*}f\|_{L^\infty}
&\le
C_s\,2^{3J_*/s}L_s(f)
\\
&<
C_s\,2^{3J_*/s}c_0M(f)
\\
&\le
\frac12M(f).
\end{aligned}
\]

Since
\[
f=\dot S_{J_*}f+\dot R_{J_*}f,
\]
the triangle inequality gives
\[
M(f)
\le
\|\dot S_{J_*}f\|_{L^\infty}
+
\|\dot R_{J_*}f\|_{L^\infty}.
\]
Therefore
\[
\|\dot R_{J_*}f\|_{L^\infty}
\ge
M(f)-\|\dot S_{J_*}f\|_{L^\infty}
>
\frac12M(f).
\]

Finally, wedge membership implies
\[
M(f)>\frac{A}{c_0},
\]
and hence
\[
\|\dot R_{J_*}f\|_{L^\infty}
>
\frac{A}{2c_0}.
\]
\end{proof}

\begin{remark}
The theorem gives a necessary consequence of wedge membership:
\[
f\in\mathcal W_{A,c_0}^{(s)}
\quad\Longrightarrow\quad
\|\dot R_{J_*}f\|_\infty
>
\frac{A}{2c_0}.
\]
The converse need not hold. A large high-frequency component does not
by itself imply both wedge conditions.
\end{remark}

\begin{remark}
The conclusion does not assert that all of the function is
concentrated near a single dyadic shell. It only shows that the
aggregate contribution of frequencies above $J_*$ must be large in
$L^\infty$.
\end{remark}

\subsection{Besov-tail formulation}

The high-frequency remainder can be controlled from above by the
corresponding dyadic tail.

If the dyadic sum on the right-hand side is infinite, the desired
lower bound is immediate. Otherwise, the series converges absolutely
in $L^\infty$. Consequently, its limit coincides with $\dot R_Jf$ in the sense of distributions, and the triangle inequality gives
\[
\|\dot R_Jf\|_{L^\infty}
\le
\sum_{j\ge J}\|\dot\Delta_jf\|_{L^\infty}.
\]
Applying Bernstein's inequality to each dyadic block, we obtain
\[
\|\dot R_Jf\|_{L^\infty}
\le
C_s
\sum_{j\ge J}
2^{3j/s}\|\dot\Delta_jf\|_{L^s}.
\]

This yields the following consequence.

\begin{corollary}[$L^s$-based Besov-tail lower bound]
\label{cor:Ls-besov-tail}
Under the assumptions of
Theorem~\ref{thm:high-frequency-realization},
\begin{equation}
\label{eq:besov-tail-lower}
\sum_{j\ge J_*}
2^{3j/s}
\|\dot\Delta_jf\|_{L^s(\mathbb R^3)}
>
\frac{A}{2C_sc_0}.
\end{equation}

Equivalently, the high-frequency part of the homogeneous
$\dot B^{3/s}_{s,1}$ quantity satisfies
\[
\|f\|_{\dot B^{3/s}_{s,1}(j\ge J_*)}
:=
\sum_{j\ge J_*}
2^{3j/s}\|\dot\Delta_jf\|_{L^s}
>
\frac{A}{2C_sc_0}.
\]
\end{corollary}

\begin{proof}
Combining
Theorem~\ref{thm:high-frequency-realization} with the Bernstein
estimate gives
\[
\frac{A}{2c_0}
<
\|\dot R_{J_*}f\|_{L^\infty}
\le
C_s
\sum_{j\ge J_*}
2^{3j/s}\|\dot\Delta_jf\|_{L^s}.
\]
\end{proof}

If $f$ additionally belongs to $L^2(\mathbb R^3)$, we obtain the
standard $L^2$-based Besov-tail formulation.

\begin{corollary}[$L^2$-based Besov-tail lower bound]
\label{cor:L2-besov-tail}
Assume, in addition, that
\[
f\in L^2(\mathbb R^3).
\]
Then
\[
\sum_{j\ge J_*}
2^{3j/2}
\|\dot\Delta_jf\|_{L^2(\mathbb R^3)}
>
\frac{A}{2C_2c_0}.
\]

Equivalently,
\[
\|f\|_{\dot B^{3/2}_{2,1}(j\ge J_*)}
>
\frac{A}{2C_2c_0}.
\]
\end{corollary}

\begin{proof}
For every dyadic block,
\[
\|\dot\Delta_jf\|_{L^\infty}
\le
C_2\,2^{3j/2}\|\dot\Delta_jf\|_{L^2}.
\]
Therefore
\[
\|\dot R_{J_*}f\|_{L^\infty}
\le
C_2
\sum_{j\ge J_*}
2^{3j/2}\|\dot\Delta_jf\|_{L^2}.
\]
The conclusion follows from
Theorem~\ref{thm:high-frequency-realization}.
\end{proof}

The above results yield the following consequences of wedge
membership:
\[
f\in\mathcal W_{A,c_0}^{(s)}(\mathbb R^3)
\Longrightarrow
\begin{cases}
\ell_{\mathrm{eff},s}(f)<c_0^{s/3},\\[2mm]
\|\dot R_{J_*(c_0)}f\|_{L^\infty}
>\dfrac{A}{2c_0},\\[2mm]
\|f\|_{\dot B^{3/s}_{s,1}(j\ge J_*)}
>
\frac{A}{2C_sc_0}.
\end{cases}
\]

Thus entry into the critical wedge forces a quantitatively nontrivial
high-frequency tail above a frequency threshold bounded from above and
below by explicit positive multiples of
\[
c_0^{-s/3}.
\]

\subsection{Comparison with intermittency and dissipation scales}
\label{subsec:dyadic-CS-comparison}

The frequency realization above is related to two complementary
observations of Cheskidov and Shvydkoy
\cite{CSIntermittency2014,CSVolumetric2023,CSRange2014}.
First, their active-volume description associates concentration with
the degree of saturation of Bernstein inequalities for velocity
blocks. The endpoint version \eqref{eq:volume-CS-endpoint} has the
same interpretation. Indeed, if $g=\dot\Delta_j f$ is nonzero,
Bernstein's inequality on $\mathbb R^3$ gives
\[
 \|g\|_\infty\le C_s2^{3j/s}\|g\|_s,\qquad
 V_{\mathrm{eff},s}(g)\ge C_s^{-s}2^{-3j},
 \qquad
 \ell_{\mathrm{eff},s}(g)\ge C_s^{-s/3}2^{-j}.
\]
Thus a single band-limited block cannot have an endpoint effective
volume arbitrarily small at a fixed frequency. This is a direct
Bernstein estimate, not a new interpolation inequality. Our
Theorem~\ref{thm:high-frequency-realization} concerns a different
object, the entire field $f$ in the wedge, for which the
aggregate tail above $J_*(c_0)$ must contribute more than half of
$M(f)$. It does not assert saturation of Bernstein's inequality
in any individual block.

Second, in their unified regularity approach \cite{CSRange2014},
the dissipation wavenumber is specified by the amplitudes of the
high modes relative to viscosity. In Eq.~(5) of the preprint
version of \cite{CSRange2014}, let $v_j$ denote the inhomogeneous blocks
of the full velocity and let $\lambda_j=2^j$. Renaming their
absolute constant $c_0$ as $c_{\mathrm{CS}}$ to avoid conflict
with the wedge parameter, it is
\[
 \Lambda_\nu(t)=
 \min\{\lambda_q:q\ge0,\ 
   \lambda_p^{-1}\|v_p(t)\|_\infty<c_{\mathrm{CS}}\nu
   \ \text{for every }p>q\},
\]
with $\Lambda_\nu(t)=\infty$ if the set is empty.
Writing $\lambda_{Q(t)}=\Lambda_\nu(t)$ in the finite case,
the regularity condition in their Theorem~3.1 controls the time
integral of the low-frequency quantity (in their notation)
\[
 \sup_{j\le Q(t)} \lambda_j\|v_j(t)\|_\infty.
\]
The separation is part of an analysis of the nonlinear evolution
equations and gives a continuation criterion under their
hypotheses.

The threshold $J_*(c_0)$ in \eqref{eq:dyadic-threshold}, by contrast,
is set by the scalar norm ratio threshold and a Bernstein constant;
it is fixed once $s,c_0$ and the decomposition are fixed. It
does not involve viscosity or compare individual modal amplitudes
with viscous damping. For a fixed spatial profile, changing its
amplitude leaves the ratio $L_s/M$ unchanged but changes the
modal amplitudes relative to a fixed viscosity. This also shows
why viscosity-dependent and ratio-dependent thresholds should not
be identified on the basis of the norm geometry. In particular
the present implication is a \emph{lower} bound on an aggregate
high-frequency remainder and its $\dot B^{3/s}_{s,1}$ tail,
not an upper bound on the low-frequency time integral appearing
in \cite{CSRange2014}. It applies to the observed scalar angular
velocity, or a localized angular profile, rather than automatically
to the full velocity field in that criterion. No ordering between
the two wavenumbers or new continuation theorem follows from this
comparison. Relating them through dynamical estimates is a
separate problem.

\section{Occupation time of the critical wedge}
\label{sec:occupation-time}

In this section we quantify how long a trajectory remains inside the
critical wedge. The resulting occupation-time estimates follow from
the pointwise consequences of wedge membership established in
Sections~\ref{sec:effective-scale}--\ref{sec:dyadic-realization}.

Let $\mathcal D\subset\mathbb R^3$ be a measurable domain, let
$1\le s<\infty$, and let
\[
f:(0,T)\longrightarrow L^s(\mathcal D)\cap L^\infty(\mathcal D)
\]
be a trajectory such that the scalar functions
\[
t\longmapsto L_s(f(t)),
\qquad
t\longmapsto M(f(t))
\]
are measurable. Zero fields are allowed, with $\mathcal I_{\alpha,s}(0)=0$.

For brevity, we denote the resulting time-dependent norm maps by
\[
\mathcal L_s(t):=L_s(f(t))
=
\|f(t)\|_{L^s(\mathcal D)},
\]
and
\[
\mathcal M(t):=M(f(t))
=
\|f(t)\|_{L^\infty(\mathcal D)}.
\]

\subsection{Occupation time and occupation measure}

Recall that the set of wedge times is
\[
\mathcal T_{A,c_0}^{(s)}(f;T)
:=
\left\{
t\in(0,T):
\mathcal L_s(t)>A,\quad
\mathcal L_s(t)<c_0\mathcal M(t)
\right\}.
\]

\begin{definition}[Occupation time]
\label{def:wedge-occupation-time}
The occupation time of the critical wedge
$\mathcal W_{A,c_0}^{(s)}(\mathcal D)$ along the trajectory $f$ is
defined by
\begin{equation}
\label{eq:occupation-time}
\tau_{A,c_0}^{(s)}(f;T)
:=
\left|
\mathcal T_{A,c_0}^{(s)}(f;T)
\right|,
\end{equation}
where $|\cdot|$ denotes one-dimensional Lebesgue measure.
\end{definition}

Equivalently,
\[
\tau_{A,c_0}^{(s)}(f;T)
=
\int_0^T
\mathbf 1_{\mathcal W_{A,c_0}^{(s)}(\mathcal D)}
\bigl(f(t)\bigr)\,dt.
\]

\begin{definition}[Occupation measure]
More formally, the time spent in the wedge can be viewed as the measure of a region in the logarithmic norm plane. On $Z=\{t\in(0,T):\mathcal L_s(t)>0\}$ let
\[
 \mathcal N_s(f(t)) := (x_s(t), y_s(t)) = \left(\log \mathcal L_s(t), \log \frac{\mathcal M(t)}{\mathcal L_s(t)}\right)
\]
be the logarithmic trajectory in $\mathbb R^2$. The occupation measure $\mu_T$ is the push-forward of Lebesgue measure restricted to $Z$ by $\mathcal N_s\circ f$ (its total mass is $|Z|$, not necessarily $T$):
\[
 \mu_T(E) := \left|\left\{ t \in Z : \mathcal N_s(f(t)) \in E \right\}\right|
\]
for any Borel set $E \subset \mathbb R^2$. With this notation,
\[
 \tau_{A,c_0}^{(s)}(f;T) = \mu_T\bigl((a,\infty)\times(b,\infty)\bigr),
\]
where $a=\log A$ and $b=\log(1/c_0)$, since the wedge conditions $\mathcal L_s>A$ and $\mathcal M/\mathcal L_s>1/c_0$ translate to $x_s>a$ and $y_s>b$.
\end{definition}

Thus
\[
0\le
\tau_{A,c_0}^{(s)}(f;T)
\le T.
\]

The normalized occupation ratio is defined by
\[
\varrho_{A,c_0}^{(s)}(f;T)
:=
\frac{1}{T}
\tau_{A,c_0}^{(s)}(f;T),
\qquad T>0.
\]

Hence
\[
0\le
\varrho_{A,c_0}^{(s)}(f;T)
\le1.
\]

The number $\varrho_{A,c_0}^{(s)}(f;T)$ represents the fraction of
the observation interval during which the trajectory belongs to the
critical wedge.

\begin{remark}
The occupation time does not measure the number of entries into the
wedge. A trajectory may enter and leave the wedge many times while
having the same occupation time as a trajectory that remains in the
wedge during one connected time interval.
\end{remark}

\subsection{Monotonicity with respect to the wedge parameters}\label{subsec:occupation-monotonicity}

The monotonicity of the wedge family immediately yields monotonicity
of the corresponding occupation times.

\begin{proposition}[Monotonicity of occupation time]
\label{prop:occupation-monotonicity}
Let
\[
A_2\ge A_1>0,
\qquad
0<c_{0,2}\le c_{0,1}.
\]
Then
\[
\mathcal T_{A_2,c_{0,2}}^{(s)}(f;T)
\subseteq
\mathcal T_{A_1,c_{0,1}}^{(s)}(f;T),
\]
and consequently
\[
\tau_{A_2,c_{0,2}}^{(s)}(f;T)
\le
\tau_{A_1,c_{0,1}}^{(s)}(f;T).
\]
The same inequality holds for the normalized occupation ratios.
\end{proposition}

\begin{proof}
If
\[
t\in
\mathcal T_{A_2,c_{0,2}}^{(s)}(f;T),
\]
then
\[
\mathcal L_s(t)>A_2\ge A_1
\]
and
\[
\frac{\mathcal L_s(t)}{\mathcal M(t)}
<
c_{0,2}
\le c_{0,1}.
\]
Therefore
\[
t\in
\mathcal T_{A_1,c_{0,1}}^{(s)}(f;T).
\]
Taking Lebesgue measures gives the desired inequality.
\end{proof}

In the logarithmic parameters $a=\log A$, $b=\log(1/c_0)$,
write
\[
 \tau_{\log}^{(s)}(f;T;a,b)=\tau_{e^a,e^{-b}}^{(s)}(f;T).
\]
It is nonincreasing in each variable.

\subsection{Amplitude-based occupation estimate}

We first use the elementary amplitude consequence of wedge
membership.

For every
\[
t\in\mathcal T_{A,c_0}^{(s)}(f;T),
\]
one has
\[
\mathcal M(t)>\frac{A}{c_0}.
\]
Therefore
\[
\mathcal T_{A,c_0}^{(s)}(f;T)
\subseteq
\left\{
t\in(0,T):
\mathcal M(t)>\frac{A}{c_0}
\right\}.
\]

Applying the Chebyshev inequality to the scalar function $\mathcal M(t)$
gives the following occupation-time estimate.

\begin{theorem}[Amplitude-based occupation estimate]
\label{thm:amplitude-occupation}
Let $q\in(0,\infty)$ and suppose that
\[
\mathcal M\in L^q(0,T).
\]
Then
\[
\tau_{A,c_0}^{(s)}(f;T)
\le
\left(\frac{c_0}{A}\right)^q
\int_0^T \mathcal M(t)^q\,dt.
\]
Using the standard notation for the $L^q$ quasi-norm when
$0<q<1$, this may be written as
\begin{equation}
\label{eq:amplitude-occupation-bound}
\tau_{A,c_0}^{(s)}(f;T)
\le
\left(\frac{c_0}{A}\right)^q
\|\mathcal M\|_{L^q(0,T)}^q.
\end{equation}
\end{theorem}

\begin{proof}
For almost every $t\in(0,T)$,
\[
\mathbf 1_{\mathcal T_{A,c_0}^{(s)}(f;T)}(t)
\le
\mathbf 1_{\{\mathcal M>A/c_0\}}(t).
\]
On the set $\{\mathcal M>A/c_0\}$ one has
\[
1
<
\left(\frac{c_0\mathcal M(t)}{A}\right)^q.
\]
Consequently,
\[
\mathbf 1_{\mathcal T_{A,c_0}^{(s)}(f;T)}(t)
\le
\left(\frac{c_0\mathcal M(t)}{A}\right)^q.
\]
Integrating over $(0,T)$ yields
\[
\begin{aligned}
\tau_{A,c_0}^{(s)}(f;T)
&=
\int_0^T
\mathbf 1_{\mathcal T_{A,c_0}^{(s)}(f;T)}(t)\,dt
\\
&\le
\left(\frac{c_0}{A}\right)^q
\int_0^T \mathcal M(t)^q\,dt.
\end{aligned}
\]
\end{proof}

\begin{remark}
The estimate becomes stronger as $A$ increases or $c_0$ decreases,
which is consistent with the monotonicity of the wedge family.
\end{remark}

At the level of the normalized occupation ratio,
Theorem~\ref{thm:amplitude-occupation} gives
\[
\varrho_{A,c_0}^{(s)}(f;T)
\le
\frac1T
\left(\frac{c_0}{A}\right)^q
\|\mathcal M\|_{L^q(0,T)}^q.
\]

For $q=\infty$, one obtains a threshold alternative rather than a
Chebyshev estimate. Namely, if
\[
\|\mathcal M\|_{L^\infty(0,T)}
\le
\frac{A}{c_0},
\]
then
\[
\tau_{A,c_0}^{(s)}(f;T)=0.
\]

The same argument applied to the effective-scale indicator yields a
one-parameter family of Chebyshev-type estimates.

For $\alpha\ge0$, set
\[
\mathcal I_{\alpha,s}(t)
:=
\mathcal I_{\alpha,s}(f(t)).
\]

Wedge membership implies
\[
\mathcal I_{\alpha,s}(t)
>
A\,c_0^{-\alpha s/3}.
\]

\begin{proposition}[Effective-scale occupation estimate]
\label{prop:effective-scale-occupation}
Let $\alpha\ge0$ and $q\in(0,\infty)$. Suppose that
\[
\mathcal I_{\alpha,s}(f(\cdot))
\in L^q(0,T).
\]
Then
\[
\tau_{A,c_0}^{(s)}(f;T)
\le
A^{-q}c_0^{\alpha sq/3}
\int_0^T
\mathcal I_{\alpha,s}(f(t))^q\,dt.
\]
Using the standard notation for the $L^q$ quasi-norm when
$0<q<1$, this may be written as
\begin{equation}
\label{eq:indicator-occupation-bound}
\tau_{A,c_0}^{(s)}(f;T)
\le
A^{-q}c_0^{\alpha sq/3}
\left\|
\mathcal I_{\alpha,s}(f(\cdot))
\right\|_{L^q(0,T)}^q.
\end{equation}
\end{proposition}

\begin{proof}
For every wedge time,
\[
\mathcal I_{\alpha,s}(f(t))
>
A\,c_0^{-\alpha s/3}.
\]
Hence
\[
\mathbf 1_{\mathcal T_{A,c_0}^{(s)}(f;T)}(t)
\le
\left(
\frac{
c_0^{\alpha s/3}
\mathcal I_{\alpha,s}(f(t))
}{A}
\right)^q.
\]
Integration over $(0,T)$ proves the claim.
\end{proof}

For $0\le\alpha\le3/s$ the parameter $\alpha$ interpolates between an occupation-time
bound based only on the $L^s$ size and one based only on the
$L^\infty$ amplitude.

For $\alpha=0$, Proposition~\ref{prop:effective-scale-occupation}
reduces to
\[
\tau_{A,c_0}^{(s)}(f;T)
\le
A^{-q}
\|\mathcal L_s\|_{L^q(0,T)}^q.
\]

At the critical exponent
\[
\alpha=\frac3s,
\]
one has
\[
\mathcal I_{3/s,s}(f(t))=\mathcal M(t),
\]
and the estimate becomes exactly
\[
\tau_{A,c_0}^{(s)}(f;T)
\le
\left(\frac{c_0}{A}\right)^q
\|\mathcal M\|_{L^q(0,T)}^q.
\]

Thus the amplitude-based occupation estimate is the critical member
of the effective-scale family.

\subsection{A lower moment bound from a single occupied wedge}

The occupation estimate of Proposition~\ref{prop:effective-scale-occupation} can equivalently be read
as a lower bound for the time moment of the effective-scale indicator.
Although this does not constitute an independent converse theorem, the
reformulation is useful because it quantifies the moment forced by a
positive occupation time.

\begin{corollary}[Lower moment bound from wedge occupation]
\label{cor:single-wedge-lower-moment}
Let $\alpha\geq 0$ and $q\in(0,\infty)$. Then
\begin{equation}
\label{eq:single-wedge-lower-moment}
 \|\mathcal I_{\alpha,s}(f(\cdot))\|_{L^q(0,T)}
 \geq
 A c_0^{-\alpha s/3}
 \left(
   \tau_{A,c_0}^{(s)}(f;T)
 \right)^{1/q}.
\end{equation}
Equivalently, in the logarithmic variables
\[
 a=\log A,
 \qquad
 b=\log\frac{1}{c_0},
 \qquad
 \theta=\frac{\alpha s}{3},
\]
one has
\begin{equation}
\label{eq:single-wedge-lower-moment-log}
 \|\mathcal I_{\alpha,s}(f(\cdot))\|_{L^q(0,T)}
 \geq
 e^{a+\theta b}
 \left(
   \tau_{\log}^{(s)}(f;T;a,b)
 \right)^{1/q}.
\end{equation}
The inequalities are understood in the extended sense if the norm on
the left-hand side is infinite.
\end{corollary}

\begin{proof}
Let
\[
 E=\mathcal T_{A,c_0}^{(s)}(f;T).
\]
By Theorem~\ref{thm:effective-scale-threshold}, for almost every $t\in E$,
\[
 \mathcal I_{\alpha,s}(f(t))
 >
 A c_0^{-\alpha s/3}.
\]
Therefore
\[
 \int_0^T \mathcal I_{\alpha,s}(f(t))^q\,dt
 \geq
 \int_E \mathcal I_{\alpha,s}(f(t))^q\,dt
 \geq
 A^q c_0^{-\alpha s q/3}|E|.
\]
Since
\[
 |E|=\tau_{A,c_0}^{(s)}(f;T),
\]
taking the $q$-th root proves
\eqref{eq:single-wedge-lower-moment}. The logarithmic form follows from
\[
 A c_0^{-\alpha s/3}
 =
 e^{a+\theta b}.
\]
\end{proof}

\begin{remark}[Limitation of the single-wedge information]
\label{rem:single-wedge-limitation}
Corollary~\ref{cor:single-wedge-lower-moment} is equivalent to the
upper occupation estimate of Proposition~\ref{prop:effective-scale-occupation}. It should not be
interpreted as a pointwise upper bound for $\mathcal I_{\alpha,s}$.

Knowledge of the single number
\[
 \tau_{A,c_0}^{(s)}(f;T)
\]
does not prevent $\mathcal I_{\alpha,s}$ from attaining arbitrarily large values
on a subset of the occupied time set. Reconstruction of a full time
moment requires occupation information for an entire family of
thresholds, rather than for a single wedge.
\end{remark}

\subsection{Reconstruction from the extended occupation surface}

A single wedge provides only one threshold measurement. We now show
that the full two-parameter occupation surface contains substantially
more information: after a suitable weighting, it reconstructs the time
moments of the effective-scale indicator.

Set
\begin{equation}
\label{eq:UV-definition}
 U_{\mathrm{occ}}(t):=\mathcal L_s(t),
 \qquad
 V_{\mathrm{occ}}(t):=\begin{cases}\mathcal M(t)/\mathcal L_s(t),&U_{\mathrm{occ}}(t)>0,\\1,&U_{\mathrm{occ}}(t)=0.\end{cases}
\end{equation}
Then, for
\[
 \theta=\frac{\alpha s}{3},
\]
the effective-scale indicator satisfies
\begin{equation}
\label{eq:I-as-UV}
 \mathcal I_{\alpha,s}(f(t))
 =
 U_{\mathrm{occ}}(t)V_{\mathrm{occ}}(t)^\theta
\end{equation}
(equivalently, for $f(t)\neq0$,
$\mathcal I_{\alpha,s}(f(t))=L_s(f(t))^{1-\theta}M(f(t))^\theta$
as in~\eqref{eq:indicator-interpolation-form}, which is a weighted
geometric mean of $L_s$ and $M$ for $0\le\theta\le1$, while
$\mathcal I_{\alpha,s}(0)=0$ by convention).

\begin{definition}[Extended occupation surface]
\label{def:extended-occupation-surface}
For $(a,b)\in\mathbb R^2$, define
\begin{equation}
\label{eq:extended-occupation-surface}
 \tau_{\mathrm{ext}}^{(s)}(f;T;a,b)
 :=
 \left|
 \left\{
 t\in(0,T):
 U_{\mathrm{occ}}(t)>e^a,\quad V_{\mathrm{occ}}(t)>e^b
 \right\}
 \right|.
\end{equation}
\end{definition}

The extended occupation surface coincides with the
logarithmic occupation function introduced in
Section~\ref{subsec:occupation-monotonicity}:
\[
 \tau_{\mathrm{ext}}^{(s)}(f;T;a,b)
 =
 \tau_{\log}^{(s)}(f;T;a,b),
 \qquad (a,b)\in\mathbb R^2.
\]
The notation ``extended'' emphasizes that the
reconstruction of full time moments uses the entire
logarithmic threshold plane, rather than only its
nonnegative quadrant; it does not introduce a new
occupation function, extend the domain of the previously
defined one, or enlarge the spatial domain or trajectory
class. Restricting the integration to the nonnegative
quadrant, corresponding to $A\ge 1$ and $0<c_0\le 1$,
retains only the contribution from thresholds above these
reference levels and therefore generally yields only a
lower bound for the full moment, rather than an exact
reconstruction.

\begin{theorem}[Two-parameter layer-cake representation]
\label{thm:two-parameter-layer-cake}
Assume that the trajectory $f$ is such that the corresponding maps $t\mapsto U_{\mathrm{occ}}(t)$ and $t\mapsto V_{\mathrm{occ}}(t)$ are Lebesgue measurable on $(0,T)$. Let $q\in(0,\infty)$ and let
\[
 \theta=\frac{\alpha s}{3}>0.
\]
Then
\begin{equation}
\label{eq:occupation-surface-reconstruction}
 \int_0^T \mathcal I_{\alpha,s}(f(t))^q\,dt
 =
 q^2\theta
 \iint_{\mathbb R^2}
 e^{q(a+\theta b)}
 \tau_{\mathrm{ext}}^{(s)}(f;T;a,b)
 \,da\,db.
\end{equation}
The identity holds in the extended non-negative real line $[0,\infty]$.
\end{theorem}

\begin{proof}
For every $U_{\mathrm{occ}}>0$,
\[
 U_{\mathrm{occ}}^q
 =
 q\int_{-\infty}^{\log U_{\mathrm{occ}}}e^{qa}\,da,
\]
and, since $\theta>0$, for every $V_{\mathrm{occ}}>0$,
\[
 V_{\mathrm{occ}}^{q\theta}
 =
 q\theta
 \int_{-\infty}^{\log V_{\mathrm{occ}}}e^{q\theta b}\,db.
\]
When $U_{\mathrm{occ}}(t)=0$, both the product and the integral with the indicator $\mathbf1_{\{U_{\mathrm{occ}}(t)>e^a\}}$ are zero. Consequently,
\[
 U_{\mathrm{occ}}(t)^qV_{\mathrm{occ}}(t)^{q\theta}
 =
 q^2\theta
 \iint_{\mathbb R^2}
 e^{q(a+\theta b)}
 \mathbf 1_{\{U_{\mathrm{occ}}(t)>e^a\}}
 \mathbf 1_{\{V_{\mathrm{occ}}(t)>e^b\}}
 \,da\,db.
\]
Integrating with respect to $t$ and applying Tonelli's theorem gives
\begin{align*}
 \int_0^T U_{\mathrm{occ}}(t)^qV_{\mathrm{occ}}(t)^{q\theta}\,dt
 &=
 q^2\theta
 \iint_{\mathbb R^2}
 e^{q(a+\theta b)}
 \\
 &\qquad\qquad\times
 \left|
 \left\{
 t\in(0,T):
 U_{\mathrm{occ}}(t)>e^a,\ V_{\mathrm{occ}}(t)>e^b
 \right\}
 \right|
 \,da\,db.
\end{align*}
Using \eqref{eq:I-as-UV} and
Definition~\ref{def:extended-occupation-surface} yields
\eqref{eq:occupation-surface-reconstruction}.
\end{proof}

\begin{corollary}[Contribution of the critical occupation surface]
\label{cor:critical-surface-contribution}
Under the assumptions of
Theorem~\ref{thm:two-parameter-layer-cake},
\begin{equation}
\label{eq:critical-surface-lower-contribution}
 q^2\theta
 \int_0^\infty\int_0^\infty
 e^{q(a+\theta b)}
 \tau_{\log}^{(s)}(f;T;a,b)
 \,da\,db
 \leq
 \int_0^T \mathcal I_{\alpha,s}(f(t))^q\,dt.
\end{equation}
\end{corollary}

\begin{proof}
Since $\tau_{\log}^{(s)}=\tau_{\mathrm{ext}}^{(s)}$, applying Tonelli's
theorem to the nonnegative integrand on $(0,\infty)^2$ yields
\[
\begin{aligned}
&q^2\theta
\int_0^\infty\int_0^\infty
e^{q(a+\theta b)}
\tau_{\mathrm{ext}}^{(s)}(f;T;a,b)\,da\,db\\
&\qquad =
\int_0^T
\left(q\int_0^\infty e^{qa}\mathbf 1_{\{U_{\mathrm{occ}}(t)>e^a\}}\,da\right)
\left(q\theta\int_0^\infty e^{q\theta b}\mathbf 1_{\{V_{\mathrm{occ}}(t)>e^b\}}\,db\right)
dt\\
&\qquad =
\int_0^T
[U_{\mathrm{occ}}(t)^q-1]_+
[V_{\mathrm{occ}}(t)^{q\theta}-1]_+
\,dt,
\end{aligned}
\]
where $[x]_+:=\max\{x,0\}$. Indeed, for any $u\ge0$ (including
$u=0$), $q\int_0^\infty e^{qa}\mathbf 1_{\{u>e^a\}}\,da=[u^q-1]_+$
(vanishing identically when $u\le1$), and similarly for $V_{\mathrm{occ}}$
with exponent $q\theta>0$ (with $V_{\mathrm{occ}}(t)=1$ when
$U_{\mathrm{occ}}(t)=0$). Thus integrating over the nonnegative quadrant
recovers only the moment of the product of positive excesses above the
reference levels $U_{\mathrm{occ}}=1$ and $V_{\mathrm{occ}}=1$, rather
than the full moment of $\mathcal I_{\alpha,s}$. Since
$0\le[U_{\mathrm{occ}}^q-1]_+\le U_{\mathrm{occ}}^q$ and
$0\le[V_{\mathrm{occ}}^{q\theta}-1]_+\le V_{\mathrm{occ}}^{q\theta}$,
using \eqref{eq:I-as-UV} immediately yields
\eqref{eq:critical-surface-lower-contribution}.
\end{proof}

\begin{remark}[The endpoint $\alpha=0$]
\label{rem:layer-cake-alpha-zero}
For $\alpha=0$, one has $\theta=0$ and
\[
 \mathcal I_{0,s}(f(t))=U_{\mathrm{occ}}(t)=\mathcal L_s(t).
\]
The two-parameter representation degenerates to the standard
one-dimensional layer-cake formula
\[
 \int_0^T \mathcal L_s(t)^q\,dt
 =
 q\int_{\mathbb R}
 e^{qa}
 \left|
 \left\{
 t\in(0,T): \mathcal L_s(t)>e^a
 \right\}
 \right|
 da.
\]
\end{remark}

\begin{remark}[Information encoded by the occupation surface]
\label{rem:occupation-surface-information}
A single occupied wedge gives only a lower bound for one effective
moment. By contrast, the complete extended occupation surface
\[
 (a,b)\longmapsto
 \tau_{\mathrm{ext}}^{(s)}(f;T;a,b)
\]
reconstructs that moment exactly through
\eqref{eq:occupation-surface-reconstruction}. Thus the occupation surface is not
merely a visualization of wedge penetration; it is a distributional
representation of the joint size--concentration profile of the
trajectory.
\end{remark}

\subsection{Logarithmic and multiplicative wedge depth}

The occupation estimate may appear either exponential or algebraic,
depending on the variable used to measure the depth of the wedge. We
make this distinction explicit.

Let
\[
 a=\log A,
 \qquad
 b=\log\frac{1}{c_0},
 \qquad
 \theta=\frac{\alpha s}{3}.
\]
For a fixed pair $(\alpha,s)$, define the logarithmic wedge depth by
\begin{equation}
\label{eq:logarithmic-wedge-depth}
 K_{\alpha,s}(a,b)
 :=
 a+\theta b,
\end{equation}
and define the corresponding multiplicative depth by
\begin{equation}
\label{eq:multiplicative-wedge-depth}
 \kappa_{\alpha,s}(A,c_0)
 :=
 A c_0^{-\theta}.
\end{equation}
Since $A=e^a$ and $c_0=e^{-b}$, one has
\begin{equation}
\label{eq:kappa-exp-K}
 \kappa_{\alpha,s}(A,c_0)
 =
 e^{K_{\alpha,s}(a,b)}.
\end{equation}

The threshold imposed by wedge membership can therefore be written as
\[
 \mathcal I_{\alpha,s}(f(t))
 >
 e^{K_{\alpha,s}(a,b)}
 =
 \kappa_{\alpha,s}(A,c_0).
\]

\begin{proposition}[Equivalent forms of the occupation estimate]
\label{prop:equivalent-depth-forms}
Let $\alpha\geq0$, $q\in(0,\infty)$, and assume that
\[
 \mathcal I_{\alpha,s}(f(\cdot))\in L^q(0,T).
\]
Then
\begin{align}
 \tau_{\log}^{(s)}(f;T;a,b)
 &\leq
 e^{-qK_{\alpha,s}(a,b)}
 \|\mathcal I_{\alpha,s}(f(\cdot))\|_{L^q(0,T)}^q,
 \label{eq:occupation-log-depth}
 \\
 \tau_{A,c_0}^{(s)}(f;T)
 &\leq
 \kappa_{\alpha,s}(A,c_0)^{-q}
 \|\mathcal I_{\alpha,s}(f(\cdot))\|_{L^q(0,T)}^q.
 \label{eq:occupation-multiplicative-depth}
\end{align}
\end{proposition}

\begin{proof}
Both inequalities are restatements of Proposition~\ref{prop:effective-scale-occupation}. Indeed,
\[
 A^{-q}c_0^{\alpha sq/3}
 =
 \left(Ac_0^{-\theta}\right)^{-q}
 =
 \kappa_{\alpha,s}(A,c_0)^{-q}
 =
 e^{-qK_{\alpha,s}(a,b)}.
\]
\end{proof}

\begin{remark}[Exponential versus power-law decay]
\label{rem:exponential-versus-power}
For a fixed trajectory and fixed $q$, set
\[
 C_{\alpha,s,q}(f;T)
 :=
 \|\mathcal I_{\alpha,s}(f(\cdot))\|_{L^q(0,T)}^q.
\]
Then
\[
 \tau_{\log}^{(s)}(f;T;a,b)
 \leq
 C_{\alpha,s,q}(f;T)e^{-qK_{\alpha,s}(a,b)}
\]
is exponential decay with respect to the logarithmic depth $K_{\alpha,s}$.
The equivalent estimate
\[
 \tau_{A,c_0}^{(s)}(f;T)
 \leq
 C_{\alpha,s,q}(f;T)
 \kappa_{\alpha,s}(A,c_0)^{-q}
\]
is power-law decay with respect to the multiplicative depth
$\kappa_{\alpha,s}$.

Thus these are not two different asymptotic laws. They are the same
estimate expressed in two different coordinate systems.
\end{remark}

\begin{remark}[Log--log representation]
\label{rem:log-log-depth}
Whenever the occupation time is positive and the effective moment is
finite and nonzero, one may write
\[
 \log\tau_{A,c_0}^{(s)}(f;T)
 \leq
 \log C_{\alpha,s,q}(f;T)
 -
 q\log\kappa_{\alpha,s}(A,c_0).
\]
Hence, in logarithmic coordinates, the upper bound is represented by a
straight line of slope $-q$.
\end{remark}

\subsection{Besov-tail occupation estimate}

We now specialize to trajectories in $\mathbb R^3$ and use the
high-frequency realization theorem from Section~\ref{sec:dyadic-realization}.

Assume
\[
f:(0,T)\longrightarrow
L^s(\mathbb R^3)\cap L^\infty(\mathbb R^3),
\qquad
1<s<\infty.
\]
Assume the dyadic norm maps used below are measurable, for instance by strong measurability in $L^s$ (and in $L^2$ for the $L^2$ tail).

For fixed $c_0>0$, let
\[
J_*=J_*(c_0)
\]
be the dyadic threshold defined in Section~\ref{sec:dyadic-realization}.

We define the high-frequency $L^s$-based Besov tail by
\[
\mathfrak B_{s,J_*}(f(t))
:=
\sum_{j\ge J_*}
2^{3j/s}
\|\dot\Delta_j f(t)\|_{L^s(\mathbb R^3)}.
\]

Theorem~\ref{thm:high-frequency-realization} and
Corollary~\ref{cor:Ls-besov-tail} imply that for every wedge time,
\[
\mathfrak B_{s,J_*}(f(t))
>
\frac{A}{2C_sc_0}.
\]

Therefore
\[
\mathcal T_{A,c_0}^{(s)}(f;T)
\subseteq
\left\{
t\in(0,T):
\mathfrak B_{s,J_*}(f(t))
>
\frac{A}{2C_sc_0}
\right\}.
\]

\begin{theorem}[Besov-tail occupation estimate]
\label{thm:besov-tail-occupation}
Let $q\in(0,\infty)$ and suppose that the scalar function
$t\mapsto\mathfrak B_{s,J_*}(f(t))$ is measurable and belongs to
$L^q(0,T)$.
Then
\[
\tau_{A,c_0}^{(s)}(f;T)
\le
\left(\frac{2C_sc_0}{A}\right)^q
\int_0^T
\mathfrak B_{s,J_*}(f(t))^q\,dt.
\]
Using the standard notation for the $L^q$ quasi-norm when
$0<q<1$, this may be written as
\begin{equation}
\label{eq:besov-occupation-bound}
\tau_{A,c_0}^{(s)}(f;T)
\le
\left(\frac{2C_sc_0}{A}\right)^q
\left\|
\mathfrak B_{s,J_*}(f(\cdot))
\right\|_{L^q(0,T)}^q.
\end{equation}
\end{theorem}

\begin{proof}
For every
\[
t\in
\mathcal T_{A,c_0}^{(s)}(f;T),
\]
Corollary~\ref{cor:Ls-besov-tail} gives
\[
\mathfrak B_{s,J_*}(f(t))
>
\frac{A}{2C_sc_0}.
\]
Hence
\[
\mathbf 1_{\mathcal T_{A,c_0}^{(s)}(f;T)}(t)
\le
\left(
\frac{2C_sc_0}{A}
\mathfrak B_{s,J_*}(f(t))
\right)^q.
\]
Integrating over $(0,T)$ proves the estimate.
\end{proof}

If the trajectory additionally satisfies
\[
f(t)\in L^2(\mathbb R^3)
\]
for almost every $t$, we define
\[
\mathfrak B_{2,J_*}(f(t))
:=
\sum_{j\ge J_*}
2^{3j/2}
\|\dot\Delta_jf(t)\|_{L^2(\mathbb R^3)}.
\]

Then Corollary~\ref{cor:L2-besov-tail} gives the analogous result.

\begin{corollary}[$L^2$-based Besov-tail occupation estimate]
\label{cor:L2-besov-occupation}
Let $q\in(0,\infty)$ and assume that the scalar function
$t\mapsto\mathfrak B_{2,J_*}(f(t))$ is measurable and belongs to
$L^q(0,T)$.
Then
\[
\tau_{A,c_0}^{(s)}(f;T)
\le
\left(\frac{2C_2c_0}{A}\right)^q
\left\|
\mathfrak B_{2,J_*}(f(\cdot))
\right\|_{L^q(0,T)}^q.
\]
\end{corollary}

\begin{remark}
The dyadic threshold $J_*=J_*(c_0)$ depends on the concentration
parameter. By the two-sided estimate in \eqref{eq:dyadic-threshold-scale}, decreasing
$c_0$ moves the threshold $J_*(c_0)$ toward higher frequencies.
\end{remark}

\begin{remark}
The estimates in this section are one-sided. They show that wedge
occupation requires sufficient amplitude or sufficient
high-frequency activity. The converse implication is not asserted:
a trajectory may have a large amplitude or a large Besov tail without
satisfying both defining inequalities of the critical wedge.
\end{remark}

\section{Application to axisymmetric Navier--Stokes trajectories}
\label{sec:application}

The purpose of this section is to identify the abstract function \(f\)
from Sections~\ref{sec:functional-framework}--\ref{sec:occupation-time} with the azimuthal velocity component appearing in the
axisymmetric Navier--Stokes estimates. We first record the geometric, frequency-space, and occupation-time
consequences of entry into the critical wedge. We then derive a pointwise
residual decomposition and a quantitative energy closure for the actual
axisymmetric equations.

The abstract conclusions below are purely functional and hold in the
ranges of \(s\) stated in Sections~\ref{sec:functional-framework}--\ref{sec:occupation-time}. When they are combined with the
specific Navier--Stokes closure arguments, the corresponding restrictions
on \(s\) from Section~\ref{sec:origin} must also be imposed.

\ifjde
\else
\subsection{Whole-space trajectories}

Let \(v\) be a sufficiently regular axially symmetric solution in
\(\mathbb R^3\times(0,T)\), and let \(\zeta_1\) be the cutoff introduced
in Section~\ref{subsec:origin-whole-space}. Setting \(w:=v_\varphi\), we define
\[
w_{\mathrm{loc}}(t)
:=
\zeta_1 w(t).
\]
For the exponent under consideration assume $w_{\mathrm{loc}}(t)\in
L^s(\mathbb R^3)\cap L^\infty(\mathbb R^3)$ for almost every time,
with measurable norm maps and, where used, a measurable dyadic tail.
Radial localization alone does not ensure the $L^s$ condition for
$1<s<2$ on the unbounded axial interval. On every regular prefix,
the basic velocity energy and the finiteness of the amplitude imply
$w_{\mathrm{loc}}(t)\in L^2(\mathbb{R}^3)\cap L^\infty(\mathbb{R}^3)$
for almost every $t$. Hence, by interpolation,
\[
\|w_{\mathrm{loc}}(t)\|_{L^s(\mathbb{R}^3)}
\le
\|w_{\mathrm{loc}}(t)\|_{L^2(\mathbb{R}^3)}^{2/s}
\|w_{\mathrm{loc}}(t)\|_{L^\infty(\mathbb{R}^3)}^{1-2/s},
\qquad 2\le s<\infty.
\]
The stricter condition $s>3$, imposed in the subsequent PDE
closure argument, is not required for spatial integrability.
It ensures the positivity of the interpolation exponent
\[
\alpha_0=\frac{(s-3)(1-d)}{2s},\qquad 0\le d<1,
\]
in Lemma~\ref{lem:wedge-pointwise-interaction}, which yields the strict
power deficit needed for absorption in
Theorem~\ref{thm:excess-residual-bound}.
Thus
\[
\mathcal L_s^{\mathrm{loc}}(t)
=
\|w_{\mathrm{loc}}(t)\|_{L^s(\mathbb R^3)},
\qquad
\mathcal M^{\mathrm{loc}}(t)
=
\|w_{\mathrm{loc}}(t)\|_{L^\infty(\mathbb R^3)}.
\]

The localized wedge-time set is
\[
\mathcal T_{A,c_0}^{(s)}(w_{\mathrm{loc}};T)
:=
\left\{
t\in(0,T):
\mathcal L_s^{\mathrm{loc}}(t)>A,\quad
\mathcal L_s^{\mathrm{loc}}(t)<c_0\mathcal M^{\mathrm{loc}}(t)
\right\}.
\]
We denote its measure by
\[
\tau_{A,c_0}^{(s)}(w_{\mathrm{loc}};T)
:=
\left|
\mathcal T_{A,c_0}^{(s)}(w_{\mathrm{loc}};T)
\right|.
\]

At times when $\mathcal L_s^{\mathrm{loc}}(t)>0$, we introduce
\[
V_{\mathrm{eff},s}^{\mathrm{loc}}(t)
:=
\left(
\frac{\mathcal L_s^{\mathrm{loc}}(t)}
     {\mathcal M^{\mathrm{loc}}(t)}
\right)^s
\]
and
\[
\ell_{\mathrm{eff},s}^{\mathrm{loc}}(t)
:=
\left(
\frac{\mathcal L_s^{\mathrm{loc}}(t)}
     {\mathcal M^{\mathrm{loc}}(t)}
\right)^{s/3}.
\]
For \(\alpha\ge 0\), we also set at these times
\[
\mathcal I_{\alpha,s}^{\mathrm{loc}}(t)
:=
\mathcal L_s^{\mathrm{loc}}(t)
\left(
\ell_{\mathrm{eff},s}^{\mathrm{loc}}(t)
\right)^{-\alpha}.
\]
When the corresponding angular field vanishes, we set the indicator
to zero; the volume and scale are defined only for nonzero fields.

\begin{proposition}
Let \(1<s<\infty\). For almost every
\[
t\in
\mathcal T_{A,c_0}^{(s)}(w_{\mathrm{loc}};T),
\]
one has
\[
V_{\mathrm{eff},s}^{\mathrm{loc}}(t)<c_0^s,
\qquad
\ell_{\mathrm{eff},s}^{\mathrm{loc}}(t)<c_0^{s/3},
\]
\[
\mathcal M^{\mathrm{loc}}(t)>\frac{A}{c_0},
\]
and, for every \(\alpha\ge0\),
\[
\mathcal I_{\alpha,s}^{\mathrm{loc}}(t)
>
A c_0^{-\alpha s/3}.
\]

Let \(J_*=J_*(c_0)\) be the dyadic threshold introduced in
Section~\ref{sec:dyadic-realization}. Then
\[
\left\|
\dot R_{J_*}w_{\mathrm{loc}}(t)
\right\|_{L^\infty(\mathbb R^3)}
>
\frac12 \mathcal M^{\mathrm{loc}}(t)
>
\frac{A}{2c_0},
\]
and
\[
\sum_{j\ge J_*}
2^{3j/s}
\left\|
\dot\Delta_j w_{\mathrm{loc}}(t)
\right\|_{L^s(\mathbb R^3)}
>
\frac{A}{2C_sc_0}.
\]
\end{proposition}

\begin{proof}
The effective-volume, effective-scale, and effective-indicator
inequalities follow from Proposition~\ref{prop:elementary-wedge-consequences} and Theorem~\ref{thm:effective-scale-threshold} applied to
\(w_{\mathrm{loc}}(t)\). The frequency-space conclusions follow from
Theorem~\ref{thm:high-frequency-realization} and Corollary~\ref{cor:Ls-besov-tail}.
\end{proof}

\begin{corollary}
\label{cor:wholespace-occupation}
Let \(q\in(0,\infty)\). If
\[
\mathcal M^{\mathrm{loc}}\in L^q(0,T),
\]
then
\[
\tau_{A,c_0}^{(s)}(w_{\mathrm{loc}};T)
\le
\left(\frac{c_0}{A}\right)^q
\|\mathcal M^{\mathrm{loc}}\|_{L^q(0,T)}^q.
\]

Independently, if
\[
t\longmapsto
\mathfrak B_{s,J_*}^{\mathrm{loc}}(t)
:=
\sum_{j\ge J_*}
2^{3j/s}
\|\dot\Delta_j w_{\mathrm{loc}}(t)\|_{L^s(\mathbb R^3)}
\]
belongs to \(L^q(0,T)\), then
\[
\tau_{A,c_0}^{(s)}(w_{\mathrm{loc}};T)
\le
\left(\frac{2C_sc_0}{A}\right)^q
\left\|
\mathfrak B_{s,J_*}^{\mathrm{loc}}
\right\|_{L^q(0,T)}^q.
\]
\end{corollary}

The dyadic conclusions concern the localized field
\(w_{\mathrm{loc}}=\zeta_1 w\), rather than the unlocalized angular component.
They therefore describe the frequency content associated with the
near-axis concentration mechanism. The complementary far-axis part
is controlled separately in the underlying Navier--Stokes estimate.

\begin{remark}
The localized spectrum need not coincide with that of the flow.
Writing $w=v_\varphi$ on $\mathbb R^3$, we have
\[
 \dot\Delta_j(\zeta_1w)=\zeta_1\dot\Delta_jw+
 [\dot\Delta_j,\zeta_1]w.
\]
If $w\in L^s$, the kernel $K_j(x)=2^{3j}K(2^jx)$ of the smooth
dyadic multiplier and the Lipschitz bound on $\zeta_1$ give
\[
 \|[\dot\Delta_j,\zeta_1]w\|_s
 \le \left(\int |x|\,|K_j(x)|\,dx\right)
      \|\nabla\zeta_1\|_\infty\|w\|_s
 \le C2^{-j}\|\nabla\zeta_1\|_\infty\|w\|_s .
\]
Indeed the commutator kernel has the difference
$\zeta_1(y)-\zeta_1(x)$ and the bound follows by Young's convolution
inequality. This controls the localization cost at a single block
when its scale is compared with the inverse cutoff length; it does
not by itself imply an intrinsic spectral-transfer estimate or an
estimate of the unlocalized full tail. The stated frequency results
are for the product $\zeta_1w$.
\end{remark}

\subsection{Bounded-cylinder trajectories}

Let \(v\) be a sufficiently regular axially symmetric solution in the
finite cylinder \(\Omega\times(0,T)\). We now set
\[
w_\Omega(t):=w(t)=v_\varphi(t).
\]
Accordingly,
\[
\mathcal L_s^\Omega(t)
:=
\|w_\Omega(t)\|_{L^s(\Omega)},
\qquad
\mathcal M^\Omega(t)
:=
\|w_\Omega(t)\|_{L^\infty(\Omega)}.
\]

The corresponding wedge-time set is
\[
\mathcal T_{A,c_0}^{(s)}(w_\Omega;T)
:=
\left\{
t\in(0,T):
\mathcal L_s^\Omega(t)>A,\quad
\mathcal L_s^\Omega(t)<c_0\mathcal M^\Omega(t)
\right\},
\]
and
\[
\tau_{A,c_0}^{(s)}(w_\Omega;T)
:=
\left|
\mathcal T_{A,c_0}^{(s)}(w_\Omega;T)
\right|.
\]

At times when $\mathcal L_s^\Omega(t)>0$, define
\[
V_{\mathrm{eff},s}^{\Omega}(t)
:=
\left(
\frac{\mathcal L_s^\Omega(t)}{\mathcal M^\Omega(t)}
\right)^s,
\qquad
\ell_{\mathrm{eff},s}^{\Omega}(t)
:=
\left(
\frac{\mathcal L_s^\Omega(t)}{\mathcal M^\Omega(t)}
\right)^{s/3},
\]
and
\[
\mathcal I_{\alpha,s}^{\Omega}(t)
:=
\mathcal L_s^\Omega(t)
\left(
\ell_{\mathrm{eff},s}^{\Omega}(t)
\right)^{-\alpha}.
\]
When the corresponding angular field vanishes, we set the indicator
to zero; the volume and scale are defined only for nonzero fields.

\begin{proposition}
For almost every
\[
t\in
\mathcal T_{A,c_0}^{(s)}(w_\Omega;T),
\]
one has
\[
V_{\mathrm{eff},s}^{\Omega}(t)<c_0^s,
\qquad
\ell_{\mathrm{eff},s}^{\Omega}(t)<c_0^{s/3},
\]
\[
\mathcal M^\Omega(t)>\frac{A}{c_0},
\]
and, for every \(\alpha\ge0\),
\[
\mathcal I_{\alpha,s}^{\Omega}(t)
>
A c_0^{-\alpha s/3}.
\]
\end{proposition}

\begin{corollary}
\label{cor:cylinder-occupation}
Let \(q\in(0,\infty)\). If
\[
\mathcal M^\Omega\in L^q(0,T),
\]
then
\[
\tau_{A,c_0}^{(s)}(w_\Omega;T)
\le
\left(\frac{c_0}{A}\right)^q
\|\mathcal M^\Omega\|_{L^q(0,T)}^q.
\]

More generally, if
\[
\mathcal I_{\alpha,s}^{\Omega}\in L^q(0,T),
\]
then
\[
\tau_{A,c_0}^{(s)}(w_\Omega;T)
\le
A^{-q}c_0^{\alpha sq/3}
\left\|
\mathcal I_{\alpha,s}^{\Omega}
\right\|_{L^q(0,T)}^q.
\]
\end{corollary}

\begin{remark}
The Littlewood--Paley conclusions of Section~\ref{sec:dyadic-realization} are not applied
directly to \(v_\varphi\) on \(\Omega\). A frequency-space realization
on a bounded cylinder requires either a suitable extension operator
or a domain-adapted spectral decomposition. The effective-scale and
occupation-time conclusions above are intrinsic to \(\Omega\) and do
not depend on such an additional choice.
\end{remark}

\fi
\subsection{Relation with the wedge residual}\label{sec:wedge-residual-comparison}

Here we fix the PDE data and make the pointwise closable level explicit
in both settings. The residual formulations in
\cite{GZCylinderWedge,GZCauchyWedge} motivate this construction.
The quantitative energy estimate below is proved directly, rather than
assumed from either of those works.

\paragraph{Data and notation.}
Recall from Section~\ref{subsec:main-results} the geometry label
$D\in\{\Omega,\mathrm{loc}\}$, physical domain $\mathcal O$, space--time
cylinder $Q_t=\mathcal O\times(0,t)$, and variables $w=v_\varphi$,
$u=rw$, $\Phi=-\partial_z(w/r)$, and $\Gamma=\omega_\varphi/r$; in
addition, set $h:=v_r/r$. All spatial norms and integrals in this
section use the three-dimensional measure, i.e.\ $dx=2\pi r\,dr\,dz$
for axisymmetric scalars, and a subscript $2$ on a spatial norm denotes
$L^2(\mathcal O)$.

Fix $0<T<\infty$. We work in the a priori class of sufficiently smooth
axisymmetric solutions on each compact time subinterval of $[0,T)$, smooth in
Cartesian coordinates across the axis (in particular $w,v_r=O(r)$,
and $h,\Phi,\Gamma$ have the regular even parity there). In the
cylinder assume smoothness up to the physical boundary and compatible
initial data for the conditions in Section~\ref{sec:introduction}.
In the whole space assume sufficient decay and integrability of the
fields and their derivatives to justify the integrations by parts below.
More specifically, on every such subinterval assume
$v\in L^\infty_tL^2_x\cap L^2_tH^1_x$, bounded $v,w$,
$h\in L^2_tH^2_x$, and $\Phi,\Gamma\in L^\infty_tL^2_x\cap L^2_tH^1_x$,
together with spatial decay or integrability of the pressure $p$
(for instance $p\in L^2(Q_t)$ on each compact prefix) ensuring that the
pressure cutoff error $\int_{\mathbb R^3}p\,v\cdot\nabla\chi_R\,dx$
vanishes as $R\to\infty$.
For the integrations at infinity one may first use smooth spatial
cutoffs $\chi_R$ equal to one on increasing balls, with derivatives of order $k$
bounded by $C_k R^{-k}$ at scale $R$. In the elliptic identities the
mixed term is integrable by $h\in H^2$ (which gives $h_r/r\in L^2$);
the cutoff terms at infinity vanish by Cauchy--Schwarz using the
stated integrability. In the energy identities the transport errors
vanish using bounded $v$ and $L^2$ integrability on each prefix.
The nonnegative axis terms can be retained first on bounded axial
intervals and passed to the limit by Fatou; for an upper energy
estimate they may be dropped. Smooth fields and derivatives with
sufficient uniform spatial decay on each compact time interval are
one simple sufficient class. We do not assert the identities for
arbitrary finite-energy weak solutions. These are finiteness
hypotheses for an a priori calculation, not data-dependent bounds
uniform up to $T$. The initial and forcing data are assumed to satisfy
\eqref{eq:closure-data}--\eqref{eq:closure-forcing-data}.
The dependence of constants is as specified in the notation and data
bounds of Section~\ref{subsec:main-results}.

The basic velocity energy and the maximum principle for the swirl give
\begin{equation}\label{eq:closure-velocity-energy}
 \sup_{0<\tau<t}\|v(\tau)\|_2\le E_0,\qquad
 \|\nabla v\|_{L^2(Q_t)}\le E_1,\qquad
 \|u\|_{L^\infty(Q_t)}\le U.
\end{equation}
Here $\nabla v$ is the Cartesian vector gradient. Indeed, testing the
velocity equation by $v$ gives the usual energy identity: in the
cylinder, the normal velocity vanishes on the physical boundary,
$\partial_r v_z=0$ on the side follows from $v_r=\omega_\varphi=0$, and
$\partial_z v_r=0$ on the caps follows from $v_z=\omega_\varphi=0$, so
all viscous and pressure boundary terms vanish; in the whole space,
testing with $\chi_R v$ eliminates the transport, viscous, and pressure
cutoff errors as $R\to\infty$ by the prefix integrability of $v$ and $p$
stated above.
The energy inequality first yields the bound by $E_0$, then integration
gives the bound by $E_1$. The swirl equation in Section~\ref{sec:origin}
with $u=0$ on the axis and the cylinder side, $u_z=0$ on the caps
gives the maximum principle bound in the cylinder. In the whole space,
fix a compact time interval, on which $v,w$ are bounded, and use
$B_\varepsilon(x,\tau)=\varepsilon e^{K\tau}(1+|x|^2)$ as a comparison
barrier. For the swirl operator $\partial_\tau+v'\cdot\nabla-
\nu\Delta+2\nu r^{-1}\partial_r$, its application to
$B_\varepsilon$ is
\[
 \varepsilon e^{K\tau}\bigl(K(1+|x|^2)+2v'\cdot x-2\nu\bigr)>0
\]
for $K>\|v'\|_{L^\infty(Q_t)}+2\nu$. The quantity
$|u|\le r\|w\|_\infty$ grows at most linearly, so the quadratic barrier
dominates at spatial infinity; $u=0$ at the axis. Comparison of both
signs of $u$ with
$\|u(0)\|_\infty+\int_0^\tau\|rf_\varphi(\sigma)\|_\infty\,d\sigma
+B_\varepsilon$ on truncated domains, followed by
$\varepsilon\downarrow0$, gives the stated bound. The time primitive of an $L^1$ right-hand side is absolutely
continuous; comparison with it does not require continuous majorants
of an arbitrary $L^1$ function. Indeed, on a bounded truncated domain the
positive maximum of the difference from the barrier is absolutely continuous
in time (the underlying smooth field has bounded time derivative on
compact sets). When positive, it is achieved in the interior, away
from the axis in the swirl case, and its derivative is nonpositive
almost everywhere by the differential inequality at a maximizing point.
For homogeneous Neumann caps the same argument uses reflection.
The initial maximum is nonpositive. This proves comparison also for
integrable temporal bounds. The auxiliary
comparison constant $K$ leaves no dependence on the unknown solution
in this estimate. In particular,
\begin{equation}\label{eq:closure-weighted-energy}
 \|w/r\|_{L^2(Q_t)},\ \|h\|_{L^2(Q_t)}\le E_1,
 \qquad \|\omega\|_{L^2(Q_t)}\le\sqrt2 E_1,
\end{equation}
since the Cartesian gradient contains $(v_r^2+w^2)/r^2$ and
$|\operatorname{curl}v|^2\le2|\nabla v|^2$.

Using the cutoffs $\zeta,\zeta_1$ (for $D=\mathrm{loc}$), the
geometry-selected fields $(w_D,\Phi_D,\Gamma_D)$, and the norm maps
$\mathcal L_s(t)=\|w_D(t)\|_{L^s(\mathcal O)}$,
$\mathcal M(t)=\|w_D(t)\|_{L^\infty(\mathcal O)}$ from
Section~\ref{subsec:main-results}, we recall the global and
geometry-selected interactions
\begin{equation}\label{eq:closure-interactions}
 i_g(t):=\int_{\mathcal O}\frac{w(t)}{r}\Phi(t)\Gamma(t)\,dx,
 \qquad
 i_D(t):=\int_{\mathcal O}\frac{w_D(t)}{r}\Phi_D(t)\Gamma_D(t)\,dx.
\end{equation}
Thus $i_\Omega=i_g$ in the cylinder, while in the localized case $w_D$ can be
replaced by $w$ in $i_D$ by the choice of $\zeta_1$. The wedge-time set
$\mathcal T_{A,c_0}^{(s)}(w_D;t)$ and its measure $\tau_{A,c_0}^{(s)}(w_D;t)$
are as in the preceding subsections, with the equivalent condition
$\mathcal L_s>A$, $\mathcal L_s<c_0\mathcal M$ (which also treats $\mathcal M=0$).

The use of weighted meridional quantities is related to the
axisymmetric Boussinesq analysis in \cite{MiaoZheng2013}, in which
the control of $v_r/r$ through the corresponding scaled angular
vorticity plays a central role. The systems and assumptions differ
(the cited work uses swirl-free data and horizontal dissipation);
we establish the elliptic estimate for our boundary or decay
conditions directly in Lemma~\ref{lem:closure-meridional-elliptic}.
In the Navier--Stokes setting, \cite{Wei2016} uses quantitative
smallness of $rv_\varphi$, globally in the initial data or near the
axis, to derive regularity under its hypotheses. Here the maximum
principle supplies the bound $U$ on $rv_\varphi$ without requiring
smallness of $U$. The effect of concentration is retained instead
in the conditional residual; hence the conclusions cannot be
read as replacing the small-swirl continuation criterion.

\paragraph{Pointwise interaction and safe threshold.}
Fix $3<s<\infty$ and $0\le d<1$ (for $0<d<1$, the parameter $b$ in the
localized version of the companion estimates can be taken equal to
$d$), and recall $\alpha_0=(s-3)(1-d)/(2s)$ and $\mathcal G_s$ from
Section~\ref{subsec:main-results}.
\begin{lemma}[Pointwise weighted interaction estimate]
\label{lem:wedge-pointwise-interaction}
For almost every time,
\begin{equation}\label{eq:closure-pointwise-interaction}
 |i_D(t)|\le C_{s,d,\mathcal O}U^d(\mathcal L_s(t))^{1-d}\mathcal G_s(t),
\end{equation}
with the convention $U^0:=1$ when $d=0$.
Outside the wedge-time set, $\mathcal L_s(t)\le H_s$, where
\begin{equation}\label{eq:closure-safe-threshold}
 H_s:=\max\{A,c_0^{-(s-2)/2}E_0\}.
\end{equation}
This is the safe threshold for both $D=\Omega$ and $D=\mathrm{loc}$.
\end{lemma}
\begin{proof}
To estimate $i_D$, split $|w_D|/r=|rw_D|^d|w_D|^{1-d}r^{-(1+d)}$
(directly $|w_D|/r=|w_D|\,r^{-1}$ when $d=0$, omitting the swirl factor
so that $U^0:=1$ even if $U=0$) and
choose $p$ so that H\"older's inequality with exponents $s/(1-d),p,p$
applies, namely
\[
 \frac{1-d}{s}+\frac2p=1,
 \qquad
 p=\frac{2s}{s-1+d}.
\]
Set $b_0:=(1+d)p/2$, so that for any $g\in C_c^\infty(\mathcal O)$
(with no vanishing assumed on the symmetry axis),
\[
 J_b:=\int_{\mathcal O}r^{-b_0}|g|^p\,dx=\|r^{-(1+d)/2}g\|_p^p.
\]
Since $s>3$ and $0\le d<1$, we have $1<b_0<2$ because
\[
 b_0-1=\frac{ds+1-d}{s-1+d}>0,
 \qquad
 2-b_0=\frac{(s-2)(1-d)}{s-1+d}>0.
\]
In particular, $J_b<\infty$ for $g\in C_c^\infty(\mathcal O)$ and
$p-b_0=\frac{1-d}{2}p>0$.

Using the transverse divergence identity
$\nabla\cdot\bigl(r^{-b_0}(x_1,x_2,0)\bigr)=(2-b_0)r^{-b_0}$
(where the factor $2-b_0$ reflects the codimension two of the symmetry
axis), integrate by parts on the excised domain
$\mathcal O_\varepsilon:=\mathcal O\cap\{r>\varepsilon\}$.
Since $g\in C_c^\infty(\mathcal O)$ has zero trace on $\partial\mathcal O$
(or compact support in $\mathbb R^3$), the outer boundary term vanishes.
On the inner cylinder $\mathcal O\cap\{r=\varepsilon\}$,
$|r^{-b_0}(x_1,x_2,0)|=r^{1-b_0}$ and $dS=\varepsilon\,d\varphi\,dz$,
so the axis boundary contribution is $O(\varepsilon^{2-b_0})\to0$ as
$\varepsilon\downarrow0$ (since $g$ is bounded on a bounded axial interval
and $2-b_0>0$). Since $p>2$, $|g|^p$ is $C^1$ with
$|\nabla(|g|^p)|\le p|g|^{p-1}|\nabla g|$; passing to the limit
$\varepsilon\downarrow0$ yields
\[
 (2-b_0)J_b\le p\int_{\mathcal O}r^{1-b_0}|g|^{p-1}|\nabla g|\,dx.
\]
Rewrite the integrand via the algebraic identity
\[
 r^{1-b_0}|g|^{p-1}
 =\bigl(r^{-b_0}|g|^p\bigr)^{(b_0-1)/b_0}|g|^{(p-b_0)/b_0}.
\]
Applying H\"older's inequality first with conjugate exponents
$b_0/(b_0-1)$ and $b_0$ (valid since $b_0>1$) gives
\[
 (2-b_0)J_b
 \le p J_b^{(b_0-1)/b_0}
     \left(\int_{\mathcal O}|g|^{p-b_0}|\nabla g|^{b_0}\,dx\right)^{1/b_0}.
\]
Applying H\"older's inequality a second time, with conjugate exponents
$2/(2-b_0)$ and $2/b_0$ (valid since $0<b_0<2$), yields
\[
 \left(\int_{\mathcal O}|g|^{p-b_0}|\nabla g|^{b_0}\,dx\right)^{1/b_0}
 \le \|g\|_k^{(p-b_0)/b_0}\|\nabla g\|_2,
 \qquad
 k:=\frac{2(p-b_0)}{2-b_0}.
\]
Substituting $2(p-b_0)=(1-d)p=2s(1-d)/(s-1+d)$ and
$2-b_0=(s-2)(1-d)/(s-1+d)$ simplifies the exponent to
\[
 k=\frac{2s(1-d)/(s-1+d)}{(s-2)(1-d)/(s-1+d)}=\frac{2s}{s-2},
\]
which satisfies $2<k<6$ because $s>3$.

Combining both H\"older steps gives
\[
 (2-b_0)J_b\le p J_b^{(b_0-1)/b_0}\|g\|_k^{(p-b_0)/b_0}\|\nabla g\|_2.
\]
The case $J_b=0$ is trivial. For $J_b>0$, dividing by
$(2-b_0)J_b^{(b_0-1)/b_0}$ gives
\[
 J_b^{1/b_0}\le \frac{p}{2-b_0}\|g\|_k^{(p-b_0)/b_0}\|\nabla g\|_2,
\]
and raising both sides to the power $b_0/p$ yields
\[
 J_b^{1/p}
 \le\left(\frac{p}{2-b_0}\right)^{b_0/p}
    \|g\|_k^{1-b_0/p}\|\nabla g\|_2^{b_0/p}.
\]
Extending $g\in C_c^\infty(\mathcal O)$ by zero when $\mathcal O=\Omega$,
Sobolev interpolation between $L^2$ and $L^6$ gives
\[
 \|g\|_k\le C\|g\|_2^{1-\theta}\|\nabla g\|_2^\theta,
 \qquad
 \theta=3\left(\frac12-\frac1k\right)=\frac3s\in(0,1).
\]
Substituting this into the intermediate bound yields
\[
 J_b^{1/p}
 \le C\|g\|_2^{(1-\theta)(1-b_0/p)}
      \|\nabla g\|_2^{\theta(1-b_0/p)+b_0/p}.
\]
Since $b_0/p=(1+d)/2$, the exponents evaluate to
\[
 \alpha_0
 =(1-\theta)\left(1-\frac{b_0}{p}\right)
 =\left(1-\frac3s\right)\left(1-\frac{1+d}{2}\right)
 =\frac{(s-3)(1-d)}{2s},
\]
and $\theta(1-b_0/p)+b_0/p=1-\alpha_0$, proving
\begin{equation}\label{eq:closure-weighted-interpolation}
 \|r^{-(1+d)/2}g\|_p
 \le C\|g\|_2^{\alpha_0}\|\nabla g\|_2^{1-\alpha_0}
\end{equation}
for all $g\in C_c^\infty(\mathcal O)$. By density of $C_c^\infty(\mathcal O)$
in $H_0^1(\Omega)$ (in the cylinder) and in $H^1(\mathbb R^3)$ (in the whole
space), passing to an a.e.\ convergent subsequence and applying Fatou's
lemma extends \eqref{eq:closure-weighted-interpolation} to all
$g\in H_0^1(\Omega)$ and $g\in H^1(\mathbb R^3)$, respectively.

Applying \eqref{eq:closure-weighted-interpolation} to $\Phi_D$ and
$\Gamma_D$ (which belong to $H_0^1(\Omega)$ in the cylinder and to
$H^1(\mathbb R^3)$ in the localized whole-space setting) and using
$|w_D|/r=|rw_D|^d|w_D|^{1-d}r^{-(1+d)}$ (or $|w_D|/r=|w_D|\,r^{-1}$ at
$d=0$) with H\"older's inequality for exponents $s/(1-d),p,p$ yields
\eqref{eq:closure-pointwise-interaction}. At the endpoint $d=0$,
$p=2s/(s-1)$, $b_0=s/(s-1)$, \eqref{eq:closure-weighted-interpolation}
specializes to
$\|r^{-1/2}g\|_{2s/(s-1)}\le C\|g\|_2^{(s-3)/(2s)}\|\nabla g\|_2^{(s+3)/(2s)}$,
and \eqref{eq:closure-pointwise-interaction} holds without invoking the
swirl bound $U$ (which enters for $d>0$ as the bound on $u=rw$, not as
a Ladyzhenskaya interpolation constant).

Since $\|w_D\|_2\le E_0$, interpolation gives
$\mathcal L_s^s\le \mathcal M^{s-2}E_0^2$. If $\mathcal L_s\ge c_0\mathcal M$ and $\mathcal L_s>0$,
then $\mathcal L_s^s\le (\mathcal L_s/c_0)^{s-2}E_0^2$, hence
$\mathcal L_s\le c_0^{-(s-2)/2}E_0$. Together with the alternative
$\mathcal L_s\le A$ (including the zero field) this proves
\eqref{eq:closure-safe-threshold}. The argument is pointwise and does
not require a ratio of time supremum norms.
\end{proof}

The pointwise estimate \eqref{eq:closure-pointwise-interaction}
has a direct precedent in the bound for $I_3$ before Young's inequality
in \cite[Eq.~(3.7), arXiv:1505.00905]{ChenFangZhang2015}.
In their whole-space notation the coefficient is
$\|r^dw\|_q$ and the exponent on
$\|\Phi\|_2\|\Gamma\|_2$ is $(1-3/q-d)/2$.
Taking $q=s/(1-d)>3/(1-d)$ gives exactly $\alpha_0$, and
$\|r^dw_D\|_q\le U^d\mathcal L_s^{1-d}$ by the swirl bound (with
$U^0:=1$ at $d=0$, where the factor reduces directly to
$\|w_D\|_s=\mathcal L_s$).
The proof above records the weighted argument for the cylinder traces
and the localized fields, and combines it with the pointwise safe
threshold. The interaction inequality itself is not a new whole-space
estimate.

The interpolation \eqref{eq:closure-weighted-interpolation}
belongs to the general family of first-order weighted
interpolation estimates studied by Caffarelli, Kohn and Nirenberg
\cite{CKN1984}. There is an important difference in the weights:
$r=(x_1^2+x_2^2)^{1/2}$ here is distance to the symmetry axis,
rather than the distance $|x|$ to a point in the classical
inequality. In particular, the factor $2-b_0$ and the vanishing
boundary term at $r=0$ in the preceding proof reflect the two
transverse coordinates. We use the explicit integration-by-parts
argument, not a substitution of $r$ for $|x|$ in a point-weighted
inequality. The underlying weighted interpolation principle is
not itself presented as a novelty. More directly, the cylindrical
Hardy--Sobolev inequality of Badiale and Tarantello
\cite{BadialeTarantello2002}, also studied in the extremal problem by
Mancini and Sandeep \cite[Eq.~(1.1)]{ManciniSandeep2004}, uses the
distance to a transverse subspace. In dimension three with two
transverse coordinates and weight $r^{-\sigma}$, $0<\sigma<1$,
its homogeneous critical exponent is $p_*=6/(1+2\sigma)$.
Here $\sigma=(1+d)/2$ and $p=2s/(s-1+d)<p_*=6/(2+d)$ for $s>3$.
As a consistency check under $\mathbb R^3$ dilation $g_\lambda(x)=g(\lambda x)$,
matching the homogeneity exponents $\sigma-3/p=-1/2-\alpha_0$ recovers
precisely $\alpha_0=3/p-1/2-\sigma=(s-3)(1-d)/(2s)>0$.
This strict positivity for $s>3$ yields the subquadratic order
reduction~\eqref{eq:closure-separated-closable} in
Lemma~\ref{lem:closable-absorption}, which drives the absorption step in
Theorem~\ref{thm:excess-residual-bound}; at $s=3$ one has $\alpha_0=0$,
so that particular power deficit would vanish. This comparison situates
the weighted estimate in the established codimension-two theory.

\paragraph{Residual hierarchy.}
Fix $C_{s,d,\mathcal O}$ once as an admissible constant in
\eqref{eq:closure-pointwise-interaction}, independent of the solution
and time. With this same constant, recall from
Section~\ref{subsec:main-results} the closable level
\begin{equation}\label{eq:closure-closable-level}
 \mathcal B_s(t):= C_{s,d,\mathcal O} U^d H_s^{1-d}\mathcal G_s(t)
\end{equation}
and, with $\chi_W=\mathbf1_{\mathcal T_{A,c_0}^{(s)}(w_D;T)}$ and
$[x]_+=\max\{x,0\}$, the four instantaneous residuals
\begin{align}
 R_{s,\mathrm{full}}(t)&=\chi_W(t)|i_D(t)|,\label{eq:closure-full-residual}\\
 R_{s,\mathrm{ex}}(t)&=\chi_W(t)[|i_D(t)|-\mathcal B_s(t)]_+,
 \label{eq:exact-excess-residual}\\
 \overline R_s(t)&=\chi_W(t)C_{s,d,\mathcal O}U^d
       [(\mathcal L_s(t))^{1-d}-H_s^{1-d}]_+\mathcal G_s(t),\label{eq:closure-majorant}\\
 R_{s,-}(t)&=\chi_W(t)[-i_D(t)-\mathcal B_s(t)]_+.
 \label{eq:closure-signed-residual}
\end{align}
Here $R_{s,\mathrm{full}}(t)$ is the \emph{full residual},
$R_{s,\mathrm{ex}}(t)$ is the \emph{exact excess residual},
$\overline R_s(t)$ is the \emph{explicit excess majorant}, and
$R_{s,-}(t)$ is the \emph{sign-sensitive excess residual}.
Throughout this section, a \emph{residual density} refers to a
nonnegative instantaneous residual $R(t)$. Its time integral over a
measurable set $E\subset(0,T)$, namely $\int_E R(t)\,dt$, measures the
accumulated residual contribution on that set. The terminology does not
refer to a spatial or probability density.
The choice of the negative excess is motivated by the contribution
$-2i_g$ in the global $\Gamma$ energy balance; see
\eqref{eq:closure-gamma-balance} in the proof of
Lemma~\ref{lem:closure-base-energy} (in the localized whole-space
setting, $R_{s,-}$ is defined using $i_D$, while the far-axis
difference $i_g-i_D$ is bounded separately by the data in that lemma).
Exactness here is relative to the chosen level $\mathcal B_s$, not an
intrinsic measure of singularity; a different admissible majorant
constant in \eqref{eq:closure-pointwise-interaction} can change the
active excess set. In the regime $H_s=E_0c_0^{-(s-2)/2}$ with $E_0>0$
the factor $H_s^{1-d}$ grows as $c_0^{-(s-2)(1-d)/2}$; in particular
this choice does not provide uniform closure constants as the wedge
narrows. Note also the trade-off of exponents in $d\in[0,1)$: smaller $d$
enlarges $\alpha_0$ (maximal at $d=0$) and weakens the radial weight
in \eqref{eq:closure-weighted-interpolation}, whereas larger $d$
decreases the exponent $1-d$ on $\mathcal L_s$ and increases the
exponent on the data-controlled swirl bound $U$. Although
$\overline R_s=\mathcal B_s[(\mathcal L_s/H_s)^{1-d}-1]_+$ has a
decreasing relative-excess factor, $\mathcal B_s$ varies in competing
ways (with the admissible constant furnished by the proof of
\eqref{eq:closure-weighted-interpolation} diverging as $d\uparrow1$),
so $d=0$ is not automatically optimal for the residuals or final
energy bound.

Write
\begin{equation}\label{eq:safe-superlevel}
 S_H(t):=\{\sigma\in(0,t):\mathcal L_s(\sigma)>H_s\},
 \qquad \tau_H(t):=|S_H(t)|.
\end{equation}
\ifjde\else
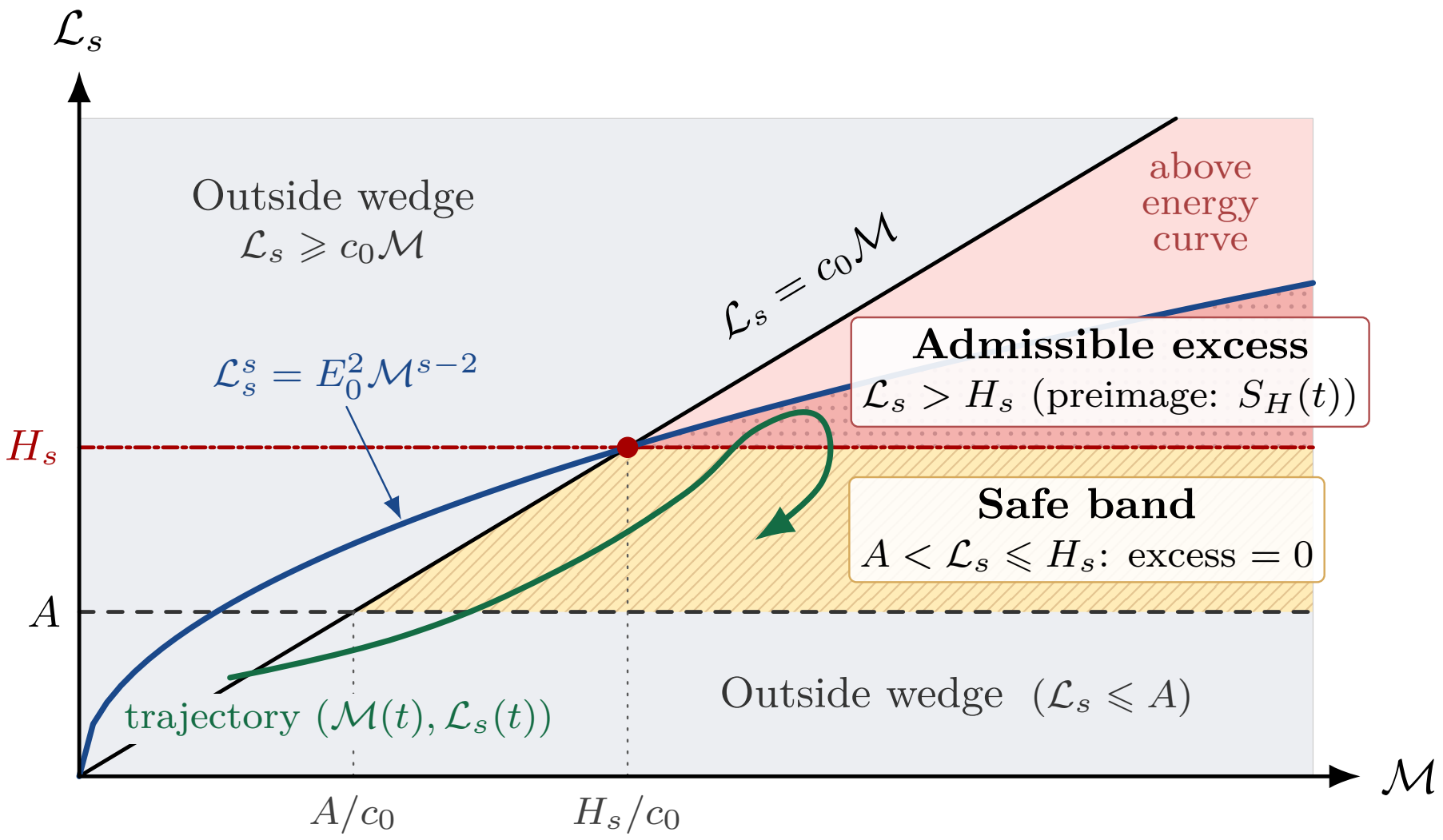
\begin{figure}[htbp]
 \centering
 \resizebox{0.82\textwidth}{!}{
\begin{tikzpicture}[
    >=Latex,
    font=\small,
    line cap=round,
    line join=round
  ]
  \definecolor{outsideFill}{RGB}{236,238,242}
  \definecolor{safeFill}{RGB}{255,236,184}
  \definecolor{safeHatch}{RGB}{200,140,35}
  \definecolor{excessFill}{RGB}{253,222,220}
  \definecolor{admissibleExcessFill}{RGB}{244,178,174}
  \definecolor{curveBlue}{RGB}{26,72,138}
  \definecolor{trajGreen}{RGB}{20,108,68}

  \fill[outsideFill] (0,0) rectangle (9.0,4.8);

  \fill[safeFill] (2.0,1.20) -- (9.0,1.20) -- (9.0,2.40) -- (4.0,2.40) -- cycle;
  \fill[pattern=north east lines, pattern color=safeHatch!50]
    (2.0,1.20) -- (9.0,1.20) -- (9.0,2.40) -- (4.0,2.40) -- cycle;

  \fill[excessFill] (4.0,2.40) -- (9.0,2.40) -- (9.0,4.80) -- (8.0,4.80) -- cycle;

  \fill[admissibleExcessFill]
    (4.0,2.40) -- (9.0,2.40) -- (9.0,3.60)
    -- plot[domain=9.0:4.0, samples=45] (\x, {1.2*sqrt(\x)}) -- cycle;
  \fill[pattern=dots, pattern color=red!55!black!45]
    (4.0,2.40) -- (9.0,2.40) -- (9.0,3.60)
    -- plot[domain=9.0:4.0, samples=45] (\x, {1.2*sqrt(\x)}) -- cycle;

  \draw[gray!40, very thin] (0,4.80) -- (9.0,4.80) -- (9.0,0);

  \draw[thick, black] (0,0) -- (8.0,4.80);
  \node[rotate=31, anchor=south, font=\footnotesize] at (5.45,3.42)
    {$\mathcal L_s = c_0\mathcal M$};

  \draw[thick, dashed, black!80] (0,1.20) -- (9.0,1.20);
  \node[left, font=\footnotesize] at (0,1.20) {$A$};

  \draw[thick, densely dashdotted, red!65!black] (0,2.40) -- (9.0,2.40);
  \node[left, font=\footnotesize, text=red!65!black] at (0,2.40) {$H_s$};

  \draw[thin, dotted, gray!70!black] (2.0,0) -- (2.0,1.20);
  \node[below, font=\scriptsize, text=black!75] at (2.0,0) {$A/c_0$};

  \draw[thin, dotted, gray!70!black] (4.0,0) -- (4.0,2.40);
  \node[below, font=\scriptsize, text=black!75] at (4.0,0) {$H_s/c_0$};

  \draw[very thick, curveBlue, domain=0:9.0, samples=90]
    plot (\x, {1.2*sqrt(\x)});
  \node[font=\scriptsize, text=curveBlue, fill=outsideFill, inner sep=1.5pt] (envlbl)
    at (1.95,2.92) {$\mathcal L_s^s = E_0^2\mathcal M^{s-2}$};
  \draw[thin, curveBlue, ->] (envlbl.south) -- (2.35,1.87);

  \fill[red!65!black] (4.0,2.40) circle (2.2pt);

  \draw[very thick, trajGreen, ->]
    plot[smooth, tension=0.7] coordinates {
      (1.10, 0.72) (2.35, 1.02) (3.45, 1.48) (4.40, 2.05)
      (4.95, 2.54) (5.40, 2.62) (5.42, 2.15) (4.92, 1.72)
    };
  \node[anchor=west, font=\scriptsize, text=trajGreen, fill=outsideFill, inner sep=1.2pt]
    at (0.28,0.42) {trajectory $(\mathcal M(t),\mathcal L_s(t))$};

  \node[font=\footnotesize, align=center, text=black!80] at (1.85,4.05)
    {Outside wedge\\[-1pt]{\scriptsize $\mathcal L_s\ge c_0\mathcal M$}};

  \node[font=\footnotesize, text=black!80] at (6.40,0.58)
    {Outside wedge \;{\scriptsize ($\mathcal L_s\le A$)}};

  \node[font=\footnotesize, align=center, fill=white, fill opacity=0.88, text opacity=1,
        inner sep=2.2pt, rounded corners=1.5pt, draw=safeHatch!75, thin]
    at (7.35,1.80)
    {\textbf{Safe band}\\[-1pt]{\scriptsize $A<\mathcal L_s\le H_s$: excess $=0$}};

  \node[font=\footnotesize, align=center, fill=white, fill opacity=0.90, text opacity=1,
        inner sep=2.2pt, rounded corners=1.5pt, draw=red!55!black!70, thin] (exclbl)
    at (7.52,2.95)
    {\textbf{Admissible excess}\\[-1pt]{\scriptsize $\mathcal L_s>H_s$ (preimage: $S_H(t)$)}};

  \node[font=\scriptsize, align=center, text=red!55!black!75]
    at (8.18,4.20)
    {above\\[-2pt]energy\\[-2pt]curve};

  \draw[thick, ->] (0,0) -- (9.35,0) node[right] {$\mathcal M$};
  \draw[thick, ->] (0,0) -- (0,5.15) node[above] {$\mathcal L_s$};
\end{tikzpicture}}
 \caption{\textbf{Critical wedge and the safe band.} For $H_s>A$, the
 norm-plane critical wedge region $\{(\mathcal M,\mathcal L_s):\mathcal L_s>A,\ \mathcal L_s<c_0\mathcal M\}$
 (the norm-plane image of the functional wedge $\mathcal W_{A,c_0}^{(s)}$)
 contains a safe band $A<\mathcal L_s\le H_s$, in which all three excess
 residuals vanish, although the full wedge residual need not vanish.
 The solid curve $\mathcal L_s^s=E_0^2\mathcal M^{s-2}$ bounds admissible
 trajectory positions and meets the ray $\mathcal L_s=c_0\mathcal M$
 precisely at $(H_s/c_0,H_s)$. Only the portion of an admissible
 trajectory above $H_s$ (whose time preimage is $S_H(t)$) can contribute
 to the excess residuals. The safe band disappears when $H_s=A$.}
 \label{fig:wedge-safe-band}
\end{figure}
\fi

\begin{lemma}[Global interaction decomposition]
\label{lem:global-interaction-decomposition}
For almost every time,
\begin{equation}\label{eq:global-interaction-bound}
 \begin{gathered}
 |i_D|\le\mathcal B_s+R_{s,\mathrm{ex}},\qquad
 (-i_D)_+\le\mathcal B_s+R_{s,-},\\
 0\le R_{s,-}\le R_{s,\mathrm{ex}}
 \le\min\{R_{s,\mathrm{full}},\overline R_s\}.
 \end{gathered}
\end{equation}
Moreover, $S_H(t)\subseteq\mathcal T_{A,c_0}^{(s)}(w_D;t)$
and the three excess residuals admit the following global pointwise
representations:
\begin{align}
 R_{s,\mathrm{ex}}&=[|i_D|-\mathcal B_s]_+,\\
 R_{s,-}&=[-i_D-\mathcal B_s]_+,\\
 \overline R_s
 &=C_{s,d,\mathcal O}U^d[\mathcal L_s^{1-d}-H_s^{1-d}]_+\mathcal G_s.
\end{align}
In particular, all three vanish almost everywhere off $S_H(T)$.
If $H_s=A$, then $S_H(t)=\mathcal T_{A,c_0}^{(s)}(w_D;t)$; otherwise
the wedge band $A<\mathcal L_s\le H_s$ produces no excess over the
chosen level. The full residual need not vanish in this band.
\end{lemma}
\begin{proof}
We first establish the interaction decompositions and the hierarchy
\eqref{eq:global-interaction-bound} for almost every $t\in(0,T)$.
Outside the wedge, Lemma~\ref{lem:wedge-pointwise-interaction} gives
$\mathcal L_s(t)\le H_s$, whence \eqref{eq:closure-pointwise-interaction}
and \eqref{eq:closure-closable-level} imply
$(-i_D(t))_+\le|i_D(t)|\le\mathcal B_s(t)$. Inside the wedge
($\chi_W(t)=1$), the elementary inequality $x\le b+[x-b]_+$ for
$b=\mathcal B_s(t)\ge0$ applied to $x=|i_D(t)|$ and $x=-i_D(t)$ yields
$|i_D|\le\mathcal B_s+R_{s,\mathrm{ex}}$ and
$(-i_D)_+\le\mathcal B_s+R_{s,-}$ (with the case $-i_D\le0$ immediate
since $\mathcal B_s+R_{s,-}\ge0$).

For the ordering of the four residuals, nonnegativity is immediate from
the definitions. First, $-i_D(t)\le|i_D(t)|$ and monotonicity of
$[\cdot]_+$ give
\[
 [-i_D(t)-\mathcal B_s(t)]_+
 \le
 [|i_D(t)|-\mathcal B_s(t)]_+,
\]
and multiplying by $\chi_W(t)\ge0$ yields $R_{s,-}(t)\le R_{s,\mathrm{ex}}(t)$.
Second, since $\mathcal B_s(t)\ge0$, we have
$[|i_D(t)|-\mathcal B_s(t)]_+\le|i_D(t)|$, and multiplying by
$\chi_W(t)$ gives $R_{s,\mathrm{ex}}(t)\le R_{s,\mathrm{full}}(t)$.
Third, by \eqref{eq:closure-pointwise-interaction} and
\eqref{eq:closure-closable-level},
\begin{align*}
 |i_D(t)|-\mathcal B_s(t)
 &\le C_{s,d,\mathcal O}U^d\mathcal L_s(t)^{1-d}\mathcal G_s(t)
      -\mathcal B_s(t)\\
 &=C_{s,d,\mathcal O}U^d\bigl(\mathcal L_s(t)^{1-d}-H_s^{1-d}\bigr)
   \mathcal G_s(t).
\end{align*}
Because the prefactor $C_{s,d,\mathcal O}U^d\mathcal G_s(t)$ is
nonnegative, taking positive parts and multiplying by $\chi_W(t)$
yields $R_{s,\mathrm{ex}}(t)\le\overline R_s(t)$.
This completes the proof of \eqref{eq:global-interaction-bound}. In
general there is no ordering between $R_{s,\mathrm{full}}$ and
$\overline R_s$ (see Propositions~\ref{prop:interacting-wedge}
and~\ref{prop:active-excess}).

We next justify the global pointwise representations (removing $\chi_W$
is a consequence of Lemma~\ref{lem:wedge-pointwise-interaction}, not a
notational convention). Independently of wedge membership,
\eqref{eq:closure-pointwise-interaction} and
\eqref{eq:closure-closable-level} yield the implication
\[
 \mathcal L_s(t)\le H_s
 \quad\Longrightarrow\quad
 |i_D(t)|\le\mathcal B_s(t)
\]
for almost every $t$. Consider two cases:
\begin{itemize}
 \item \emph{Case 1 (outside the wedge, $t\notin\mathcal T_{A,c_0}^{(s)}(w_D;T)$):}
 Lemma~\ref{lem:wedge-pointwise-interaction} implies $\mathcal L_s(t)\le H_s$,
 hence $|i_D(t)|\le\mathcal B_s(t)$ (a.e.), and therefore
 \[
  [|i_D(t)|-\mathcal B_s(t)]_+
  =[-i_D(t)-\mathcal B_s(t)]_+
  =[\mathcal L_s(t)^{1-d}-H_s^{1-d}]_+
  =0.
 \]
 Thus all three excess expressions vanish independently of $\chi_W(t)$.
 \item \emph{Case 2 (inside the wedge, $t\in\mathcal T_{A,c_0}^{(s)}(w_D;T)$):}
 Here $\chi_W(t)=1$, so omitting $\chi_W$ leaves all three formulas
 unchanged.
\end{itemize}
Combining both cases yields the stated global pointwise representations.
No analogous elimination of $\chi_W$ is possible for the full residual
\eqref{eq:closure-full-residual}, because $i_D(t)$ need not vanish
outside the wedge.

Finally, by contraposition of the safe-threshold estimate
\eqref{eq:closure-safe-threshold} of
Lemma~\ref{lem:wedge-pointwise-interaction} (namely,
$\sigma\notin\mathcal T_{A,c_0}^{(s)}(w_D;t)\Rightarrow\mathcal L_s(\sigma)\le H_s$
for $\sigma\in(0,t)$), we obtain the inclusion
$S_H(t)\subseteq\mathcal T_{A,c_0}^{(s)}(w_D;t)$.
By the implication above, all three excess residuals vanish almost
everywhere off $S_H(T)$. If $H_s=A$, every wedge time satisfies
$\mathcal L_s>A=H_s$, so $S_H(t)=\mathcal T_{A,c_0}^{(s)}(w_D;t)$.
When $H_s>A$, the complement of $S_H(t)$ within the wedge is the safe
band $A<\mathcal L_s\le H_s$, on which
$R_{s,\mathrm{ex}}=R_{s,-}=\overline R_s=0$ a.e.\ whereas
$R_{s,\mathrm{full}}$ may remain positive. Conversely, exceeding $H_s$
is only a necessary, not a sufficient, condition for positivity of
$R_{s,\mathrm{ex}}$ or $R_{s,-}$.
\end{proof}

The excess decomposition distinguishes geometric wedge entry from an
actual excess over the chosen closable interaction level. Entering the
wedge does not necessarily produce a positive excess residual. Moreover,
the sign-sensitive residual retains only the potentially adverse
contribution to the energy balance (acting on $i_D$, while in the
localized setting the global balance~\eqref{eq:closure-gamma-balance}
involves $i_g$ and the far-axis remainder is controlled by the data in
Lemma~\ref{lem:closure-base-energy}). Positivity of an excess residual
marks a deficit of this specific estimation mechanism relative to the
chosen level $\mathcal B_s$, not a singularity of the solution.

Geometrically, \ifjde\else
Figure~\ref{fig:wedge-safe-band} \fi depicts the norm-plane narrowing
of the potential excess region in the $(\mathcal M,\mathcal L_s)$
plane: for $H_s>A$, only the portion of an admissible trajectory above
$\mathcal L_s=H_s$ (whose time preimage is $S_H(t)$) can generate
excess. Dynamically, \ifjde
\else Figure~\ref{fig:residual-hierarchy} \fi illustrates the further
progressive narrowing governed by the vorticity norms $\mathcal G_s$
and by the actual magnitude and sign of $i_D(t)$: wedge entry need not
produce positive excess residuals, exceeding $H_s$ need not imply
$R_{s,\mathrm{ex}}>0$, positivity of $R_{s,\mathrm{ex}}$ need not imply
$R_{s,-}>0$, and positivity of any residual is not evidence of a
singularity. In particular, the activity sets $\{R_{s,\mathrm{ex}}>0\}$
and $\{R_{s,-}>0\}$ cannot in general be determined from the norm
coordinates $(\mathcal M,\mathcal L_s)$ alone, as they also depend on
the actual interaction $i_D(t)$.

\ifjde
\else
\begin{figure}[htbp]
 \centering
 \resizebox{0.92\textwidth}{!}{
\begin{tikzpicture}[
    >=Latex,
    font=\small,
    line cap=round,
    line join=round
  ]
  \definecolor{lvl1Fill}{RGB}{255,239,194}
  \definecolor{lvl1Draw}{RGB}{185,130,30}
  \definecolor{lvl2Fill}{RGB}{252,218,210}
  \definecolor{lvl2Draw}{RGB}{185,70,55}
  \definecolor{lvl3Fill}{RGB}{233,222,248}
  \definecolor{lvl3Draw}{RGB}{105,65,155}
  \definecolor{lvl4Fill}{RGB}{206,228,247}
  \definecolor{lvl4Draw}{RGB}{35,95,155}
  \definecolor{lvl5Fill}{RGB}{184,218,198}
  \definecolor{lvl5Draw}{RGB}{22,102,62}

  \draw[fill=lvl1Fill, draw=lvl1Draw, thick, rounded corners=10pt]
    (0,0) rectangle (10.8,6.4);
  \node[anchor=north west, font=\footnotesize] at (0.30,6.22)
    {\textbf{1. Wedge-time set} \quad $\mathcal T_{A,c_0}^{(s)}(w_D;t)$};

  \draw[fill=lvl2Fill, draw=lvl2Draw, thick, dashed, rounded corners=9pt]
    (0.42,0.32) rectangle (10.38,5.48);
  \node[anchor=north west, font=\footnotesize] at (0.70,5.30)
    {\textbf{2. Safe-threshold exceedance set} \quad $S_H(t)=\{\mathcal L_s>H_s\}$};

  \draw[fill=lvl3Fill, draw=lvl3Draw, thick, dashdotted, rounded corners=8pt]
    (0.84,0.64) rectangle (9.96,4.52);
  \node[anchor=north west, font=\footnotesize] at (1.12,4.34)
    {\textbf{3. Explicit majorant activity set} \quad $\{\overline R_s>0\}$};

  \draw[fill=lvl4Fill, draw=lvl4Draw, thick, densely dotted, rounded corners=7pt]
    (1.26,0.96) rectangle (9.54,3.56);
  \node[anchor=north west, font=\footnotesize] at (1.54,3.38)
    {\textbf{4. Exact excess activity set} \quad $\{R_{s,\mathrm{ex}}>0\}$};

  \draw[fill=lvl5Fill, draw=lvl5Draw, very thick, rounded corners=6pt]
    (1.68,1.28) rectangle (9.12,2.56);
  \node[anchor=center, font=\footnotesize, align=center] at (5.40,1.92)
    {\textbf{5. Adverse-sign excess activity set}\\[1pt]
     $\{R_{s,-}>0\}$};

  \draw[thick, black!70] (11.02,6.25) -- (11.20,6.25) -- (11.20,4.64) -- (11.02,4.64);
  \node[right, font=\scriptsize, align=left, text=black!80] at (11.28,5.44)
    {Norm-plane\\geometry\\$(\mathcal M,\mathcal L_s)$};

  \draw[thick, black!55] (11.02,4.48) -- (11.20,4.48) -- (11.20,3.66) -- (11.02,3.66);
  \node[right, font=\scriptsize, align=left, text=black!80] at (11.28,4.07)
    {Also $\mathcal G_s>0$};

  \draw[thick, black!70] (11.02,3.52) -- (11.20,3.52) -- (11.20,1.28) -- (11.02,1.28);
  \node[right, font=\scriptsize, align=left, text=black!80] at (11.28,2.40)
    {Actual\\interaction\\$i_D(t)$ \& sign};

  \node[draw=black!50, fill=gray!6, rounded corners=4pt, inner sep=5pt,
        anchor=north, font=\footnotesize, align=center]
    at (5.40,-0.32)
    {\textbf{Pointwise residual hierarchy} (a.e.\ on $(0,t)$): \quad
     $0 \le R_{s,-} \le R_{s,\mathrm{ex}} \le \min\{R_{s,\mathrm{full}},\,\overline R_s\}$\\[2pt]
     {\scriptsize\emph{No general ordering holds between $R_{s,\mathrm{full}}$ and $\overline R_s$;
     all set inclusions on $(0,t)$ hold up to null sets and need not be strict.}}};
\end{tikzpicture}}
 \caption{\textbf{Hierarchy of residual activity sets.} The excess
 decomposition progressively restricts the potentially adverse
 contribution, from geometric wedge occupancy to threshold exceedance,
 activity of the explicit majorant, actual excess over the chosen
 closable level, and finally excess with the adverse sign. All
 inclusions are understood up to null sets and need not be strict.
 The diagram is schematic and does not represent the relative measures
 of the sets.}
 \label{fig:residual-hierarchy}
\end{figure}
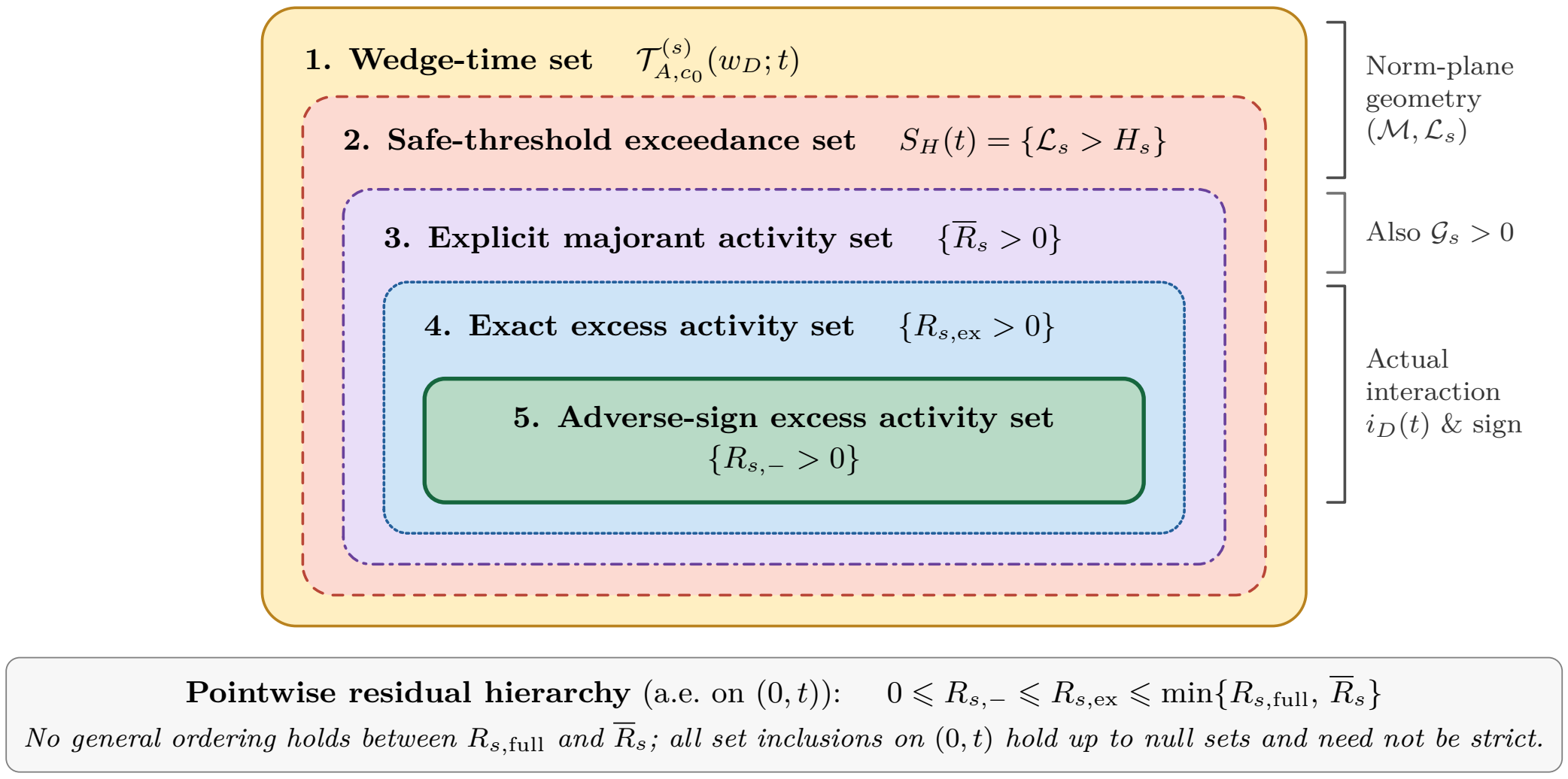
\fi

\paragraph{Relation to the companion cylindrical analysis \cite{GZCylinderWedge}.}
In the cylindrical formulation of \cite{GZCylinderWedge} (referring to
arXiv:2511.05098v3, Eqs.~(3.6)--(3.9), with basic velocity-energy bound
$D_1$, swirl bound $D_2$, and the vorticity product in Eq.~(3.8)
corresponding here respectively to $E_0$, $U$, and $\mathcal G_s$), a
safe data-dependent threshold $D_{s,A,c_0}$ (Eq.~(3.7)) bounds
$L_s(t)=\|v_\varphi(t)\|_{L^s(\Omega)}$ outside the critical wedge
$W_{A,c_0}$, while the norm-majorized wedge residual
$E_{W,s}(t)=\chi_{W_{A,c_0}}(t)R_s^I(t)$ (Eqs.~(3.8)--(3.9), with
$R_s^I(t)$ carrying the positive-part factor
$[L_s(t)^{1-d}-D_{s,A,c_0}^{1-d}]_+$) has the structure of our explicit
excess majorant $\overline R_s$ (with $D_{s,A,c_0}$ replaced here by
the purely pointwise interpolation threshold $H_s$).
Moreover, the redundancy of the wedge characteristic function for this
norm-majorized residual is already implicit in Eqs.~(3.7)--(3.9) of
\cite{GZCylinderWedge}: outside $W_{A,c_0}$, the safe-threshold estimate
$L_s(t)\le D_{s,A,c_0}$ forces the positive-part factor in Eq.~(3.8) to
vanish, so $R_s^I(t)=0$, whereas inside $W_{A,c_0}$ one has
$\chi_{W_{A,c_0}}(t)=1$; consequently, $E_{W,s}(t)=R_s^I(t)$ for almost
every time. Thus neither the safe threshold, nor the existence of a safe
band inside the critical wedge, nor this intrinsic localization property
(indicator redundancy) for the explicit norm-majorized residual is
claimed here as an independent new result relative to
\cite{GZCylinderWedge}.

Relative specifically to \cite{GZCylinderWedge} (without claiming
priority across the broader literature), the contribution of the present
work is to develop this earlier construction into a systematic four-term
hierarchy of full, exact excess, explicit majorant, and sign-sensitive
residuals ($R_{s,\mathrm{full}},R_{s,\mathrm{ex}},\overline R_s,R_{s,-}$),
to establish explicit global pointwise representations for all three
excess residuals together with their nested activity sets, and to
exploit their intrinsic localization within $S_H(t)$ for quantitative
occupation-time estimates (via $\tau_H(t)$) and Besov-tail diagnostics.
In the subsequent PDE closure
(Sections~\ref{subsec:quantitative-wedge-closure}--\ref{subsec:pde-occupation}),
these tools are combined with direct amplitude-free order reductions,
sign-sensitive prefix compensation in the quantitative logarithmic
energy bound, explicit trajectories separating geometric wedge
occupation from active excess, and a unified treatment of both the
bounded cylinder and the localized whole-space Cauchy problem in
$\mathbb R^3$.

Because the global representations imply vanishing almost everywhere
off $S_H(T)$, Proposition~\ref{prop:occupation-control-residual} below
controls the time integral of any
$R\in\{R_{s,\mathrm{ex}},R_{s,-},\overline R_s\}$ through the
superlevel occupation $\tau_H(t)$ rather than the full wedge occupation,
namely
\[
 \int_0^t R(\sigma)\,d\sigma
 \le
 \|R\|_{L^p(0,t)}\,\tau_H(t)^{1-1/p},
\]
under its $L^p$ integrability hypothesis; bounding $\tau_H(t)$ alone is
nevertheless insufficient to close the energy estimates without
independent control of $\|R\|_{L^p(0,t)}$.

\paragraph{Occupation control common to both settings.}

The following observation applies to every nonnegative residual density
supported on the appropriate wedge-time set.

\begin{proposition}[Occupation control of wedge-supported residuals]
\label{prop:occupation-control-residual}
Let $D\in\{\Omega,\mathrm{loc}\}$, let $p\in(1,\infty]$, and let
$\mathfrak R\in L^p(0,T)$ be nonnegative and satisfy
\begin{equation}
\label{eq:residual-support}
  \mathfrak R(t)=0
  \quad\text{for a.e. }t\notin
  \mathcal T_{A,c_0}^{(s)}(w_D;T).
\end{equation}
Set
\[
  \theta_p:=1-\frac1p,
\]
with the convention $\theta_\infty=1$.  Then, for every $t\in(0,T)$,
\begin{equation}
\label{eq:occupation-control-residual}
  \int_0^t\mathfrak R(\tau)\,d\tau
  \leq
  \lVert\mathfrak R\rVert_{L^p(0,t)}
  \bigl(\tau_{A,c_0}^{(s)}(w_D;t)\bigr)^{\theta_p}.
\end{equation}
For $\mathfrak R=R_{s,-},R_{s,\mathrm{ex}}$ or
$\overline R_s$, one may replace the occupation factor by
$(\tau_H(t))^{\theta_p}$. For any $q>0$,
\[
 \tau_H(t)\le H_s^{-q}\|\mathcal L_s\|_{L^q(0,t)}^q.
\]
\end{proposition}

\begin{proof}
The integral is supported on
$\mathcal T_{A,c_0}^{(s)}(w_D;t)$.  The conclusion is therefore an immediate
consequence of H\"older's inequality. For the three excess densities,
Lemma~\ref{lem:global-interaction-decomposition} gives the sharper
time set $S_H(t)$; Chebyshev's inequality gives its displayed bound.
\end{proof}

Restoring the geometry superscript to compare both settings explicitly,
the proposition applies to
\[
  \mathfrak R_\Omega\in
  \left\{
    R_{s,\mathrm{full}}^\Omega,
    R_{s,\mathrm{ex}}^\Omega,
    R_{s,-}^\Omega,
    \overline R_s^\Omega
  \right\}
\]
in the bounded cylinder, and to
\[
  \mathfrak R_{\mathrm{loc}}\in
  \left\{
    R_{s,\mathrm{full}}^{\mathrm{loc}},
    R_{s,\mathrm{ex}}^{\mathrm{loc}},
    R_{s,-}^{\mathrm{loc}},
    \overline R_s^{\mathrm{loc}}
  \right\}
\]
in the whole-space problem.

Combining the proposition with the amplitude estimate from
Corollaries~\ref{cor:wholespace-occupation} and~\ref{cor:cylinder-occupation} gives, for every $q\in(0,\infty)$,
\begin{equation}
\label{eq:residual-amplitude-control}
  \int_0^t\mathfrak R(\tau)\,d\tau
  \le
  \lVert\mathfrak R\rVert_{L^p(0,t)}
  \left(\frac{c_0}{A}\right)^{q\theta_p}
  \lVert \mathcal M\rVert_{L^q(0,t)}^{q\theta_p}.
\end{equation}
Likewise, if $\mathcal I_{\alpha,s}(w_D(\cdot))\in L^q(0,T)$, then
\begin{equation}
\label{eq:residual-indicator-control}
  \int_0^t\mathfrak R(\tau)\,d\tau
  \le
  \lVert\mathfrak R\rVert_{L^p(0,t)}
  A^{-q\theta_p}c_0^{\alpha s q\theta_p/3}
  \lVert \mathcal I_{\alpha,s}(w_D(\cdot))\rVert_{L^q(0,t)}^{q\theta_p}.
\end{equation}

\begin{remark}[What occupation time does and does not control]
The occupation time bounds from above the measure of the set where a wedge
residual is nonzero (up to null sets), not necessarily the measure of its closed topological support; it need not equal that measure.  It does not by itself control the magnitude of the residual
density.  A small wedge-time set becomes effective in the conditional
energy estimate only when it is combined with an independent $L^p$ bound
on the full residual, an exact or signed excess residual, or an explicit upper
envelope. The smaller occupation factor $(\tau_H(t))^{\theta_p}$,
where $\theta_p=1-1/p$, available for the three excess
densities, does not imply monotonic improvement of the
final energy constant when $H_s$ is changed, since that
constant also depends on the closable level through
\eqref{eq:closure-closable-level},
\eqref{eq:closure-separated-closable}, and
\eqref{eq:closure-gamma-compensated}.
\end{remark}

\begin{remark}[Avoidance versus vanishing excess]
Avoidance of the wedge implies that all wedge-supported residuals vanish.
The converse depends on the formulation.  The exact excess residual may
vanish even when the trajectory enters the wedge, provided that the actual
interaction remains below the closable level.  Hence wedge avoidance is a
sufficient, but not necessary, condition for the sharpened residual-free
estimate.  This distinction is invisible in the full residual formulation
and is the principal conceptual gain of the excess decomposition.
\end{remark}

\subsection{Quantitative energy closure via the excess residual}
\label{subsec:quantitative-wedge-closure}

We now prove a quantitative conditional a priori estimate for the actual
axisymmetric system in both geometries. The main simplification is a
direct order reduction for the rescaled radial vorticity. It avoids the
additional amplitude factor in the order-reduction step used in the
companion analyses \cite{GZCylinderWedge,GZCauchyWedge}. In the whole
space we estimate the global energy while localizing only the interaction,
so no energy inequality for the truncated vorticity equations is assumed.

Recall from Section~\ref{subsec:main-results} the global vorticity
energy and global amplitudes
\begin{equation}\label{eq:closure-global-energy}
 X(t)=\bigl(\|\Phi\|_{V(Q_t)}^2+\|\Gamma\|_{V(Q_t)}^2\bigr)^{1/2},
 \qquad
 M_g(\tau)=\|w(\tau)\|_{L^\infty(\mathcal O)},
 \qquad
 M_*(t)=\|w\|_{L^\infty(Q_t)},
\end{equation}
and, to retain the asymmetry of the two equations, set
\[
 Y(t)=1+\|\Gamma\|_{V(Q_t)},\qquad Z(t)=1+\|\Phi\|_{V(Q_t)}.
\]
Thus in the localized case $X$ controls the localized energy as well,
since the cutoffs are fixed and smooth. In particular $M_*$ is not the
supremum of the localized amplitude $\mathcal M^{\mathrm{loc}}$. All constants below may depend
on the data in \eqref{eq:closure-data}--\eqref{eq:closure-forcing-data}
and the fixed parameters, but not on $X$ or $M_*$.

\begin{lemma}[Pointwise and integrated control of the closable level]
\label{lem:closable-absorption}
With $e_D=\|\Phi_D\|_2^2+\|\Gamma_D\|_2^2$ and
$y_D=\nu(\|\nabla\Phi_D\|_2^2+\|\nabla\Gamma_D\|_2^2)$, for every
$\kappa>0$ one has
\begin{equation}\label{eq:closable-absorption}
 \mathcal B_s(t)\le\kappa y_D(t)+C_\kappa e_D(t).
\end{equation}
Moreover, in both geometries,
\begin{align}
 \|\Phi_D\|_{L^2(Q_t)}^2
 &\le E_1\|\partial_z\Phi_D\|_{L^2(Q_t)}\le E_1 X(t),
 \label{eq:closure-direct-reduction}\\
 \|\Gamma_D\|_{L^2(Q_t)}^2
 &\le \sqrt2 E_1\|\partial_r\Gamma_D\|_{L^2(Q_t)},\notag\\
 \int_0^t\mathcal B_s(\tau)\,d\tau&\le C X(t)^{2-\alpha_0},
 \label{eq:closure-integrated-closable}\\
 \int_0^t\mathcal B_s(\tau)\,d\tau&\le C (Z(t)Y(t))^{1-\alpha_0/2}.
 \label{eq:closure-separated-closable}
\end{align}
\end{lemma}
\begin{proof}
By the arithmetic-geometric mean inequality,
$\mathcal G_s\le\tfrac12\nu^{-(1-\alpha_0)}e_D^{\alpha_0}y_D^{1-\alpha_0}$.
Young's inequality with conjugate exponents $1/(1-\alpha_0)$ and
$1/\alpha_0$ gives \eqref{eq:closable-absorption}. The lower-order
energy $e_D$ cannot be replaced by a data-dependent constant on the
basis of the velocity energy alone.

In the cylinder take $\zeta=1$ in the following identity. The relation
$\Phi_D=-\partial_z(\zeta w/r)$, with a radial $\zeta$ in the localized
case, gives by integration by parts in $z$,
\[
 \|\Phi_D\|_{L^2(Q_t)}^2
 =\int_0^t\int_{\mathcal O}(\zeta w/r)\partial_z\Phi_D\,dx\,d\tau.
\]
The boundary term vanishes because $\Phi=0$ on the cylinder caps, or by
decay in the whole space. No integration by parts across the axis is
needed. Cauchy--Schwarz and \eqref{eq:closure-weighted-energy} imply
\eqref{eq:closure-direct-reduction}, using
$\partial_z\Phi_D=\zeta\partial_z\Phi$. This identity is the direct
order-reduction step: its right-hand side does not contain $M_*$.
For $g=\Gamma_D$ integrate the identity
$\operatorname{div}(x_1,x_2,0)=2$ against $g^2$, at each time:
\[
 \|g\|_2^2=-\int rg\,g_r\,dx\le\|rg\|_2\|g_r\|_2 .
\]
The side trace (or compact radial support) eliminates the radial
boundary term; the caps contribute zero and the axis term vanishes
by the factor $r^2$. Since $r\Gamma_D=\zeta\omega_\varphi$,
\eqref{eq:closure-weighted-energy} and Cauchy--Schwarz in time give
the additional reduction for $\Gamma_D$.

H\"older in time with exponents $2/\alpha_0,2/\alpha_0,
2/(1-\alpha_0),2/(1-\alpha_0)$ yields
\begin{align*}
 \int_0^t\mathcal G_s\,d\tau
 &\le \|\Phi_D\|_{L^2(Q_t)}^{\alpha_0}
       \|\Gamma_D\|_{L^2(Q_t)}^{\alpha_0}
       \|\nabla\Phi_D\|_{L^2(Q_t)}^{1-\alpha_0}
       \|\nabla\Gamma_D\|_{L^2(Q_t)}^{1-\alpha_0}\\
 &\le (E_1 X)^{\alpha_0/2}(C E_1 X)^{\alpha_0/2}(C X)^{2(1-\alpha_0)}
 \le C X^{2-\alpha_0}.
\end{align*}
For the gradient of a localized quantity use
\[
 \|\nabla(\zeta g)\|_{L^2(Q_t)}\le\|\nabla g\|_{L^2(Q_t)}
 +\|\nabla\zeta\|_\infty\sqrt T\|g\|_{L^\infty_tL^2_x}.
\]
The same computation can retain the two energies separately.
The direct identity gives $\|\Phi_D\|_{L^2(Q_t)}^2\le E_1Z$;
the remaining factors are bounded by $(C E_1Y)^{1/2}$, $CZ$ and $CY$,
respectively. Hence
\[
 \int_0^t\mathcal G_s\,d\tau
 \le (E_1 Z)^{\alpha_0/2}(C E_1Y)^{\alpha_0/2}
       (CZ)^{1-\alpha_0}(CY)^{1-\alpha_0}
 \le C (ZY)^{1-\alpha_0/2}.
\]
Multiplication by the fixed coefficient of $\mathcal G_s$ proves
\eqref{eq:closure-integrated-closable} and
\eqref{eq:closure-separated-closable}.
\end{proof}

\paragraph{Elliptic estimate and amplitude control.}
Incompressibility gives $v_{z,z}=-2h-rh_r$ with $h=v_r/r$.
Differentiating $\Gamma=(v_{r,z}-v_{z,r})/r$ in $z$ gives
\begin{equation}\label{eq:closure-h-elliptic}
 \Gamma_z=\Delta h+2r^{-1}h_r.
\end{equation}
In the cylinder $h=0$ and $h_z=0$ on the side, and $h_z=0$ on the
caps (by $v_z=\omega_\varphi=0$ there). Smoothness at the axis gives
$h_r(0,z)=0$; no condition $h(0,z)=0$ is imposed.
Related whole-space bounds on the radial and axial derivatives of $h$
in terms of $\Gamma$ and $\Gamma_z$ are established in
\cite[Lemma~2.3, Eqs.~(2.4)--(2.5), arXiv:1505.00905]{ChenFangZhang2015}.
For the present mixed cylinder boundary conditions, the following
direct argument keeps the boundary terms and controls the
Cartesian Hessian. We use this estimate as an ingredient of the
integrated energy closure, not as a new whole-space regularity criterion.

\begin{lemma}[Direct elliptic estimate for the meridional velocity]
\label{lem:closure-meridional-elliptic}
With $D^2h$ denoting the Cartesian Hessian, in both physical domains
\begin{equation}\label{eq:closure-hessian}
 \|D^2h\|_2^2+4\|h_r/r\|_2^2\le\|\Gamma_z\|_2^2,
 \qquad \|h\|_\infty\le C\|h\|_2^{1/4}\|D^2h\|_2^{3/4}.
\end{equation}
\end{lemma}
\begin{proof}
Expanding the square of \eqref{eq:closure-h-elliptic} gives
\[
 \|\Gamma_z\|_2^2=\|\Delta h\|_2^2+4\|h_r/r\|_2^2
                      +4\int_{\mathcal O}\Delta h\,h_r/r\,dx.
\]
In cylinder coordinates, the last integral divided by $2\pi$ is
\begin{align*}
 \int (h_{rr}+r^{-1}h_r+h_{zz})h_r\,dr\,dz
 &=\tfrac12\int h_r(R,z)^2\,dz+\int h_r^2/r\,dr\,dz\\
 &\quad+\tfrac12\int h_z(0,z)^2\,dz\ge0.
\end{align*}
The last term follows by integrating the $h_{zz}$ term first in $z$
and then in $r$; $h_z=0$ on the side and caps. In the whole space the
term at $R$ is replaced by zero under the decay assumptions.
For an axisymmetric scalar,
$|D^2h|^2=h_{rr}^2+(h_r/r)^2+2h_{rz}^2+h_{zz}^2$. Expansion of
$\|\Delta h\|_2^2$ shows, on the cylinder, that
\[
 \|\Delta h\|_2^2=\|D^2h\|_2^2+2\pi\int_{-a}^a h_r(R,z)^2\,dz.
\]
Indeed, the mixed radial--axial integral
$\int(h_{rr}+r^{-1}h_r)h_{zz}r\,dr\,dz$ equals
$\int h_{rz}^2r\,dr\,dz$ by the same boundary conditions.
In the whole space $\|\Delta h\|_2^2=\|D^2h\|_2^2$ by Plancherel.
This proves the first inequality of \eqref{eq:closure-hessian}.

The second is the Gagliardo--Nirenberg inequality in $\mathbb R^3$.
On the cylinder $\Omega=B_R\times(-a,a)$ we construct a bounded
extension $\hat h\in H^2(\mathbb R^3)$ in two steps to handle the
cylinder edges $\{r=R,\,z=\pm a\}$ directly. First, since $h_z=0$ on
the caps $z=\pm a$, even reflection across $z=\pm a$ followed by
multiplication by a fixed smooth axial cutoff $\eta(z)$ equal to $1$ on
$[-a,a]$ and supported in $(-2a,2a)$ produces an axisymmetric extension
$\tilde h\in H^2(B_R\times\mathbb R)$ with zero trace on $r=R$,
removing the edges. Second, extending $\tilde h$ radially across the
smooth lateral boundary $r=R$ by Hestenes's $C^1$-matching reflection
$r\mapsto 3\tilde h(2R-r,z)-2\tilde h(3R-2r,z)$ on $(R,5R/4)$ (which
evaluates $\tilde h$ only on $[R/2,R]$, strictly away from the axis)
multiplied by a fixed smooth radial cutoff $\psi(r)$ equal to $1$ near
$r=R$ and vanishing for $r\ge 5R/4$ yields $\hat h\in H^2(\mathbb R^3)$
satisfying $\|\hat h\|_{L^2(\mathbb R^3)}\le C(R,a)\|h\|_{L^2(\Omega)}$
and $\|\hat h\|_{H^2(\mathbb R^3)}\le C(R,a)\|h\|_{H^2(\Omega)}$.
Applying the whole-space Gagliardo--Nirenberg inequality to $\hat h$
gives $\|h\|_\infty\le C(R,a)\|h\|_2^{1/4}\|h\|_{H^2(\Omega)}^{3/4}$.
To eliminate the lower-order terms, the lateral zero trace gives the
two-dimensional Poincar\'e inequality
$\|h\|_2\le C_P(R)\|\nabla h\|_2$ on each disk slice (integrated over
$z\in(-a,a)$), while integration by parts using $h=0$ on $S_1$ and
$h_z=0$ on $S_2$ yields
$\|\nabla h\|_2^2=-\int_\Omega h\Delta h\,dx\le\|h\|_2\|\Delta h\|_2$,
hence $\|\nabla h\|_2\le C_P(R)\|\Delta h\|_2$ and
$\|h\|_2\le C_P(R)^2\|\Delta h\|_2$. Since $|\Delta h|\le\sqrt3|D^2h|$,
it follows that $\|h\|_{H^2(\Omega)}\le C(R)\|D^2h\|_2$, proving the
stated inequality with $C=C(R,a)$.
\end{proof}

\begin{lemma}[Global angular amplitude]
\label{lem:closure-amplitude}
In both geometries,
\begin{equation}\label{eq:closure-amplitude}
 M_*(t)\le C(\data)Y(t)^{3/4}.
\end{equation}
\end{lemma}
\begin{proof}
Multiplication of the azimuthal velocity equation by $2w$ gives
\[
 (\partial_t+v'\cdot\nabla-\nu\Delta)w^2
   +2\nu|\nabla w|^2+2\nu w^2/r^2=-2hw^2+2f_\varphi w.
\]
Writing $h_-:=\max\{-h,0\}$, so that $-2hw^2\le 2h_-w^2$, and using
Young's inequality together with $|u|\le U$,
\[
 -2hw^2\le 2h_-w^2\le\nu w^2/r^2+\nu^{-1}U^2h_-^2,
\]
as well as $2|f_\varphi w|\le2U|f_\varphi/r|$, and setting
$C_0(t):=\|w(0)\|_\infty^2+2U\int_0^t\|f_\varphi(\tau)/r\|_\infty\,d\tau$,
the maximum principle yields
\begin{equation}\label{eq:closure-amplitude-square}
 M_*^2(t)\le C_0(t)
 +\frac{U^2}{\nu}\int_0^t\|h_-(\tau)\|_\infty^2\,d\tau .
\end{equation}
Here $w^2$ vanishes on the side and has zero normal derivative on the
caps; it is smooth at the axis. In the whole space, compare $w^2$ with
the time-dependent bound on the right of
\eqref{eq:closure-amplitude-square} plus the barrier $B_\varepsilon$
used above, now for the operator
$\partial_\tau+v'\cdot\nabla-\nu\Delta$ (the same computation has
$-6\nu$ instead of $-2\nu$, and take $K>\|v'\|_{L^\infty(Q_t)}+6\nu$).
Boundedness on compact time intervals justifies comparison at infinity
and $\varepsilon\downarrow0$. Since $0\le\|h_-(\tau)\|_\infty
\le\|h(\tau)\|_\infty$, the time primitive on the right of
\eqref{eq:closure-amplitude-square} is absolutely continuous and is
handled by the maximum argument for the swirl bound above. Using
\eqref{eq:closure-hessian}, H\"older in time with exponents $4,4/3$,
and \eqref{eq:closure-weighted-energy},
\[
 \int_0^t\|h_-(\tau)\|_\infty^2\,d\tau
 \le\int_0^t\|h(\tau)\|_\infty^2\,d\tau
 \le C\|h\|_{L^2(Q_t)}^{1/2}\|D^2h\|_{L^2(Q_t)}^{3/2}
 \le C E_1^{1/2}\|\Gamma\|_{V(Q_t)}^{3/2}.
\]
Substitution into \eqref{eq:closure-amplitude-square} and taking the
square root prove \eqref{eq:closure-amplitude}.
\end{proof}

\paragraph{Radial compression and wedge entry.}
Along particle trajectories away from the axis,
$h=v_r/r=D_t\log r$ (with $D_t=\partial_t+v'\cdot\nabla$) measures the
relative rate of radial expansion ($h>0$) or compression ($h<0$).
Estimate~\eqref{eq:closure-amplitude-square} isolates the one-sided
geometric mechanism behind angular-amplitude growth: radial expansion
damps $w^2$, whereas only radial compression ($h_->0$) can amplify
$M_*(t)$ above the data--forcing level $C_0(t)^{1/2}$. Since entry into
the critical wedge $\mathcal T_{A,c_0}^{(s)}(w_D;t)$ requires
$\mathcal M(\tau)>A/c_0$ and $\mathcal M(\tau)\le M_*(t)$ in both
geometries, the bound~\eqref{eq:closure-amplitude-square} yields the
sufficient non-entry condition
\[
 C_0(t)+\frac{U^2}{\nu}\int_0^t\|h_-(\tau)\|_\infty^2\,d\tau
 \le \frac{A^2}{c_0^2}
 \quad\Longrightarrow\quad
 \mathcal T_{A,c_0}^{(s)}(w_D;t)=\varnothing .
\]
This condition does not unconditionally exclude wedge entry, however,
since controlling the radial-compression integral via
Lemma~\ref{lem:closure-meridional-elliptic} still depends on the
unknown $\Gamma$-energy $\|\Gamma\|_{V(Q_t)}$ rather than on the basic
data alone.

\paragraph{The coupled energy inequality.}
Recall from~\eqref{eq:closure-interactions} the global interaction
$i_g(t)=\int_{\mathcal O}(w/r)\Phi\Gamma\,dx$ and its geometry-selected
counterpart $i_D(t)$. The equations for $\Phi$ and $\Gamma$ in
Section~\ref{sec:origin} have respective source terms
$(\omega_r\partial_r+\omega_z\partial_z)h+F_r/r$ and
$-2(w/r)\Phi+F_\varphi/r$.
The stretching term in the first energy balance is
\begin{equation}\label{eq:closure-stretch-identity}
 J=\int_{\mathcal O}(\omega_r h_r+\omega_z h_z)\Phi\,dx
   =\int_{\mathcal O}w(h_r\Phi_z-h_z\Phi_r)\,dx.
\end{equation}
Indeed $\omega_r=-w_z$ and $\omega_z=(rw)_r/r$; integrating the first
term in $z$ and the second in $r$ cancels the mixed derivatives of $h$.
Physical boundary terms vanish by $\Phi=0$, $w=0$ on the side, and the
axis term vanishes since $rw=O(r^2)$.

For any fixed $0<\delta<1$, the first term of
\eqref{eq:closure-stretch-identity} has modulus at most
\[
 U\|h_r/r\|_2\|\nabla\Phi\|_2.
\]
For the second use
$|w|\le U^{1-\delta}M_g(\tau)^\delta r^{-1+\delta}$, where
$M_g(\tau)=\|w(\tau)\|_{L^\infty(\mathcal O)}$ is the instantaneous global
amplitude (distinct from $\mathcal M(\tau)$ when $D=\mathrm{loc}$). In the cylinder put $g=h_z$,
so that $g(R,z)=0$. Integration by parts gives the weighted Hardy estimate:
\begin{align*}
 I_z:=\int_0^R |g|^2r^{2\delta-1}\,dr
 &=-\frac1\delta\int_0^R gg_r r^{2\delta}\,dr\\
 &\le \frac{I_z^{1/2}}{\delta}
                 \left(\int_0^R |g_r|^2r^{2\delta+1}\,dr\right)^{1/2}.
\end{align*}
Thus $\|r^{-1+\delta}h_z\|_2\le R^\delta\|h_{rz}\|_2/\delta$.
In the whole space apply the same bound to $\chi(r)h_z$ with a fixed
radial $\chi=1$ on $r\le1$ and $\chi=0$ on $r\ge2$. On $r\ge1$
the weight is bounded. Consequently
\[
 \|r^{-1+\delta}h_z\|_2\le C_\delta(\|h_{rz}\|_2+\|h_z\|_2)
 \le C_\delta(\|D^2h\|_2+\|h\|_2),
\]
using ordinary $L^2$ interpolation. By \eqref{eq:closure-hessian},
these estimates yield in both cases
\begin{equation}\label{eq:closure-stretch-bound}
 |J|\le C_\delta(\data)(1+M_g(\tau)^\delta)
          (\|\nabla\Gamma\|_2+\|h\|_2)\|\nabla\Phi\|_2.
\end{equation}
The constants need not remain bounded as $\delta\downarrow0$.

\begin{lemma}[Global energy controlled by the localized interaction]
\label{lem:closure-base-energy}
Under the stated assumptions, for each fixed $0<\delta<1$,
\begin{equation}\label{eq:ns-energy-inequality}
 X(t)^2\le C_\delta(\data)(1+M_*(t)^{2\delta})
                   \left(1+\int_0^t(-i_D(\tau))_+\,d\tau\right).
\end{equation}
More precisely, the two balances imply the asymmetric estimates
\begin{align}
 Y(t)^2&\le C(\data)\left(1+\int_0^t(-i_D(\tau))_+\,d\tau\right),
 \label{eq:closure-gamma-energy}\\
 Z(t)^2&\le C_\delta(\data)(1+M_*(t)^{2\delta})Y(t)^2.
 \label{eq:closure-phi-energy}
\end{align}
In particular one may replace $(-i_D)_+$ by $|i_D|$.
\end{lemma}
\begin{proof}
For $g=\Phi,\Gamma$, transport cancels by incompressibility and no
normal velocity (or decay). The singular diffusion has the nonnegative
axis contribution
\[
 -\int_{\mathcal O}(\Delta+2r^{-1}\partial_r)g\,g\,dx
 =\|\nabla g\|_2^2+2\pi\int g(0,z)^2\,dz.
\]
This follows by integrating $-4\pi\int g_rg\,dr\,dz$ in $r$,
using $g=0$ on the cylinder side or decay. The axial integral is over
$(-a,a)$ or $\mathbb R$, respectively. By Sobolev and Young,
$|\int (F_j/r)g\,dx|\le(\nu/4)\|\nabla g\|_2^2
+C_\nu\|F_j/r\|_{6/5}^2$ (with the domain Sobolev constant included).
First test the $\Gamma$ equation by $\Gamma$ to obtain
\[
 \tfrac12\frac{d}{d\tau}\|\Gamma\|_2^2
 +\tfrac\nu2\|\nabla\Gamma\|_2^2
 \le -2i_g(\tau)+C_\nu\|F_\varphi/r\|_{6/5}^2.
\]
Integrate to every $b\le t$, retaining the sign:
\begin{equation}\label{eq:closure-gamma-balance}
 \tfrac12\|\Gamma(b)\|_2^2+\tfrac\nu2\int_0^b\|\nabla\Gamma\|_2^2\,d\tau
 \le C(\data)+2\int_0^b(-i_g(\tau))\,d\tau .
\end{equation}
Taking the supremum of the first term in \eqref{eq:closure-gamma-balance}
over $b\in[0,t]$ and setting $b=t$
for the second term bounds $Y(t)^2$ by a constant times
$1+\sup_{0\le b\le t}\int_0^b(-i_g(\tau))\,d\tau$.
In particular this gives the bound with $\int_0^t(-i_g)_+$.
Then test the $\Phi$ equation by $\Phi$, using
\eqref{eq:closure-stretch-bound} and Young to obtain
\[
 \tfrac12\frac{d}{d\tau}\|\Phi\|_2^2+\tfrac\nu2\|\nabla\Phi\|_2^2
 \le C_\delta(1+M_g(\tau)^{2\delta})(\|\nabla\Gamma\|_2^2+\|h\|_2^2)
       +C_\nu\|F_r/r\|_{6/5}^2.
\]
Taking the time supremum and integrating the dissipation, then
using \eqref{eq:closure-weighted-energy} and the initial and forcing
norms, gives \eqref{eq:closure-phi-energy} directly. In particular
this bound does not require replacing the $\Gamma$ energy by the
combined energy $X$. Combining the two estimates would give
\eqref{eq:ns-energy-inequality} with $i_g$ in place of $i_D$.

In the cylinder $i_g=i_D$. In the whole space the difference is only
the far-axis interaction, where $r\ge r_0$. Thus
\begin{align*}
 \int_0^t|i_g-i_D|\,d\tau
 &\le \frac{U}{2r_0^2}\int_0^t\int_{r\ge r_0}(\Phi^2+\Gamma^2)\,dx\,d\tau\\
 &\le \frac{U}{2r_0^4}\int_0^t\|\omega\|_2^2\,d\tau
 \le U r_0^{-4} E_1^2.
\end{align*}
Since $(-i_g)_+\le(-i_D)_++|i_g-i_D|$, this proves
\eqref{eq:closure-gamma-energy}; combining it with
\eqref{eq:closure-phi-energy} proves \eqref{eq:ns-energy-inequality}
without assuming an inequality for the localized equations. The radius is fixed, independent of $X$ and $M_*$.
\end{proof}

Set $g_P(\tau):=\chi_W(\tau)(-i_D(\tau)-\mathcal B_s(\tau))$. In terms
of $g_P$, the cumulative positive and compensated signed excesses of
Section~\ref{subsec:main-results} read
$Q_-(t)=\int_0^t R_{s,-}(\tau)\,d\tau=\int_0^t [g_P(\tau)]_+\,d\tau$ and
\begin{equation}\label{eq:closure-compensated}
 P(t)=\sup_{0\le b\le t}\int_0^b g_P(\tau)\,d\tau
 =\sup_{0\le b\le t}\int_0^b
 \chi_W(\tau)(-i_D(\tau)-\mathcal B_s(\tau))\,d\tau .
\end{equation}
Thus $Q_-(t)$ accumulates only the positive excess above the closable
level $\mathcal B_s$, while $P(t)$ measures the maximal signed
cumulative excess over initial prefixes $[0,b]$, allowing temporal
sign compensation. Since $b=0$ is admitted and $g_P\le [g_P]_+$, one has
$0\le P(t)\le Q_-(t)$, and the second inequality can be strict.
Note that negative values of $g_P$ need not reflect physical energy
dissipation; inside the wedge they also occur whenever an adverse
interaction remains below the closable level ($-i_D<\mathcal B_s$).
Pointwise outside the wedge $-i_D\le\mathcal B_s$, whereas inside,
$-i_D=\mathcal B_s+(-i_D-\mathcal B_s)$. Combining the signed
$\Gamma$ energy balance~\eqref{eq:closure-gamma-balance} with the
far-axis estimate from the proof of Lemma~\ref{lem:closure-base-energy}
yields
\begin{equation}\label{eq:closure-gamma-compensated}
 Y(t)^2\le C\left(1+\int_0^t\mathcal B_s\,d\tau+P(t)\right).
\end{equation}
Taking the supremum over prefixes $[0,b]$ is necessary because $Y(t)$
controls the $L^\infty(0,t;L^2)$ norm of $\Gamma$; a terminal signed
integral alone does not suffice.

\begin{lemma}[Logarithmic stretching bound]\label{lem:closure-log-stretch}
In both geometries there exists a constant $C=C(\mathrm{data})$,
depending on the data norms, viscosity, fixed reference units, and
domain geometry (including the cylinder dimensions $R,a$), but
independent of the unknown vorticity energy, the velocity amplitude,
and any auxiliary parameter $\delta$, such that
\begin{equation}\label{eq:closure-log-phi}
 Z(t)^2\le C Y(t)^2\log(e+Y(t)).
\end{equation}
\end{lemma}
\begin{proof}
For $H\in C_c^\infty(\mathbb R^3)$, write $x=(y,z)$ with
$y\in\mathbb R^2$ and Fourier variables $(\xi,k)$. Cauchy--Schwarz
in the transverse Fourier variables gives for $k\ne0$
\[
 \left|\int_{\mathbb R^2}ik e^{iy\cdot\xi}\widehat H(\xi,k)\,d\xi\right|^2
 \le \pi\int_{\mathbb R^2} (|\xi|^2+k^2)^2|\widehat H(\xi,k)|^2\,d\xi ,
\]
since $\int_{\mathbb R^2}k^2(|\xi|^2+k^2)^{-2}\,d\xi=\pi$.
Plancherel in $z$ and density give
$\operatorname*{ess\,sup}_y\int|H_z(y,z)|^2\,dz\le C\|D^2H\|_2^2$.
See also \cite[Eq.~(4)]{Chang2026} for the related trace inequality
in cylindrical geometry. In the cylinder apply this to the bounded
two-step $H^2$ extension $\hat h\in H^2(\mathbb R^3)$ constructed in
the proof of Lemma~\ref{lem:closure-meridional-elliptic}, together with
$\|h\|_{H^2(\Omega)}\le C(R)\|D^2h\|_2$ and \eqref{eq:closure-hessian}.
In both geometries, for almost every time $\tau$,
\[
 \operatorname*{ess\,sup}_{r}\int |h_z(r,z,\tau)|^2\,dz
 \le C\|\Gamma_z(\tau)\|_2^2 ,
\]
where the axial integral is over $(-a,a)$ or $\mathbb R$ and the
constant depends on the cylinder dimensions $(R,a)$ when $D=\Omega$.

Working in the fixed dimensionless reference length and velocity units
adopted throughout (so that $r=1$ denotes one fixed length unit and no
scale invariance of the resulting constant is claimed), set
$\rho:=(1+M_g(\tau))^{-1}\in(0,1]$. For all $M_g(\tau)\ge0$ and
$U\ge0$ (including the trivial zero cases $M_g=0$ or $U=0$), splitting
$(0,1)$ at $\rho$ gives
\begin{align*}
 \int_0^1\min\bigl\{M_g(\tau)^2,\,U^2/r^2\bigr\}\,r\,dr
 &\le \int_0^\rho M_g(\tau)^2\,r\,dr
      +\int_\rho^1 \frac{U^2}{r}\,dr\\
 &= \frac{M_g(\tau)^2}{2(1+M_g(\tau))^2}+U^2\log\bigl(1+M_g(\tau)\bigr)\\
 &\le \frac12+U^2\log\bigl(1+M_g(\tau)\bigr).
\end{align*}
Since $|w(r,z,\tau)|\le\min\{M_g(\tau),U/r\}$, integrating over
$\mathcal O\cap\{r<1\}$ (restricting further to $r<R$ if $R<1$ in the
cylinder) and using the axial trace bound above yields
\begin{align*}
 \int_{\mathcal O\cap\{r<1\}}|w h_z|^2\,dx
 &\le 2\pi\left(\operatorname*{ess\,sup}_r\int|h_z|^2\,dz\right)
      \int_0^1\min\bigl\{M_g^2,U^2/r^2\bigr\}\,r\,dr\\
 &\le C\bigl(1+U^2\log(1+M_g)\bigr)\|\Gamma_z\|_2^2.
\end{align*}
On the outer region $\mathcal O\cap\{r\ge1\}$ (empty if $D=\Omega$ and
$R\le1$), we have $|w|\le U/r\le U$, so $L^2$ interpolation and
\eqref{eq:closure-hessian} give
\[
 \int_{\mathcal O\cap\{r\ge1\}}|w h_z|^2\,dx
 \le U^2\|h_z\|_2^2
 \le C U^2\bigl(\|D^2h\|_2^2+\|h\|_2^2\bigr)
 \le C U^2\bigl(\|\Gamma_z\|_2^2+\|h\|_2^2\bigr).
\]
Combining both regions and noting $\|\Gamma_z\|_2\le\|\nabla\Gamma\|_2$,
we obtain
\begin{equation}\label{eq:closure-log-whz}
 \|w h_z\|_2^2
 \le C(\mathrm{data})\Bigl(
      \bigl(1+\log(1+M_g(\tau))\bigr)\|\nabla\Gamma(\tau)\|_2^2
      +\|h(\tau)\|_2^2
     \Bigr).
\end{equation}

Turning to the stretching identity~\eqref{eq:closure-stretch-identity},
using $|w|\le U/r$ in the first term and Cauchy--Schwarz in both terms
gives
\[
 |J|
 =\left|\int_{\mathcal O}w(h_r\Phi_z-h_z\Phi_r)\,dx\right|
 \le \bigl(U\|h_r/r\|_2+\|w h_z\|_2\bigr)\|\nabla\Phi\|_2.
\]
Applying Young's inequality with weight $\nu/4$ (and $(a+b)^2\le2(a^2+b^2)$)
yields
\[
 |J|
 \le \frac\nu4\|\nabla\Phi\|_2^2
     +\frac{2}{\nu}\bigl(U^2\|h_r/r\|_2^2+\|w h_z\|_2^2\bigr).
\]
Testing the $\Phi$ equation by $\Phi$ as in the proof of
Lemma~\ref{lem:closure-base-energy} (where transport cancels, the
singular diffusion contributes at least $\nu\|\nabla\Phi\|_2^2$, and
$|\int(F_r/r)\Phi\,dx|\le(\nu/4)\|\nabla\Phi\|_2^2+C_\nu\|F_r/r\|_{6/5}^2$)
and absorbing the two $(\nu/4)\|\nabla\Phi\|_2^2$ terms gives the
differential inequality
\[
 \frac12\frac{d}{d\tau}\|\Phi(\tau)\|_2^2
 +\frac\nu2\|\nabla\Phi(\tau)\|_2^2
 \le \frac{2}{\nu}\bigl(U^2\|h_r/r\|_2^2+\|w h_z\|_2^2\bigr)
     +C_\nu\|F_r/r\|_{6/5}^2.
\]
Substituting $4\|h_r/r\|_2^2\le\|\Gamma_z\|_2^2\le\|\nabla\Gamma\|_2^2$
from Lemma~\ref{lem:closure-meridional-elliptic} together with
\eqref{eq:closure-log-whz} yields
\begin{align*}
 \frac12\frac{d}{d\tau}\|\Phi(\tau)\|_2^2
 +\frac\nu2\|\nabla\Phi(\tau)\|_2^2
 &\le C(\mathrm{data})\Bigl(
      \bigl(1+\log(1+M_g(\tau))\bigr)\|\nabla\Gamma(\tau)\|_2^2
      +\|h(\tau)\|_2^2
     \Bigr)\\
 &\quad+C_\nu\|F_r/r\|_{6/5}^2.
\end{align*}
Integrating over $(0,b)$ for any $b\in(0,t]$, bounding
$M_g(\tau)\le M_*(t)$ on $(0,b)$, taking the supremum over $b\in(0,t]$
for $\|\Phi(b)\|_2^2$ and setting $b=t$ for the dissipation integral,
and using $\|\Phi(0)\|_2<\infty$, $\|h\|_{L^2(Q_t)}\le E_1$ from
\eqref{eq:closure-weighted-energy}, and
$F_r/r\in L^2(0,T;L^{6/5}(\mathcal O))$, we obtain
\[
 \|\Phi\|_{L^\infty(0,t;L^2)}^2+\|\nabla\Phi\|_{L^2(Q_t)}^2
 \le C(\mathrm{data})\Bigl(
      1+\bigl(1+\log(1+M_*(t))\bigr)\|\nabla\Gamma\|_{L^2(Q_t)}^2
     \Bigr).
\]
Since $Z(t)=1+\|\Phi\|_{V(Q_t)}$ satisfies
$Z(t)^2\le3\bigl(1+\|\Phi\|_{L^\infty(0,t;L^2)}^2+\|\nabla\Phi\|_{L^2(Q_t)}^2\bigr)$
and $Y(t)=1+\|\Gamma\|_{V(Q_t)}\ge1$ controls
$\|\nabla\Gamma\|_{L^2(Q_t)}\le Y(t)$, it follows that
\[
 Z(t)^2\le C(\mathrm{data})\bigl(1+\log(1+M_*(t))\bigr)Y(t)^2.
\]
Finally, by Lemma~\ref{lem:closure-amplitude} we have
$M_*(t)\le C_1(\mathrm{data})Y(t)^{3/4}$. Because $Y(t)\ge1$ implies
$\log(e+Y(t))\ge1$,
\[
 1+\log\bigl(1+C_1Y(t)^{3/4}\bigr)
 \le 1+\log(1+C_1)+\frac34\log Y(t)
 \le \left(\frac74+\log(1+C_1)\right)\log\bigl(e+Y(t)\bigr),
\]
which proves \eqref{eq:closure-log-phi} with a constant
$C=C(\mathrm{data})$ independent of $X,Y,Z,M_*$ and of $\delta$.
\end{proof}

\paragraph{Closure with separate residual exponents.}
\begin{theorem}[Quantitative conditional energy bound]
\label{thm:excess-residual-bound}
Let $3<s<\infty$, $0\le d<1$, $A,c_0>0$, and put
\[
 \alpha_0=\frac{(s-3)(1-d)}{2s}.
\]
Under the assumptions of Section~\ref{sec:wedge-residual-comparison},
in either geometry, let $P(t)$ be the compensated cumulative
interaction excess~\eqref{eq:closure-compensated} and set
$Q_-(t)=\int_0^t R_{s,-}(\tau)\,d\tau$.

For every auxiliary parameter $\delta$ satisfying
\[
 0<\delta<\min\left\{1,\frac{4\alpha_0}{3(1-\alpha_0/2)}\right\},
 \qquad \beta_\delta=\frac12+\frac{3\delta}{8},
\]
there exists a constant $C_\delta=C(\data,s,d,\delta,A,c_0)$,
independent of the unknown vorticity energy, such that
\begin{align}
 \|\Gamma\|_{V(Q_t)}&\le C_\delta(1+P(t))^{1/2},
 \label{eq:closure-gamma-bound}\\
 \|\Phi\|_{V(Q_t)}&\le C_\delta(1+P(t))^{\beta_\delta},
 \label{eq:closure-phi-bound}\\
 X(t)&\le C_\delta(1+P(t))^{\beta_\delta}.
 \label{eq:closure-main-bound}
\end{align}

Without any auxiliary parameter $\delta$, there exists a constant
$C=C(\data,s,d,A,c_0)$, independent of $\delta$ and of the unknown
vorticity energy, such that
\begin{equation}\label{eq:closure-log-bound}
 \|\Gamma\|_{V(Q_t)}\le C(1+P(t))^{1/2},\qquad
 X(t)\le C\sqrt{(1+P(t))\log(e+P(t))}.
\end{equation}

Since $0\le P(t)\le Q_-(t)$, both
\eqref{eq:closure-gamma-bound}--\eqref{eq:closure-main-bound} and the
logarithmic bound~\eqref{eq:closure-log-bound} hold a fortiori with
$P(t)$ replaced by $Q_-(t)$---giving in particular
$X(t)\le C_\delta(1+Q_-(t))^{\beta_\delta}$ and
$X(t)\le C\sqrt{(1+Q_-(t))\log(e+Q_-(t))}$---as well as with
$Q_-(t)$ replaced by the time integral of the exact excess
$R_{s,\mathrm{ex}}$, the full residual $R_{s,\mathrm{full}}$, or the
explicit majorant $\overline R_s$. In the whole space $X$ is
the \emph{global} vorticity energy, although the residual is localized.
For fixed data, thresholds and parameters on a finite observation
horizon $T$, each of these four residuals $\mathfrak R$ satisfies
\begin{equation}\label{eq:closure-residual-equivalence}
 \sup_{0<t<T} X(t)<\infty
 \quad\Longleftrightarrow\quad
 \int_0^T\mathfrak R(\tau)\,d\tau<\infty
 \quad\Longleftrightarrow\quad
 \sup_{0<t<T} P(t)<\infty,
\end{equation}
in the stated regular-prefix class.
\end{theorem}
\begin{proof}
Suppress the time argument of $X,Y,Z,P,Q_-$. Both the power and
logarithmic closures start from the same compensated $\Gamma$-energy
inequality: combining~\eqref{eq:closure-gamma-compensated}
(obtained from~\eqref{eq:closure-gamma-balance} in the proof of
Lemma~\ref{lem:closure-base-energy}) with
Lemma~\ref{lem:global-interaction-decomposition} and the direct
order-reduction estimate~\eqref{eq:closure-separated-closable} of
Lemma~\ref{lem:closable-absorption} (which uses the positive power
deficit $\alpha_0>0$ from Lemma~\ref{lem:wedge-pointwise-interaction})
gives
\[
 Y^2\le C\left(1+\int_0^t\mathcal B_s\,d\tau+P\right)
 \le C\bigl(1+(ZY)^{1-\alpha_0/2}+P\bigr).
\]
Temporal sign compensation ($Q_-\to P$) thus enters already in the
common balance~\eqref{eq:closure-gamma-compensated}, before any
stretching estimate for $Z$ is selected. Only at the next stage do the
two closures diverge in how they control $Z$ in terms of $Y$---either
via the power bound~\eqref{eq:closure-phi-energy} (with
Lemma~\ref{lem:closure-amplitude}) or via the logarithmic
bound~\eqref{eq:closure-log-phi} of
Lemma~\ref{lem:closure-log-stretch}. Each method uses its stretching
bound twice: first to eliminate $Z$ from this $\Gamma$-energy
inequality so that the nonlinear term can be absorbed into $Y^2$, and
then, once $Y^2\le C(1+P)$ is closed, a second time to recover $Z$ and
the combined vorticity energy $X$.

\emph{Power closure.}
To eliminate $Z$ from the $\Gamma$-energy inequality, combine
Lemma~\ref{lem:closure-amplitude} with the power stretching bound
\eqref{eq:closure-phi-energy} of Lemma~\ref{lem:closure-base-energy}:
\[
 M_*\le CY^{3/4},\qquad
 Z^2\le C_\delta(1+Y^{3\delta/2})Y^2\le C_\delta Y^{2+3\delta/2},
\]
so that $Z\le C_\delta Y^{1+3\delta/4}$ since $Y\ge1$. Substituting
this bound into the common $\Gamma$-energy inequality eliminates $Z$
and yields the single-variable inequality
\begin{equation}\label{eq:closure-pre-absorption}
 Y^2\le C_\delta(1+Y^{b_\delta}+P),
 \qquad b_\delta=(2+3\delta/4)(1-\alpha_0/2).
\end{equation}
The hypothesis on $\delta$ ensures $0<b_\delta<2$. Young's inequality
with exponents $2/b_\delta$ and $2/(2-b_\delta)$ absorbs
$C_\delta Y^{b_\delta}$ into $Y^2/2$ at the cost of a constant
depending on the data and parameters, closing $Y^2\le C_\delta(1+P)$.
Returning to the power bound $Z\le C_\delta Y^{1+3\delta/4}$ after
absorption recovers $Z\le C_\delta(1+P)^{1/2+3\delta/8}$, and hence
$X\le Y+Z\le C_\delta(1+P)^{\beta_\delta}$ (since $Y,Z\ge1$, $P\ge0$,
and $\beta_\delta>1/2$). This proves the power estimates
\eqref{eq:closure-gamma-bound}--\eqref{eq:closure-main-bound}.

\emph{Logarithmic closure.}
Alternatively, retaining the same $\Gamma$-energy inequality
\eqref{eq:closure-gamma-compensated} from
Lemma~\ref{lem:closure-base-energy} and replacing only the power
stretching bound~\eqref{eq:closure-phi-energy} by the logarithmic
stretching estimate~\eqref{eq:closure-log-phi} of
Lemma~\ref{lem:closure-log-stretch},
\[
 Z^2\le C Y^2\log(e+Y),
\]
we eliminate $Z$ directly without introducing an auxiliary parameter
$\delta$. Since $Y\ge1$, we have $Z\le C Y[\log(e+Y)]^{1/2}$, and
consequently
\[
\begin{aligned}
 (ZY)^{1-\alpha_0/2}
 &\le
 C\left(
  Y^2[\log(e+Y)]^{1/2}
 \right)^{1-\alpha_0/2}
 \\
 &=
 C Y^{2-\alpha_0}
 [\log(e+Y)]^{(2-\alpha_0)/4}.
\end{aligned}
\]
Substituting this into the common $\Gamma$-energy inequality
(via~\eqref{eq:closure-gamma-compensated}
and~\eqref{eq:closure-separated-closable}) gives
\[
 Y^2
 \le C_0\left\{
  1+
  Y^{2-\alpha_0}
  [\log(e+Y)]^{(2-\alpha_0)/4}
  +P
 \right\},
\]
where $C_0$ is independent of the auxiliary parameter $\delta$ and of
the unknown vorticity energy.

Since $\alpha_0=(s-3)(1-d)/(2s)>0$, we have
\[
 \lim_{Y\to\infty}
 \frac{
  [\log(e+Y)]^{(2-\alpha_0)/4}
 }{Y^{\alpha_0}}
 =0.
\]
Because the logarithmic loss is asymptotically weaker than any positive
power loss, it is dominated by the fixed power deficit $\alpha_0>0$
harnessed in Lemma~\ref{lem:closable-absorption}, with no need to tune
an auxiliary parameter $\delta$ to $\alpha_0$. In particular,
$Y^{2-\alpha_0}[\log(e+Y)]^{(2-\alpha_0)/4}=o(Y^2)$, so for every
$\varepsilon>0$ there exists a constant $C_\varepsilon$ (depending on
$\varepsilon$ and $\alpha_0$, and independent of $\delta$ and of the
unknown vorticity energy) such that
\[
 Y^{2-\alpha_0}
 [\log(e+Y)]^{(2-\alpha_0)/4}
 \le \varepsilon Y^2+C_\varepsilon
 \qquad\text{for all }Y\ge1.
\]
Choosing $\varepsilon=(2C_0)^{-1}$ gives
\[
 Y^2
 \le \frac12 Y^2
  +C_0(1+C_\varepsilon+P),
\]
and absorbing the quadratic term into the left-hand side on each
regular prefix closes $Y^2\le C(1+P)$.

Having closed the estimate for $Y$, we return to the logarithmic
bound~\eqref{eq:closure-log-phi} a second time to recover the full
energy estimate:
\[
\begin{aligned}
 Z^2
 &\le C Y^2\log(e+Y)
 \\
 &\le
 C(1+P)\log\bigl(e+C\sqrt{1+P}\bigr)
 \\
 &\le
 C(1+P)\log(e+P).
\end{aligned}
\]
Finally, by the definition of the combined energy,
\[
 X^2=(Y-1)^2+(Z-1)^2
 \le Y^2+Z^2
 \le C(1+P)\log(e+P),
\]
which, together with $Y^2\le C(1+P)$ (all constants independent of
$\delta$ and of the unknown vorticity energy), proves
\eqref{eq:closure-log-bound}.

Both closures share the same compensated $\Gamma$-energy balance and
differ only in the stretching estimate used to eliminate and
subsequently recover $Z$; temporal sign compensation is therefore
independent of the logarithmic refinement. Since $0\le P\le Q_-$ and
the bounds are nondecreasing in the excess, both closures also yield
the corresponding $Q_-$-bounds, and the residual
hierarchy~\eqref{eq:global-interaction-bound} gives the variants with
$R_{s,\mathrm{ex}}$, $R_{s,\mathrm{full}}$, and $\overline R_s$. All
estimates use only the finite norms on each regular prefix without any
prior uniform energy bound; obtaining data-controlled energy estimates
still requires further control of the compensated excess $P(t)$.

For the converse in \eqref{eq:closure-residual-equivalence}, suppose
$\sup_{t<T}X(t)<\infty$. The amplitude estimate gives a uniform bound
for $\mathcal M\le M_*$, and
$\mathcal L_s\le E_0^{2/s}\mathcal M^{1-2/s}$ is uniformly bounded as well.
By the time H\"older estimate in Lemma~\ref{lem:closable-absorption},
$\int_0^t\mathcal G_s\,d\tau\le C X(t)^{2-\alpha_0}$ with
$C$ independent of $t$. All four residuals are nonnegative and
bounded by $C_{s,d,\mathcal O}U^d\mathcal L_s^{1-d}\mathcal G_s$,
using their definitions and \eqref{eq:closure-pointwise-interaction}.
Their integrals are therefore uniformly bounded on the prefixes;
monotone convergence gives finiteness on $(0,T)$. Conversely, for any
of the four residuals $\mathfrak R$, finiteness of
$\int_0^T\mathfrak R(\tau)\,d\tau$ implies $\sup_{t<T}P(t)<\infty$ by
\eqref{eq:global-interaction-bound} and $0\le P\le Q_-$, and the
forward energy estimates then yield $\sup_{t<T}X(t)<\infty$,
completing the three-way equivalence~\eqref{eq:closure-residual-equivalence}.
\end{proof}

\paragraph{Asymptotic comparison of the power and logarithmic closures.}
\ifjde
\else
Factoring out the common square-root baseline $\sqrt{1+P}$ from the
combined-energy bounds~\eqref{eq:closure-main-bound}--\eqref{eq:closure-log-bound}
of Theorem~\ref{thm:excess-residual-bound}, the logarithmic closure
replaces the positive power loss
$F_{\mathrm{pow},\delta}(P):=(1+P)^{3\delta/8}$ by the slower
logarithmic correction $F_{\log}(P):=\sqrt{\log(e+P)}$ without
introducing an auxiliary parameter $\delta$. For every fixed
admissible $\delta$ (recall
$0<\delta<\min\{1,4\alpha_0/[3(1-\alpha_0/2)]\}<8/9$), the ratio of
the normalized excess factors satisfies
\[
 R_\delta(P):=\frac{\sqrt{\log(e+P)}}{(1+P)^{3\delta/8}}
 \longrightarrow 0
 \qquad\text{as }P\to\infty.
\]
Figure~\ref{fig:log-vs-power-closure} illustrates both the normalized
growth rates in $\log_{10}$--$\log_{10}$ coordinates and the decay of
$R_\delta(P)$ for three representative admissible values of $\delta$.
This improvement is strictly asymptotic for fixed $\delta>0$: it does
not imply uniformity as $\delta\downarrow0$ (where the constant
$C_\delta$ in~\eqref{eq:closure-main-bound} may diverge) nor
quantitative dominance of the logarithmic bound over the power bound
at every finite value of $P$, since the multiplicative constants
$C$ and $C_\delta$ are omitted and, for sufficiently small $\delta$,
even the normalized ratio $R_\delta(P)$ transiently exceeds $1$ on an
intermediate range of $P$ before decreasing to $0$.

\begin{figure}[htbp]
 \centering
 \includegraphics[width=\textwidth]{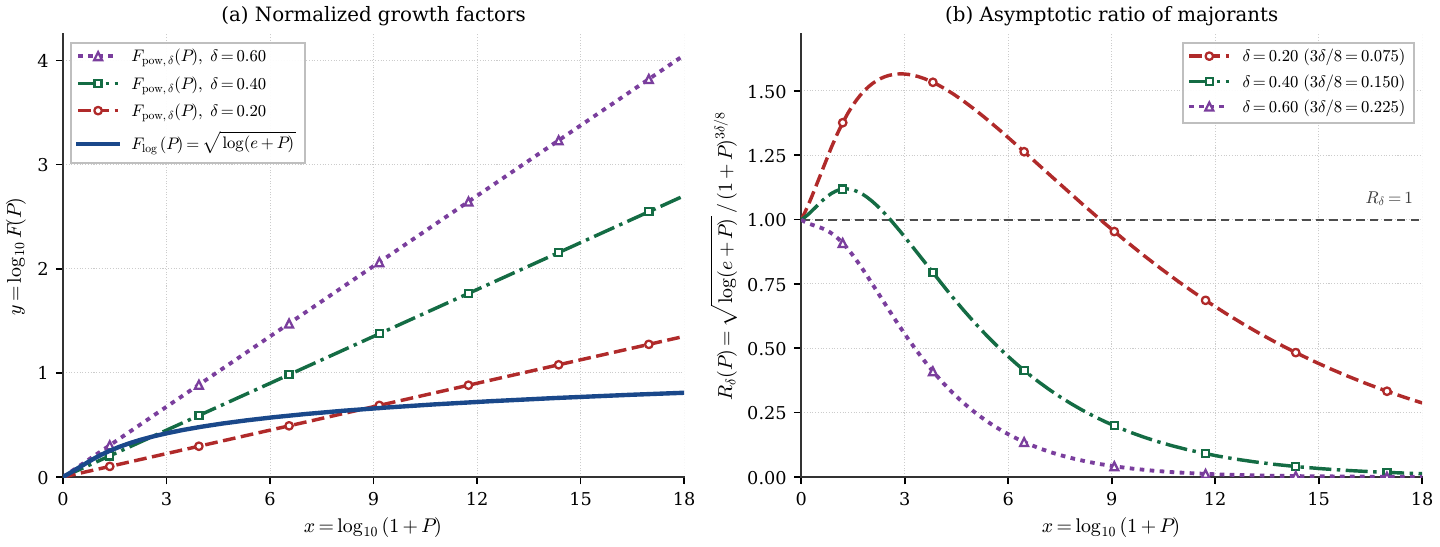}
 \caption{\textbf{Asymptotic comparison of the normalized power and
 logarithmic closure majorants.}
 \emph{Panel~(a):} normalized excess factors
 $F_{\mathrm{pow},\delta}(P)=(1+P)^{3\delta/8}$ and
 $F_{\log}(P)=\sqrt{\log(e+P)}$ in coordinates
 $x=\log_{10}(1+P)$ and $y=\log_{10}F(P)$, omitting multiplicative
 constants and the common factor $\sqrt{1+P}$.
 \emph{Panel~(b):} ratio
 $R_\delta(P)=F_{\log}(P)/F_{\mathrm{pow},\delta}(P)$ together with
 the reference level $R_\delta=1$. Representative values
 $\delta=0.20,0.40,0.60$ lie within the admissible range of
 Theorem~\ref{thm:excess-residual-bound} whenever
 $4\alpha_0/[3(1-\alpha_0/2)]>\delta$ (for instance at
 $(s,d)=(6,1/4)$, $(10,1/5)$, and $(18,1/10)$, respectively, where the
 upper thresholds are $8/29\approx0.276$, $56/129\approx0.434$, and
 $8/13\approx0.615$). The plots compare
 normalized analytic majorants rather than PDE trajectories; for
 smaller $\delta$, $R_\delta(P)$ briefly rises above $1$ on a
 pre-asymptotic range before converging to $0$ as $P\to\infty$.}
 \label{fig:log-vs-power-closure}
\end{figure}
\fi

\begin{remark}[Exponent comparison and fixed parameters]
On the former parameter range $0<\delta<\alpha_0/3$, the exponent
$\beta_\delta=1/2+3\delta/8$ improves the bound
$1/(2-3\delta/2)$ obtained by first combining both energies:
with $a=3\delta/2$, the difference is
$1/(2-a)-(1/2+a/4)=a^2/[4(2-a)]>0$.
The separate estimate for $\Gamma$ has exponent $1/2$.
For instance $d=1/2$ and $\delta=\alpha_0/6=(s-3)/(24s)$
give $\beta_\delta=1/2+(s-3)/(64s)$. The constants may grow as
$\delta\downarrow0$ or $b_\delta\uparrow2$; neither an endpoint
bound with exponent $1/2$ for the full energy nor optimality of the
exponents has been established.
\end{remark}

\begin{remark}[Meaning of the residual condition]
Equivalence \eqref{eq:closure-residual-equivalence} is an a priori
characterization within the stated class, not an independent
velocity-only regularity criterion: the residuals involve the unknown
rescaled vorticities (and the majorant their gradients). The content
of the bounds is quantitative and isolates the relevant excess.
In particular, although $P\le Q_-$ can be strict, the equivalence
between $\sup_{t<T}P(t)<\infty$ and $\int_0^T R_{s,-}(\tau)\,d\tau<\infty$
in~\eqref{eq:closure-residual-equivalence} follows from the PDE
estimates in the regular-prefix class at fixed data and parameters,
rather than from the definitions of $P$ and $Q_-$ alone. Sign
compensation does not by itself provide an energy-independent bound on
$P$; deriving such control from independent quantities remains an open
problem.
\end{remark}

\begin{corollary}[Occupation-time control]
\label{cor:closure-occupation}
Under the common assumptions of Theorem~\ref{thm:excess-residual-bound},
let $\mathfrak R$ be any of the four residual densities above with
$\mathfrak R\in L^p(0,T)$, $1<p\le\infty$, and take
$\tau(t)=\tau_{A,c_0}^{(s)}(w_D;t)$ for the full residual
$R_{s,\mathrm{full}}$, or
$\tau(t)\in\{\tau_H(t),\,\tau_{A,c_0}^{(s)}(w_D;t)\}$ for any of the
three excess densities $R_{s,-},R_{s,\mathrm{ex}},\overline R_s$. Then,
for every admissible $\delta$ in the power closure of
Theorem~\ref{thm:excess-residual-bound}, with the corresponding
$\delta$-dependent constant $C_\delta=C(\data,s,d,\delta,A,c_0)$,
\[
 X(t)\le C_\delta\bigl(1+\|\mathfrak R\|_{L^p(0,t)}
       \tau(t)^{1-1/p}\bigr)^{\beta_\delta}.
\]
Without any auxiliary parameter $\delta$, with a constant
$C=C(\data,s,d,A,c_0)$ independent of $\delta$ and of the unknown
vorticity energy,
\begin{align*}
 \|\Gamma\|_{V(Q_t)}&\le C\bigl(1+\|\mathfrak R\|_{L^p(0,t)}
       \tau(t)^{1-1/p}\bigr)^{1/2},\\
 X(t)&\le C\sqrt{\bigl(1+\|\mathfrak R\|_{L^p(0,t)}\tau(t)^{1-1/p}\bigr)
       \log\bigl(e+\|\mathfrak R\|_{L^p(0,t)}\tau(t)^{1-1/p}\bigr)}.
\end{align*}
In particular, if the signed or exact excess vanishes almost everywhere,
then $X$ is bounded by the data (independently of $\delta$), even if the
wedge is occupied.
\end{corollary}
\begin{proof}
By Proposition~\ref{prop:occupation-control-residual} and
Lemma~\ref{lem:global-interaction-decomposition},
$\int_0^t\mathfrak R(\sigma)\,d\sigma\le\|\mathfrak R\|_{L^p(0,t)}
\tau(t)^{1-1/p}$ (with $\tau(t)=\tau_H(t)\le\tau_{A,c_0}^{(s)}(w_D;t)$
admissible for the three excess densities). Since
$0\le P(t)\le Q_-(t)\le\int_0^t\mathfrak R(\sigma)\,d\sigma$ by
\eqref{eq:global-interaction-bound}, substituting this bound into the
power closure~\eqref{eq:closure-main-bound} and the $\delta$-independent
logarithmic closure~\eqref{eq:closure-log-bound} of
Theorem~\ref{thm:excess-residual-bound} yields all stated inequalities.
In the vanishing case $Q_-(t)=0$, hence $P(t)=0$ in
\eqref{eq:closure-log-bound}.
\end{proof}

The direct estimate \eqref{eq:closure-direct-reduction} and the
quantitative absorption \eqref{eq:closure-pre-absorption} distinguish
this argument from the preceding conditional-residual formulations.
They do not require a separate estimate for the unscaled radial and
axial vorticities. Our result is an a priori bound on the interval of
existence of a sufficiently regular solution. Uniform control up to a
possible terminal time requires a uniform bound on the residual integral;
small occupation alone is insufficient. We neither infer a uniform
residual bound from the basic velocity energy nor assert unconditional
regularity. An extension theorem or higher Sobolev estimates require
their own hypotheses and proof.

\subsection{Data-controlled occupation and explicit trajectories}
\label{subsec:pde-occupation}

The basic velocity energy already provides an occupation bound independent
of the unknown rescaled-vorticity energy in part of the range of $s$.
This is a PDE-specific consequence of the abstract Chebyshev estimates,
and does not require the conditional closure theorem.

\begin{proposition}[Occupation controlled by the velocity energy]
\label{prop:velocity-energy-occupation}
In either geometry, let $2<s\le6$ and put
\[
 \eta=3\left(\frac12-\frac1s\right),\qquad
 q_E=\frac2\eta=\frac{4s}{3(s-2)}.
\]
For $t<T$,
\begin{equation}\label{eq:energy-Ls-moment}
 \int_0^t(\mathcal L_s(\sigma))^{q_E}\,d\sigma
 \le K_s E_0^{q_E-2}E_1^2=:B_E.
\end{equation}
Here $q_E-2=(1-\eta)q_E$ and $K_s$ depends on $s$ and the physical
domain, not on the unknown energy, the thresholds or the trajectory. The factor involving $E_0$
is interpreted as $1$ when $s=6$; if $E_0=0$ the solution is zero.
In particular
\begin{equation}\label{eq:energy-wedge-occupation}
 \tau_{A,c_0}^{(s)}(w_D;t)\le\min\{t,A^{-q_E}B_E\}.
\end{equation}
For $3<s\le6$ the excess-support occupation also satisfies
\begin{equation}\label{eq:energy-excess-occupation}
 \tau_H(t)\le\min\{t,H_s^{-q_E}B_E\}.
\end{equation}
For $3<s\le6$ and $E_0>0$, in particular,
\begin{equation}\label{eq:energy-excess-c0-occupation}
 \tau_H(t)\le
 \min\left\{t,K_s\left(\frac{E_1}{E_0}\right)^2c_0^{2s/3}\right\}.
\end{equation}
Thus, for fixed data and $3<s\le6$, $\tau_H(t)=O(c_0^{2s/3})$ as
$c_0\downarrow0$, uniformly for $t<T$. If $E_0=0$ the occupation
is zero. At $s=2$, the basic energy gives $\mathcal L_2\le E_0$ and zero wedge
occupation for $A\ge E_0$.
\end{proposition}

\begin{proof}
The scalar $w$ belongs to $H^1(\mathcal O)$ for almost every regular time slice:
away from the axis its derivatives are $w_r,w_z$ and, by Cartesian
axis regularity, $w=O(r)$ extends across the axis in $H^1$.
The Cartesian gradient controls these derivatives, so
$\|w\|_2\le\|v\|_2$ and $\|\nabla w\|_2\le\|\nabla v\|_2$.
In the cylinder $w=0$ on the lateral boundary, so Poincar\'e's
inequality and the domain Sobolev embedding give
$\|w\|_6\le C\|\nabla w\|_2$. In the whole space this is the usual
homogeneous Sobolev inequality. Interpolating between $2$ and $6$
and using $0\le\zeta_1\le1$ in the localized case,
\[
 \mathcal L_s\le\|w\|_s
 \le C\|v\|_2^{1-\eta}\|\nabla v\|_2^\eta.
\]
Raising to $q_E$ gives the power $\eta q_E=2$ on the gradient.
Integration and \eqref{eq:closure-velocity-energy} prove
\eqref{eq:energy-Ls-moment}. The wedge is contained in
$\{\mathcal L_s>A\}$, and Chebyshev's inequality and the trivial bound by $t$
prove \eqref{eq:energy-wedge-occupation}. For $3<s\le6$ the same argument
for $S_H(t)=\{\mathcal L_s>H_s\}\cap(0,t)$ proves
\eqref{eq:energy-excess-occupation}. Since in this range
$H_s\ge c_0^{-(s-2)/2}E_0$, when $E_0>0$ we have
\begin{align*}
 H_s^{-q_E}B_E
 &\le K_s c_0^{(s-2)q_E/2} E_0^{q_E-2}E_0^{-q_E}E_1^2\\
 &=K_s\left(\frac{E_1}{E_0}\right)^2c_0^{2s/3},
\end{align*}
where $(s-2)q_E/2=2s/3$. This proves
\eqref{eq:energy-excess-c0-occupation}, with the same constant $K_s$
independent of the wedge parameters. If $E_0=0$, the velocity energy
gives $v=0$, and both occupations vanish. The $s=2$ assertion also
follows directly from the velocity energy.
\end{proof}

\begin{proposition}[Improved occupation bound from the swirl maximum principle]
\label{prop:swirl-energy-occupation}
In both geometries of Proposition~\ref{prop:velocity-energy-occupation},
the swirl bound and the weighted velocity energy imply
\begin{equation}\label{eq:swirl-L4-moment}
 \int_0^t (\mathcal L_4(\sigma))^4\,d\sigma \le U^2 E_1^2.
\end{equation}
For $2<s\le6$, define
\begin{equation}\label{eq:swirl-moment-exponent}
 q_{\mathrm{sw}}=
 \begin{cases}
  2s/(s-2),&2<s\le4,\\
  s/(s-3),&4<s\le6,
 \end{cases}
 \quad
 B_{\mathrm{sw}}=
 \begin{cases}
  E_0^{q_{\mathrm{sw}}-4}U^2E_1^2,&2<s\le4,\\
  K'_s U^{(6-s)/(s-3)}E_1^2,&4<s\le6.
 \end{cases}
\end{equation}
Zero powers are interpreted as $1$. The constant $K'_s$ depends only on
$s$ and the physical domain. Then
\begin{equation}\label{eq:swirl-Ls-moment}
 \int_0^t (\mathcal L_s(\sigma))^{q_{\mathrm{sw}}}\,d\sigma
 \le B_{\mathrm{sw}}.
\end{equation}
In particular, writing $B_E,q_E$ as in
\eqref{eq:energy-Ls-moment}, the two bounds combine to give
\begin{equation}\label{eq:swirl-wedge-occupation}
 \tau_{A,c_0}^{(s)}(w_D;t)
 \le \min\{t,B_E A^{-q_E},B_{\mathrm{sw}}A^{-q_{\mathrm{sw}}}\}.
\end{equation}
For $3<s\le6$ define
\begin{equation}\label{eq:combined-occupation-bound}
 \mathcal Q_s(K,t)=
 \min\{t,B_E K^{-q_E},B_{\mathrm{sw}} K^{-q_{\mathrm{sw}}}\},
 \qquad K>0.
\end{equation}
The excess-support set satisfies
$\tau_H(t)\le\mathcal Q_s(H_s,t)$.
If $E_0>0$, then
\begin{equation}\label{eq:swirl-excess-c0-occupation}
 \tau_H(t)\le
 \min\left\{t,K_s(E_1/E_0)^2c_0^{2s/3},
         B_{\mathrm{sw}}E_0^{-q_{\mathrm{sw}}}c_0^{\gamma_s}\right\},
 \qquad
 \gamma_s=\frac{s-2}{2}\,q_{\mathrm{sw}}.
\end{equation}
Here
\begin{equation}\label{eq:swirl-excess-exponent}
 \gamma_s=
 \begin{cases}
  s,&3<s\le4,\\
  s(s-2)/(2(s-3)),&4<s\le6.
 \end{cases}
\end{equation}
In particular $\gamma_s>2s/3$ for $3<s<6$, with equality at $s=6$.
At $s=4$ the estimate takes the explicit form
\begin{equation}\label{eq:swirl-excess-s4}
 \tau_H(t)\le \frac{U^2 E_1^2}{E_0^4}\,c_0^4.
\end{equation}
All these estimates hold uniformly for regular prefixes $t<T$.
If $E_0=0$ or $U=0$, both occupations vanish.
\end{proposition}
\begin{proof}
Recall $u=rw$, $w=v_\varphi$. Pointwise off the axis,
$|w|^4=|u|^2|w/r|^2$. The axis has zero volume measure.
Since $|w_D|\le |w|$, the maximum principle for $u$ and
\eqref{eq:closure-weighted-energy} give
\[
 \int_0^t\|w_D\|_4^4\,d\sigma
 \le \int_{Q_t}|u|^2|w/r|^2\,dx\,d\sigma
 \le U^2 E_1^2.
\]
For $2<s\le4$, set $\lambda=2-4/s\in(0,1]$.
Spatial interpolation and $\|w_D\|_2\le E_0$ give
\[
 \mathcal L_s\le E_0^{1-\lambda}\mathcal L_4^\lambda,
 \qquad \frac1s=\frac{1-\lambda}{2}+\frac{\lambda}{4}.
\]
Raising to $q_{\mathrm{sw}}=4/\lambda$ and integrating proves
\eqref{eq:swirl-Ls-moment}, because
$(1-\lambda)q_{\mathrm{sw}}=q_{\mathrm{sw}}-4$.

For $4<s<6$, take $\vartheta=3-12/s\in(0,1)$, so that
$1/s=(1-\vartheta)/4+\vartheta/6$ and
$\mathcal L_s\le \mathcal L_4^{1-\vartheta}\mathcal L_6^\vartheta$.
The Sobolev estimate used in
Proposition~\ref{prop:velocity-energy-occupation} yields
$\int_0^t\mathcal L_6^2\,d\sigma\le K_6 E_1^2$.
With $q=q_{\mathrm{sw}}=4/(1+\vartheta)$ we have
$(1-\vartheta)q/4+\vartheta q/2=1$.
H\"older's inequality in time consequently yields
\begin{align*}
 \int_0^t\mathcal L_s^q\,d\sigma
 &\le \left(\int_0^t\mathcal L_4^4\,d\sigma\right)^{(1-\vartheta)q/4}
       \left(\int_0^t\mathcal L_6^2\,d\sigma\right)^{\vartheta q/2}\\
 &\le K_6^{\vartheta q/2} U^{(1-\vartheta)q/2} E_1^2,
\end{align*}
where $(1-\vartheta)q/2=(6-s)/(s-3)$. At $s=6$ use the
$L^2_tL^6_x$ estimate directly.

The two moment estimates and Chebyshev's inequality applied to
$\{\mathcal L_s>A\}$ and $\{\mathcal L_s>H_s\}$ give the respective occupation
bounds. Since $H_s\ge E_0 c_0^{-(s-2)/2}$ for $s>3$,
$H_s^{-q_{\mathrm{sw}}}B_{\mathrm{sw}}\le
B_{\mathrm{sw}}E_0^{-q_{\mathrm{sw}}}c_0^{\gamma_s}$.
The velocity-energy estimate~\eqref{eq:energy-excess-c0-occupation}
gives the other term of the minimum. The stated exponents follow by
substitution: on $3<s\le4$, $s-2s/3=s/3>0$, and on $4<s\le6$,
\[
 \frac{s(s-2)}{2(s-3)}-\frac{2s}{3}
 =\frac{s(6-s)}{6(s-3)}.
\]
If $U=0$ then $u=0$ and $w=0$ a.e.; the case $E_0=0$ follows
from the basic energy. This completes the proof.
\end{proof}

\begin{corollary}[Conditional energy bound with data-controlled occupation]
\label{cor:energy-occupation-closure}
Under the common assumptions of Theorem~\ref{thm:excess-residual-bound},
assume $3<s\le6$ and let $\mathfrak R$ be any of the four densities
defined in Section~\ref{sec:wedge-residual-comparison}, with
$\mathfrak R\in L^p(0,T)$ for $1<p\le\infty$. With $\mathcal Q_s$ as in
\eqref{eq:combined-occupation-bound}, take $K=A$ for the full residual
and $K=H_s$ for any of the three excess densities, and set
\[
 \mathcal Q_H(t):=\min\left\{t,K_s(E_1/E_0)^2c_0^{2s/3},
         B_{\mathrm{sw}}E_0^{-q_{\mathrm{sw}}}c_0^{\gamma_s}\right\}
 \qquad (E_0>0).
\]
Let $\mathcal Q(t)=\mathcal Q_s(K,t)$ (or, for any of the three excess
densities with $E_0>0$, either $\mathcal Q(t)=\mathcal Q_s(H_s,t)$ or
$\mathcal Q(t)=\mathcal Q_H(t)$). Then, for every admissible $\delta$
in the power closure of Theorem~\ref{thm:excess-residual-bound}, with
the corresponding $\delta$-dependent constant
$C_\delta=C(\data,s,d,\delta,A,c_0)$,
\[
 X(t)\le C_\delta\left(1+\|\mathfrak R\|_{L^p(0,t)}
           \mathcal Q(t)^{1-1/p}\right)^{\beta_\delta}.
\]
Without any auxiliary parameter $\delta$, with a constant
$C=C(\data,s,d,A,c_0)$ independent of $\delta$ and of the unknown
vorticity energy,
\begin{align*}
 \|\Gamma\|_{V(Q_t)}&\le C\left(1+\|\mathfrak R\|_{L^p(0,t)}
           \mathcal Q(t)^{1-1/p}\right)^{1/2},\\
 X(t)&\le C\sqrt{\left(1+\|\mathfrak R\|_{L^p(0,t)}
           \mathcal Q(t)^{1-1/p}\right)
           \log\left(e+\|\mathfrak R\|_{L^p(0,t)}
           \mathcal Q(t)^{1-1/p}\right)}.
\end{align*}
\end{corollary}
\begin{proof}
Combine Corollary~\ref{cor:closure-occupation} with the occupation
bounds~\eqref{eq:swirl-wedge-occupation}--\eqref{eq:swirl-excess-c0-occupation}
of Proposition~\ref{prop:swirl-energy-occupation}, using the
monotonicity of the right-hand sides in the occupation factor.
\end{proof}
The occupation factor is determined by the basic data and thresholds.
The residual norm is not controlled by this argument; even a small
support measure alone would not bound an arbitrary nonnegative density
on that support. In particular, the decay rate in
\eqref{eq:swirl-excess-c0-occupation} is not a decay rate for the
conditional energy bound itself: both the residual and the closure
constant can depend on $c_0$.

\begin{proposition}[Positive wedge occupation with zero residual]
\label{prop:pure-swirl-wedge}
For every fixed $s>3$, $A,c_0>0$ and $T>0$, there exist admissible
smooth axisymmetric solutions with positive wedge occupation and all
four residuals identically zero:
\begin{enumerate}
 \item In the cylinder this is possible without forcing, with initial
 data already in the wedge. In fact one can arrange
 $\tau_H^\Omega(T)>0$, i.e., positive occupation of the superlevel
 subset $S_H^\Omega(T)$ as well.
 \item With forcing in the cylinder, entry from outside the wedge
 is possible, and another solution occupies the wedge for all of
 $(0,T)$.
 \item With forcing in the whole space, a stationary solution occupies
 the localized wedge for all of $(0,T)$.
\end{enumerate}
The data are chosen for each construction, not prescribed in advance.
\end{proposition}
\begin{proof}
Choose a nonnegative nonzero $g\in C_c^\infty((0,R))$ supported
in a thin annulus, so that the three-dimensional volume of its
rotational support in $\Omega$ is smaller than $c_0^s$. In particular
$\|g\|_{L^s(\Omega)}/\|g\|_\infty<c_0$.
For (1) choose $w_0=mg$ with $m>A/\|g\|_s$ and solve
\[
 w_t=\nu(w_{rr}+r^{-1}w_r-r^{-2}w),\qquad w(R,t)=0,
 \qquad w(r,0)=w_0(r).
\]
This is the azimuthal component of the vector heat equation on the
two-dimensional disk with zero Dirichlet boundary data and smooth
compactly supported initial vector field $w_0e_\varphi$.
Rotation equivariance and antisymmetry under a planar reflection
are preserved by uniqueness of the heat equation, so the resulting
field remains purely azimuthal and smooth at the axis. Extend it
independently of $z$ in the cylinder. The velocity $v=w(r,t)e_\varphi$
is solenoidal and solves the unforced Navier--Stokes equations with
$p(r,t)=\int_0^r w(\rho,t)^2/\rho\,d\rho$. Indeed the centrifugal
term is $-w^2/r$ in the radial equation, balanced by $p_r$;
the angular equation is the stated diffusion equation and the axial
equation is identically satisfied. The side and cap conditions hold.
In fact, let $E$ be the three-dimensional support of $g(r)$ within
$\Omega$, so $0<|E|<c_0^s$. H\"older's inequality, since $s>2$, gives
\[
 \|g\|_2\le |E|^{1/2-1/s}\|g\|_s,
 \qquad
 \frac{\|g\|_s}{\|g\|_2}
 \ge |E|^{-(s-2)/(2s)}>c_0^{-(s-2)/2}.
\]
Because the solution is unforced, $E_0=\|v(0)\|_2=m\|g\|_2$. Hence
\[
 \mathcal L_s^\Omega(0)=m\|g\|_s>
 \max\{A,c_0^{-(s-2)/2}E_0\}=H_s.
\]
Continuity in $L^s$ at time zero preserves this strict inequality on a
nonempty interval in $(0,T)$; by Lemma~\ref{lem:wedge-pointwise-interaction}
such times lie in the wedge as well. This proves $\tau_H^\Omega(T)>0$,
and therefore positive occupation of the geometric wedge. Since $\Phi=-w_z/r=0$
and $\Gamma=0$, the interaction and all residuals vanish on the
entire interval of existence, not merely within the wedge.

For (2) put $w=b(t)g(r)$, $v=w e_\varphi$, with a smooth nonnegative
amplitude $b$, and take
\[
 p(r,t)=b(t)^2\int_0^r g(\rho)^2/\rho\,d\rho,\qquad
 f_r=f_z=0,\qquad
 f_\varphi=b'g-\nu b(g''+g'/r-g/r^2).
\]
The same component calculation verifies the forced equations.
The force vanishes near the axis and side, and $F_r=F_\varphi=0$.
All the data norms are finite. For positive $b$ the norm ratio is
constant and smaller than $c_0$, whereas $\mathcal L_s^\Omega=b\|g\|_s$.
Choose $b$ initially strictly below $A/\|g\|_s$ and then strictly
above it on a nonempty interval in $(0,T)$. A constant amplitude
above this threshold yields occupation $T$. Again $\Phi=\Gamma=0$,
so even the full residual vanishes.

For (3) choose a smooth nonnegative nonzero rotational profile
$w(r,z)$ of compact toroidal support away from the axis, within
$0<r<r_0$, of volume less than $c_0^s$. Multiply by a constant so
that $\|w\|_s>A$. Take $v=w e_\varphi$, $p=0$, and the stationary
force $f=(v\cdot\nabla)v-\nu\Delta v$. These are smooth Cartesian
fields with compact spatial support, and all forcing norms involving
$r^{-1}$ are finite since the support avoids the axis.
The velocity is divergence free and solves the forced equation
identically. The cutoffs equal one on its support, giving
$w_{\mathrm{loc}}=w$, $\mathcal L_s^{\mathrm{loc}}>A$ and $\mathcal L_s^{\mathrm{loc}}/\mathcal M^{\mathrm{loc}}<c_0$ for all times.
Here $\Phi$ may be nonzero but $\Gamma=0$, hence $i_{\mathrm{loc}}=0$ and
$\mathcal G_s=0$, so all four residuals vanish.
\end{proof}

These examples establish that positive geometric occupation is compatible
even with a vanishing full residual. Moreover, the unforced cylinder
example shows that even $S_H^\Omega(T)$ can have positive measure while
the active exact and signed excess sets are empty. Taken alone, these constructions do not prove
entry from outside the wedge without forcing, nor exclude
active excess for other, prescribed data. Further examples are given below.

\begin{proposition}[A forced interacting flow separating residuals]
\label{prop:interacting-wedge}
For every $s>3$, $A,c_0>0$ and finite $T>0$, there is an admissible
smooth stationary forced solution in each geometry, with nonzero
meridional velocity and positive interaction $i_D$, which occupies
the geometric wedge throughout $(0,T)$ but has zero signed, exact
and norm-majorized excess and positive full residual.
The data and force are chosen for the construction.
\end{proposition}
\begin{proof}
Choose a nonnegative smooth rotational profile $w(r,z)$ with compact
support in an annular rectangle away from the axis and physical
boundary (within $r<r_0$ in the localized case). Require $w_z\not\equiv0$
and that the three-dimensional volume of its support be less than
$c_0^s$. After multiplying by a positive constant, $\mathcal L_s>A$ and
$\mathcal L_s/\mathcal M<c_0$. Set
\[
 g_0=-\frac{w w_z}{r^2},\qquad \psi_1=\frac{g_0}{r^2},
 \qquad v_r=-\lambda r(\psi_1)_z,\quad
 v_z=\lambda(2\psi_1+r(\psi_1)_r),\quad v_\varphi=w ,
\]
where $\lambda>0$. These smooth compactly supported Cartesian fields
are solenoidal by the cylindrical divergence identity. Directly,
$\Gamma=-\lambda(\partial_r^2+3r^{-1}\partial_r+\partial_z^2)\psi_1$
and $\Phi=-w_z/r$. The cutoffs equal one on their supports, so
integration by parts, with no boundary terms, gives
\[
 i_D=2\pi\lambda\int g_0\bigl(-\partial_r^2-3r^{-1}\partial_r-
       \partial_z^2\bigr)\psi_1\,r\,dr\,dz
    =2\pi\lambda\int |\nabla_{r,z}\psi_1|^2 r^3\,dr\,dz>0.
\]
Here $\psi_1\not\equiv0$: a nonzero compactly supported smooth
profile with nontrivial $z$ dependence has $w w_z\not\equiv0$.
Take $p=0$ and $f=(v\cdot\nabla)v-\nu\Delta v$. The resulting
stationary field solves the forced equation exactly and all data norms
are finite, since the support stays away from the axis and boundary.
The nonzero meridional part has $L^2$ norm proportional to $\lambda$.
Consequently $E_0\ge\|v(0)\|_2$ can be made so large that
$H_s\ge E_0 c_0^{-(s-2)/2}>\mathcal L_s$, without changing the wedge
membership of $w_D$. Lemma~\ref{lem:global-interaction-decomposition}
then gives zero excesses, whereas the full residual equals $i_D>0$.
\end{proof}
This example separates the full residual from the excess-based
formulations even for an interacting flow. It exploits the safe band
inside the geometric wedge, not independent control on the active
superlevel set; it gives no assertion about generic or unforced flows,
nor about separation of the signed from the exact excess.
Replacing $\lambda$ by $-\lambda$ reverses the interaction and keeps
$w_D$ unchanged. One can choose $|\lambda|$ large enough for both
forces so that $\mathcal L_s<H_s$ in each case. Thus the same zero-excess
conclusion holds with the unfavorable sign $i_D<0$.

\paragraph{Active excess above the safe threshold.}
The next examples distinguish signed from exact excess, even on the
superlevel set.
\begin{proposition}[Active excess and noncomparison of full and majorized residuals]
\label{prop:active-excess}
Fix the parameters of Theorem~\ref{thm:excess-residual-bound} and the
admissible constant in \eqref{eq:closure-pointwise-interaction}.
In either geometry there exist smooth forced solutions with the same
angular component and wedge times, on a common positive-length
interval above both safe thresholds, for which respectively
$R_{s,\mathrm{ex}}>0=R_{s,-}$ and
$R_{s,\mathrm{ex}}=R_{s,-}>0$.
There also exist such flows with
$\overline R_s>R_{s,\mathrm{full}}=0$.
The data are not prescribed or uniformly bounded in this construction.
\end{proposition}
\begin{proof}
Choose the compactly supported profiles $V^+$ and $V^-$ from the
proof of Proposition~\ref{prop:interacting-wedge}, with $\lambda=1$
and $\lambda=-1$ respectively, in a fixed annular rectangle in
$\mathbb R^3$. Their common angular component is $w$ and their
interactions are $\pm I_0$ with $I_0>0$. Choose $t_*\in(0,T)$ and
$0\le b\le1$, $b\in C_c^\infty((-1,1))$, equal to one on
$[-1/2,1/2]$. For large $N$ put
\[
 v_N^\pm(x,t)=N b(N^2(t-t_*))V^\pm(Nx),\quad
 p_N^\pm=0,\quad f_N^\pm=\partial_t v_N^\pm+
 (v_N^\pm\cdot\nabla)v_N^\pm-\nu\Delta v_N^\pm .
\]
The support is interior to the cylinder, or within $r<r_0$ in the
whole space, away from the axis for each $N$. The fields are solenoidal,
vanish initially and satisfy the stated boundary/decay conditions.
Writing $f_N^\pm=N^3 F^\pm(Nx,N^2(t-t_*))$, with fixed smooth
force profiles, we have
$E_{0,N}^\pm=N^{-1/2}\|F^\pm\|_{L^1_tL^2_x}$ and
$U_N^\pm=\|r F_\varphi^\pm\|_{L^1_tL^\infty_x}$ (in profile variables),
independent of $N$ in the latter case. All data norms are finite
for each $N$. Hence $H_s=A$ in both examples for large $N$.
On the plateau of length $N^{-2}$ we have
\[
 \mathcal L_s=N^{1-3/s}\|w\|_s>A,\quad
 \mathcal L_s/\mathcal M=N^{-3/s}\|w\|_s/\|w\|_\infty<c_0.
\]
The scaled vorticities have amplitude factor $N^3$,
$L^2$ factor $N^{3/2}$ and gradient $L^2$ factor $N^{5/2}$.
Thus $i_D=\pm N^5 I_0$, whereas
$\mathcal G_s=N^{5-2\alpha_0}\mathcal G_{s,1}$ and
$\mathcal B_s\le C N^{5-2\alpha_0}$.
As $\alpha_0>0$, $|i_D|>2\mathcal B_s$ for large $N$,
proving the asserted separation. In the negative case the signed
excess integral on the plateau is at least $I_0 N^3/2$.
To obtain the last noncomparison, translate just the meridional
profile in the $z$ direction before scaling, so its support is
disjoint from that of $w$. Then $i_D=0$, all four factors of
$\mathcal G_s$ are positive on the plateau, and $\mathcal L_s>H_s$,
so the norm-majorized excess is positive. Together with
Proposition~\ref{prop:interacting-wedge} this shows there is no
ordering of these two residuals.
\end{proof}
These examples do not describe divergence of a residual for one
solution, or loss of regularity. Their forces and the higher data
norms may differ and grow with $N$.

\paragraph{Optimality with only three data bounds in the cylinder.}
\begin{proposition}[Sharp occupation power in the three-data class]
\label{prop:sharp-three-data}
For $3<s\le4$, the power $\gamma_s=s$ in
\eqref{eq:swirl-excess-c0-occupation} cannot be increased in an
estimate uniform over cylinder flows with only $E_0,E_1,U$ fixed.
The same example shows optimality of the moment exponent
$q_{\rm sw}=2s/(s-2)$ for $2<s\le4$ in that class.
\end{proposition}
\begin{proof}
Take $0\ne g\in C_c^\infty((1,2))$ and use the unforced
pure-swirl heat construction of Proposition~\ref{prop:pure-swirl-wedge}
with $w_{0,N}(r)=Ng(Nr)$ for large $N$.
With $\rho=Nr$, the numbers
\[
 E_0^2=4\pi a\int |g(\rho)|^2\rho\,d\rho,\quad
 E_1^2=E_0^2/(2\nu),\quad U=\|\rho g(\rho)\|_\infty
\]
are fixed. Also $\|w_{0,N}\|_s=D_s N^{1-2/s}$ with $D_s>0$.
The Dirichlet vector heat semigroup $S(t)$ on the disk is an
$L^s$ contraction, by the positive scalar heat kernel and its
sub-Markov property. Extending independently of $z$, with fixed
factor from the axial interval, gives
\[
 \|S(t)(w_{0,N}e_\varphi)-w_{0,N}e_\varphi\|_s
 \le \nu t\|\Delta(w_{0,N}e_\varphi)\|_s
 \le C_s tN^{3-2/s}.
\]
Hence $\mathcal L_s^\Omega(t)\ge (D_s/2)N^{1-2/s}$ for $0<t<\epsilon N^{-2}$,
with $\epsilon>0$ fixed. For $c_{0,N}=K N^{-2/s}$ choose $K$
large enough that $E_0 K^{-(s-2)/2}< D_s/2$.
Then for large $N$,
\[
 H_s=\max\{A,E_0 K^{-(s-2)/2}N^{1-2/s}\}
 <(D_s/2)N^{1-2/s}.
\] Consequently
$\tau_H^\Omega(T/2)\ge\epsilon N^{-2}
=\epsilon K^{-s}c_{0,N}^s$.
Likewise $\int_0^{T/2}(\mathcal L_s^\Omega)^q\,dt\ge c N^{q(1-2/s)-2}$,
which diverges with $N$ if $q>2s/(s-2)$.
\end{proof}
The higher data bounds, notably $\|w(0)\|_\infty$, are not uniform
in this family. This is not a lower bound for active-excess
occupation (both rescaled vorticities vanish), and the example
does not establish optimality for $s>4$.

\paragraph{Unforced entry from outside.}
\begin{proposition}[Geometric entry without forcing]
\label{prop:unforced-entry}
In the cylinder, for every $s>3$, $A>0$, $T>0$, and $0<c_0^s<|\Omega|$,
there is an unforced smooth solution initially satisfying
$\mathcal L_s^\Omega>A$ and $\mathcal L_s^\Omega>c_0\mathcal M^\Omega$,
and later lying in the geometric wedge on a nonempty open subinterval
of $(0,T)$. The data are chosen for the construction.
\end{proposition}
\begin{proof}
Take a nonnegative smooth annular profile $g$ of maximum one
and support sufficiently small that $\|g\|_s<c_0$ and its
complement in $\Omega$ has volume greater than $c_0^s$.
There is a smooth radial $0\le\eta\le1$, supported away from
$g$, the axis and side, such that $\int_\Omega\eta^s dx>c_0^s$.
Choose a smooth periodic zero-mean function $b$ with $|b|\le1$
and mean $\langle |b|^s\rangle$ sufficiently near one that
$\langle |b|^s\rangle\int\eta^s>c_0^s$ (e.g. a suitably steep
$\tanh(K\sin y)$).
Set $w_{0,n}=m(g+\eta b(nr))$ with $m\|g\|_s>A$.
The disjoint supports imply $\mathcal M^\Omega(0)=m$; periodic averaging with
weight $r\eta^s$ gives $\mathcal L_s^\Omega(0)>mc_0$ for large $n$.
Also $\mathcal L_s^\Omega(0)>A$. Both inequalities are strict.
For the heat solution from $mg$ alone the wedge conditions
are strict at time zero and hence at some fixed $0<t_*<T$.
The vector fields $\eta b(nr)e_\varphi$ converge weakly to zero
in $L^2$ on the disk by periodic averaging, first for smooth
tests then by density. The heat semigroup at $t_*>0$ is compact
from $L^2$ to $C^0$: its spectral expansion gives
$\|\Delta S(t_*)\|_{2\to2}\le1/(e\nu t_*)$, and Dirichlet
elliptic regularity and compact $H^2\hookrightarrow C^0$ embedding
on the disk conclude. Thus the oscillatory part decays uniformly
at $t_*$ as $n\to\infty$, and for large $n$ the strict wedge
conditions hold at $t_*$ and nearby. The pure-swirl heat flow
solves the unforced equations with the same pressure construction
as Proposition~\ref{prop:pure-swirl-wedge}.
\end{proof}
For these solutions the superlevel set $S_H^\Omega$ is empty:
initially outside the wedge one has $\mathcal L_s^\Omega(0)\le H_s$ and heat
contractivity propagates this bound. Both scaled vorticities vanish.
Entry caused by meridional--angular coupling, entry from $\mathcal L_s^\Omega(0)\le A$,
and entry for prescribed data are not established.

\section{Discussion and open problems}
\label{sec:discussion}

\subsection{Geometric warning versus analytic obstruction}
\label{subsec:warning-vs-obstruction}

The principal conceptual conclusion of the present analysis is that
entry into the critical wedge should not be identified with an actual
loss of closure. The wedge is determined solely by the norm geometry
of the azimuthal velocity component:
\[
\mathcal L_s(t)>A,
\qquad
\mathcal L_s(t)<c_0\mathcal M(t).
\]
It identifies failure of the original two sufficient tests. As Lemma~\ref{lem:global-interaction-decomposition} shows, excess over the fixed majorant can occur only when $\mathcal L_s>H_s$; if $H_s>A$, part of the geometric wedge is still safe with respect to that majorant.

The actual nonlinear interaction may nevertheless remain below the
pointwise closable level. Consequently, the trajectory may enter the
critical wedge while the exact excess residual still vanishes:
\[
t\in\mathcal T_{A,c_0}^{(s)}(w_D;T)
\qquad\text{and}\qquad
|i_D(t)|\le \mathcal B_s(t)
\quad\Longrightarrow\quad
R_{s,\mathrm{ex}}(t)=0.
\]
Thus avoidance of the critical wedge is sufficient, but not necessary,
for the vanishing of the excess residual.

This distinction separates geometric concentration from excess over a chosen energetic level. Entry into the wedge is a geometric warning signal,
whereas positivity of the excess residual detects an excess over
the selected closable level (not a failure of regularity). In this sense, the wedge and the
excess residual form a two-level diagnostic:
\[
\text{critical-wedge entry}
\longrightarrow
\text{failure of the two original tests},
\]
\[
R_{s,\mathrm{ex}}>0
\longrightarrow
\text{excess over the selected level}.
\]

The excess-residual formulation is therefore no stronger as a
condition than a no-entry criterion. It allows trajectories with short or even
repeated wedge excursions, provided that the nonlinear interaction
generated during these excursions does not exceed the available
closable majorant.

\subsection{Universal geometry versus PDE dynamics}

The wedge geometry is equation-independent, whereas its critical
character is inherited from the particular energy estimate in which
the complementary regimes provide closure. Consequently, the
occupation profile can be defined for any measurable trajectory, but
data-dependent occupation rates require PDE-specific estimates.

For the axisymmetric Navier--Stokes equations, the critical role of the
wedge comes from the energy estimate for the rescaled vorticities
\(\Phi\) and \(\Gamma\) and from the interaction
\[
\int_{\mathcal O} \frac{v_\varphi}{r}\Phi\Gamma\,dx.
\]
For the Euler equations the same norm geometry may still be introduced,
but the viscous absorption mechanism is absent. For a linear heat
equation an analogous wedge may describe concentration of a selected
field, yet it need not obstruct closure of the linear energy estimate.
Thus the definitions of the wedge, its effective scale, and its
occupation surface are universal, while the choice of the observed
field and the reason why the wedge is critical are equation-dependent.

\begin{proposition}[Data-dependent occupation estimate]
\label{prop:data-dependent-occupation}
Let \(\mathcal D_{\mathrm{data}}\) denote the data of a given evolution
problem, including, as appropriate, the initial data, forcing,
viscosity or diffusivity, domain geometry, and boundary conditions.
Assume that for some \(q\in(0,\infty)\) and \(\alpha\geq0\) the equation
provides the a priori estimate
\[
\|\mathcal I_{\alpha,s}(f(\cdot))\|_{L^q(0,T)}^q
\leq
C_q(\mathcal D_{\mathrm{data}})
\]
for every admissible trajectory in the class under consideration.
Then
\[
\tau_{A,c_0}^{(s)}(f;T)
\leq
C_q(\mathcal D_{\mathrm{data}})
A^{-q}c_0^{\alpha sq/3}.
\]
\end{proposition}

\begin{proof}
This is an immediate consequence of
Proposition~\ref{prop:effective-scale-occupation}.
\end{proof}

The proposition isolates the exact point at which the universal
occupation geometry meets the dynamics of a particular PDE.
Propositions~\ref{prop:velocity-energy-occupation} and
\ref{prop:swirl-energy-occupation} provide explicit instances
with $\alpha=0$, $2<s\le6$, from the basic velocity energy and
the swirl maximum principle. For $3<s\le6$ and fixed data with $E_0>0$,
the safe threshold $H_s$ gives
\[
 \tau_H(t)\le B_{\mathrm{sw}}E_0^{-q_{\mathrm{sw}}}c_0^{\gamma_s},
 \qquad \gamma_s=\frac{s-2}{2}q_{\mathrm{sw}}.
\]
This improves the velocity-energy exponent $2s/3$ when $3<s<6$.
It is a rate for the measure of the superlevel subset supporting the
excess, not necessarily for the full wedge, and does not control the
excess integral. Stronger effective-scale moments and further occupation
rates require additional PDE estimates; Proposition~\ref{prop:sharp-three-data} shows sharpness for $3<s\le4$ in the restricted three-data class; sharpness for the full data class or $s>4$ is not asserted.

\subsection{Open problems}

The preceding analysis isolates several questions that are not
resolved by the present functional framework.

\paragraph{Data-controlled occupation exponent.}
It is useful to distinguish three exponents. For one fixed trajectory
\(f\), define
\[
q_{\mathrm{traj}}^*(f;\alpha,s,T)
:=
\sup\left\{
q>0:
\mathcal I_{\alpha,s}(f(\cdot))\in L^q(0,T)
\right\}.
\]
For the class of admissible regular-prefix trajectories of
Section~\ref{sec:wedge-residual-comparison} with a common finite
observation horizon, fixed geometry/cutoffs and prescribed upper
bounds on the displayed data norms (denoted collectively by
$\mathcal D_{\mathrm{data}}$), define the data-controlled exponent
\[
q_{\mathrm{ap}}^*(\alpha,s)
:=
\sup\left\{
q>0:
\|\mathcal I_{\alpha,s}(f(\cdot))\|_{L^q(0,T)}^q
\leq C_q(\mathcal D_{\mathrm{data}})
\text{ for every admissible }f
\right\}.
\]
We use the convention $\sup\varnothing=0$ in $[0,\infty]$. The first quantity concerns integrability of a single trajectory and
may be infinite for a smooth bounded trajectory on a finite time
interval. The second asks for a uniform estimate determined only by
the PDE data and is therefore the relevant exponent for data-controlled
occupation laws. The velocity energy and swirl maximum principle give $q_{\mathrm{ap}}^*(0,s)\ge q_{\mathrm{sw}}\ge q_E$ for $2<s\le6$; at $s=2$ the norm is bounded in time.

For a cylinder class allowing the pure-swirl data $w_{0,N}=g(Nr)$
with $g$ as in Proposition~\ref{prop:sharp-three-data}, all data
norms in \eqref{eq:closure-data}--\eqref{eq:closure-forcing-data}
are uniformly bounded: $E_0,E_1,U=O(N^{-1})$, $\mathcal M^\Omega(0)=\|g\|_\infty$
and the initial scaled vorticities and forcing vanish.
The same heat estimate in $L^\infty$ gives $\mathcal M^\Omega(t)\ge c>0$ for
$0<t<\epsilon N^{-2}$, and $L^s$ contractivity gives
$\mathcal L_s^\Omega(t)\le C N^{-2/s}$. For $\theta=\alpha s/3>1$,
$\mathcal I_{\alpha,s}^\Omega=(\mathcal M^\Omega)^\theta (\mathcal L_s^\Omega)^{1-\theta}
\ge c N^{2(\theta-1)/s}$ on that interval. Hence
$q_{\rm ap}^*(\alpha,s)\le 3/(\alpha-3/s)$ in such a cylinder
class, for $\alpha>3/s$. This upper bound does not determine the
full exponent or apply to a class excluding these data.

In \(\mathbb R^3\), under the Navier--Stokes scaling
\[
v_\lambda(x,t)=\lambda v(\lambda x,\lambda^2t),
\]
the indicator \(\mathcal I_{\alpha,s}\) for the unlocalized field (or a simultaneously rescaled cutoff) scales like
\(\lambda^{1+\alpha-3/s}\). When $1+\alpha-3/s>0$, this suggests the dimensional benchmark
\[
q_{\mathrm{sc}}(\alpha,s)
:=
\frac{2}{1+\alpha-3/s}.
\]
The number \(q_{\mathrm{sc}}\) is only a scaling candidate, not a value
established by the present work. An important open problem is to
determine \(q_{\mathrm{ap}}^*\) for the Navier--Stokes equations and to
clarify its relation to \(q_{\mathrm{sc}}\). In a bounded cylinder there
is no exact global Navier--Stokes scaling, so \(q_{\mathrm{sc}}\) can at
most serve as a local benchmark for concentration on scales much
smaller than the domain size; the actual data-controlled exponent may
also depend on the boundary conditions and the cylinder geometry.

\paragraph{Relation with mixed Serrin criteria.}
The mixed space--time criterion for the azimuthal velocity component
established in \cite{GZAngularLq} is formulated in the exponent range
\[
\frac{3}{s}+\frac{2}{q}<1.
\]
At $\alpha=0$ and $s>3$ one has
\[
\mathcal I_{0,s}(f)=L_s(f),
\qquad
q_{\mathrm{sc}}(0,s)=\frac{2s}{s-3}.
\]
Consequently,
\[
q>q_{\mathrm{sc}}(0,s)
\quad\Longleftrightarrow\quad
\frac{3}{s}+\frac{2}{q}<1,
\]
so the scaling threshold obtained from the wedge indicator agrees
exactly with the exponent range of the criterion in \cite{GZAngularLq}.
In this case the occupation estimate becomes
\[
\tau_{A,c_0}^{(s)}(f;T)
\le
A^{-q}\|f\|_{L^q(0,T;L^s(\mathcal D))}^{q}.
\]
Thus the mixed space--time norm controls the temporal occupation of
the critical wedge, while the instantaneous geometry of the wedge
remains unchanged. For fixed thresholds, however, $\mathcal L_s\le H_s$ off the wedge, so
$\int_0^T\mathcal L_s^q\le TH_s^q+\int_{\mathcal T}\mathcal L_s^q$.
Merely restricting the same moment to wedge times (or $S_H$)
does not weaken its finiteness. New questions concern active
excess times, different weights, or thresholds not fixed in time.

\paragraph{Intermittency, spatial volume and temporal occupation.}
The relation \eqref{eq:volume-CS-endpoint} gives an exact
interpretation of the wedge occupation in terms of an endpoint
volume factor. For a finite-measure domain $\mathcal D$, the
normalized occupation on a time interval $(0,t)$ is
\[
 \frac{\tau_{A,c_0}^{(s)}(f;t)}{t}
 =\frac1t\int_{\{0<\sigma<t:L_s(f(\sigma))>A\}}
 \mathbf1_{\{\mathsf V_{s,\infty}^{\mathrm{CS}}
           (f(\sigma);dx/|\mathcal D|)<c_0^s/|\mathcal D|\}}\,d\sigma.
\]
The domain of integration excludes the zero field, so the endpoint
factor is evaluated only where it is defined. This expresses a
joint tail probability for integral size and instantaneous spatial
concentration. It is not a space--time active volume of the kind
used in \cite{CSIntermittency2014}; the nonlinear operations
involved in moment ratios generally do not commute with time
averaging. Nor does it identify an intermittency dimension as
in \cite{CSVolumetric2023}. A useful next step would be to estimate
the joint temporal occupation at a sequence of spatial scales,
for instance through blockwise or increment-based volume factors,
and to relate its asymptotic behavior to the actual high-frequency
dynamics. The viscosity-dependent wavenumber in \cite{CSRange2014}
would be a natural comparison scale for this question. Such a
relation would require information beyond the static Bernstein
estimates of Section~\ref{subsec:dyadic-CS-comparison}.
It would also require control of the excess magnitude, not merely
of its possible temporal support, in order to strengthen the
conditional energy bound.

\paragraph{Modal dynamics in the critical wedge.}
The functional and geometric consequences of wedge entry do not specify the dynamic mechanism that drives the trajectory into or out of the concentration regime. A full understanding requires an analysis of the evolution equations for the normalized measure on the Littlewood--Paley modes, the corresponding modal transfer balances, and the role of the swirl-driven dissipation frequency.

\paragraph{Cylinder dynamics.}
The behavior of trajectories in the bounded cylinder poses additional challenges compared to the whole space. These include sharp dependencies of the concentration profile and occupation limits on the initial data, forcing, viscosity, and the specific geometry of the boundary. The explicit derivation of such bounds is a task for future work.

\paragraph{Occurrence of the critical wedge.}
Proposition~\ref{prop:pure-swirl-wedge} shows that positive wedge
occupation is possible for admissible smooth data even without forcing
in the cylinder, with positive occupation of $S_H^\Omega$ as well,
and that forced trajectories can enter the wedge from outside or
occupy it throughout the time interval. These constructions
choose the data for fixed thresholds. Proposition~\ref{prop:unforced-entry} establishes geometric entry from outside for selected unforced data (with $c_0^s<|\Omega|$). Proposition~\ref{prop:active-excess} constructs active excess with either sign under forcing. Open questions include entry into the safe superlevel set from outside without forcing, the occupation profile for prescribed data, and generation of active excess by general meridional--angular dynamics.

\paragraph{Wedge occupation versus active excess.}
Define the active exact and signed excess sets, respectively, by
\[
 \mathcal A_{\mathrm{ex}}(t)=\{\sigma\in(0,t):R_{s,\mathrm{ex}}(\sigma)>0\},
 \qquad
 \mathcal A_-(t)=\{\sigma\in(0,t):R_{s,-}(\sigma)>0\}.
\]
Up to null sets,
\[
 \mathcal A_-(t)\subseteq\mathcal A_{\mathrm{ex}}(t)
 \subseteq S_H(t)\subseteq\mathcal T_{A,c_0}^{(s)}(w_D;t).
\]
The unforced cylinder example shows that the active sets can be
empty even when $|S_H^\Omega(t)|>0$, not just when the geometric wedge
is occupied. Thus the absence of excess in that example is not explained
solely by occupation of the safe band $A<\mathcal L_s^\Omega\le H_s$.
\ifjde
\else

Further work concerns the $(A,c_0)$-asymptotics of $R_{s,-}$,
distinguishing its duration $\tau_-(A,c_0;t):=|\mathcal A_-(t)|$ from
its cumulative intensity $Q_-(A,c_0;t):=\allowbreak\int_0^t R_{s,-}(\sigma)\,d\sigma$.
By Lemma~\ref{lem:global-interaction-decomposition} and
Proposition~\ref{prop:swirl-energy-occupation},
$\tau_-\le\tau_H\le C(\mathrm{data},s)c_0^{\gamma_s}$ ($3<s\le6$).
For fixed trajectory, data, and $C_{s,d,\mathcal O}$, $R_{s,-}$ depends
on $(A,c_0)$ only via $H_s=\max\{A,E_0c_0^{-(s-2)/2}\}$ (while $P(t)$
in~\eqref{eq:closure-compensated} retains $\chi_W$). With the
normalized adverse-interaction amplitude
$\mathcal K_s(t):=\allowbreak\bigl((-i_D(t))_+/(C_{s,d,\mathcal O}U^d\mathcal G_s(t))\bigr)^{1/(1-d)}$
($0$ if the denominator vanishes),
Lemmas~\ref{lem:wedge-pointwise-interaction}
and~\ref{lem:global-interaction-decomposition} yield
$\mathcal K_s\le\mathcal L_s$ a.e.,
$R_{s,-}=\allowbreak C_{s,d,\mathcal O}U^d\mathcal G_s[\mathcal K_s^{1-d}-H_s^{1-d}]_+$,
and $\mathcal A_-(t)=\{\mathcal K_s>H_s\}\cap(0,t)$ up to null sets.
On a fixed regular prefix with bounded $\mathcal L_s$, the excess
vanishes ($\tau_-=Q_-=0$) for large $H_s$; nontrivial occupation
asymptotics of $\mathcal K_s$, $X$-independent $Q_-$-bounds, and prefix
compensation in $P(t)$ therefore concern estimates uniform up to a
possibly maximal regularity time $T$, or over data-controlled classes.
\fi

\paragraph{Intrinsic control of the excess residual.}
The quantitative conditional energy bound in
Theorem~\ref{thm:intro-residual-application} and the equivalence
\eqref{eq:closure-residual-equivalence} characterize energy control
on regular prefixes, rather than a velocity-only criterion. The bound
becomes uniform once the
time integral of the excess residual is controlled independently of the
unknown energy. An important
problem is to derive such control directly from quantities available
in the Navier--Stokes evolution. \ifjde
\else
In particular, one may seek space--time assumptions implying
\[
R_{s,\mathrm{ex}}\in L^p(0,T)
\qquad\text{or}\qquad
\int_0^T R_{s,\mathrm{ex}}(t)\,dt
\le
\mathcal F(\text{data})
\]
\fi
without imposing complete avoidance of the wedge. Such a result would
provide a data-controlled bound on the rescaled-vorticity energy; a continuation criterion would additionally require the corresponding extension theorem.

\paragraph{Optimality of the logarithmic closure factor.}
\ifjde
\else
A natural open question arising from the present analysis concerns
the optimality of the logarithmic correction in
Theorem~\ref{thm:excess-residual-bound}. Specifically, it remains to
investigate whether the bound~\eqref{eq:closure-log-bound} can be
sharpened to an estimate of the form
\[
 X(t)\le C_\beta\sqrt{1+P(t)}\,\log^\beta(e+P(t))
\]
for some $\beta\in[0,1/2)$, uniformly over the admissible
regular-prefix class under fixed data bounds and parameters, and in
particular whether the endpoint square-root estimate
\[
 X(t)\le C\sqrt{1+P(t)}
\]
can be established under the same hypotheses. This question may be
particularly relevant when additional structural properties of the
axisymmetric Navier--Stokes dynamics are taken into account.
\fi

\paragraph{Cylinder spectral realization.}
The effective-scale, occupation-time, and residual conclusions of the
present paper apply intrinsically to the bounded-cylinder setting.
By contrast, the Littlewood--Paley realization of wedge concentration
has been established only in the whole space.

It remains to construct a bounded-domain analogue of the
high-frequency realization theorem, either by means of a suitable
extension operator or through a spectral decomposition adapted to the
cylinder and its boundary conditions. In particular, one may ask
whether critical-wedge membership implies a lower bound for an
intrinsic high-frequency tail above a spectral threshold corresponding
to the physical scale \(c_0^{s/3}\).

These problems indicate that the next step is not merely to exclude
critical-wedge entry, but to determine when geometric concentration
produces a genuinely active excess interaction.

\section*{Funding}
This research received no external funding.

\section*{Declaration of competing interest}
The author declares no competing interests.

\section*{Data availability}
No external datasets were used in this theoretical study.

\section*{Declaration of generative AI and AI-assisted technologies in the manuscript preparation process}
During the preparation of this work, the author used ChatGPT (OpenAI)
as an aid in mathematical exploration (including suggestions of
arguments and proofs and checking calculations), literature review,
and preparation and revision of manuscript text, language and
presentation. Gemini (Google), including its use through the
Antigravity agentic development environment, was used for additional
AI-assisted reviews of mathematical statements, estimates and proofs,
as well as for author-directed manuscript editing, preparation and
revision of \LaTeX{} sources, and the implementation of mathematical
clarifications and editorial corrections. AI tools also assisted in
the preparation of explanatory diagrams. Claude (Anthropic) was used
for additional AI-assisted mathematical reviews.

The concept of the critical concentration wedge and the underlying
research programme originated with the author. The author has
independently reviewed and verified all mathematical statements,
proofs, estimates and references, and has revised the AI-assisted
material as necessary. The author takes full responsibility for the
originality, correctness and scientific content of the manuscript.

\bibliographystyle{unsrtnat}
\bibliography{axiBCW}

\end{document}